\documentclass[10pt,reqno]{amsart}
\usepackage{amsmath,amssymb,latexsym,esint,cite,mathrsfs}
\usepackage{verbatim,wasysym}
\usepackage[left=2cm,right=2cm,top=2.3cm,bottom=2.3cm]{geometry}
\usepackage{tikz,enumitem,graphicx, subfig, microtype, color}
\usepackage{float}
\usepackage{epic,eepic}

\usepackage[colorlinks=true,urlcolor=blue, citecolor=blue,linkcolor=blue,
linktocpage,pdfpagelabels, bookmarksnumbered,bookmarksopen]{hyperref}
\usepackage[english]{babel}
\usepackage{appendix}

\numberwithin{equation}{section}

\newtheorem{thm}{Theorem}[section]
\newtheorem{lem}[thm]{Lemma}

\newtheorem{Prop}[thm]{Proposition}
\newtheorem{Def}[thm]{Definition}
\newtheorem{Rem}[thm]{Remark}

\newtheorem*{Rem*}{Remark}

\newcommand{\R}{\mathbb{R}}

\def\Om {\Omega}

\def\vr {\varepsilon}

\begin{document}
	\baselineskip=14pt
	\title[perturbed Choquard equation]{Concentrating solutions to singularly perturbed Choquard equation with Dirichlet boundary condition}

	\author[Y. Wu]{Yue Wu$^{*}$}
	\author[M. Yang]{Minbo Yang$^{**}$}

\address{Yue Wu
		 \newline\indent School of Mathematical Sciences, Zhejiang Normal University,
		\newline\indent
		Jinhua 321004, People's Republic of China}
	    \email{\href{mailto:yuewu1@zjnu.edu.cn}{yuewu1@zjnu.edu.cn}}

	\address{Minbo Yang
		 \newline\indent School of Mathematical Sciences, Zhejiang Normal University,
		\newline\indent
		Jinhua 321004, People's Republic of China}
	    \email{\href{mailto:mbyang@zjnu.edu.cn}{mbyang@zjnu.edu.cn}}

	
	\thanks{$^*$Yue Wu is the corresponding author.   }
	\thanks{$^{**}$Minbo Yang is  partially supported by National Natural Science Foundation of China (12471114) and the Natural Science Foundation of Zhejiang Province (LZ26A010002).}
	
		\begin{abstract}
		In this paper we study the following singularly perturbed Choquard equation in a bounded domain with  Dirichlet boundary condition:
		\begin{equation}\label{origin3}\begin{cases}-\varepsilon^{2}\Delta  v+ v=\varepsilon^{\mu-N}\left(\int_{\Omega}\frac{| v(y)|^{p}}{|x-y|^{\mu}}dy\right)| v|^{p-2} v, v>0&\quad\mathrm{in~}\Omega,\\ v\left(x\right)=0&\quad\mathrm{on~}\partial\Omega.\end{cases}\end{equation}
		For $N\geq3$, $0<\mu<\min\{N,4\}$ and $2<p<\frac{2N-\mu}{N-2}$, we prove that problem  \eqref{origin3}  has a family of solutions concentrating near strict local maximum points or saddle points of the distance function $\operatorname{dist}(\cdot,\partial\Omega)$ as the positive parameter $\varepsilon\to0$ by applying the reduction arguments. 
	\end{abstract}
	
	\maketitle
	
	\section{Introduction and  main results }	

	In this paper, we study the existence and asymptotic behavior of solutions to the following singularly perturbed Choquard equation with  Dirichlet boundary condition:
	\begin{equation}\label{origin}
		\begin{cases}-\varepsilon^{2}\Delta  v+ v=\varepsilon^{\mu-N}\left(\int_{\Omega}\frac{| v(y)|^{p}}{|x-y|^{\mu}}dy\right)| v|^{p-2} v
		, v>0&\quad\mathrm{in~}\Omega,\\ v\left(x\right)=0&\quad\mathrm{on~}\partial\Omega, \end{cases}\end{equation}
	where $\Om\subset\mathbb{R}^N$ is a bounded domain with smooth boundary. Throughout this paper, we assume that $N$, $\mu$ and $p$ satisfy
	\begin{equation}\label{H}\tag{H}
		N\geq3,\qquad 0<\mu<\min\{N,4\},\qquad 2<p<\frac{2N-\mu}{N-2}.
	\end{equation}
	Here $\frac{2N-\mu}{N-2}$ is the upper critical exponent associated with the Hardy--Littlewood--Sobolev inequality, and the condition $\mu<4$ is equivalent to $\frac{2N-\mu}{N-2}>2$, so that the range of $p$ is nonempty. We are interested in single-peak solutions of \eqref{origin} for small $\varepsilon>0$. Setting $u(x)=v(\varepsilon x)$ and $\Omega_\varepsilon:=\Omega/\varepsilon$, we see that \eqref{origin} is equivalent to
\begin{equation}\begin{cases}-\Delta u+u=\left(\int_{\Omega_\varepsilon}\frac{\left|u(y)\right|^p}{\left|x-y\right|^\mu}dy\right)\left|u\right|^{p-2}u,u>0&\quad \mathrm{in~}\Omega_\varepsilon,\\u=0&\quad \mathrm{on~}\partial\Omega_\varepsilon. \end{cases}\label{1.2}\end{equation}
The scaled problem \eqref{1.2} is closely related to the Choquard equation
\begin{equation}\label{Choquard}\begin{aligned}-\Delta u+u&=\left(\int_{\mathbb{R}^N}\frac{|u(y)|^p}{|x-y|^\mu}dy\right)|u|^{p-2}u&&\mathrm{in~}\mathbb{R}^N.\end{aligned}\end{equation}
Nonlocal equations of the form \eqref{Choquard} arise in modeling a wide range of physical, chemical, and biological phenomena. Such equations are also relevant in thermal physics where, among other applications, they describe systems with nonlocal heat sources \cite{Lacey1995}.
Additionally, nonlocal nonlinearities have been explored in various contexts, such as nonlocal Schr{\"o}dinger equations \cite{Pitaevskii1961} and Klein--Gordon equations \cite{Miao-Zhang,Miao-Zheng2014}, where the equations arise as continuum limit models for mesoscopic structures in chemistry and are central to the study of boson stars and related physical phenomena.	

There is an extensive literature on the existence and qualitative properties of solutions to \eqref{Choquard}. In view of the Hardy--Littlewood--Sobolev inequality (Proposition \ref{pro1.1})
 and the Sobolev embedding, the exponents $
 2_{\mu \ast}:=\frac{2N-\mu}{N}\ \hbox{and} \ 2_{\mu}^{\ast}:=\frac{2N-\mu}{N-2}
 $
are called the lower and upper critical exponents, respectively.
In the case $N=3$, $\mu=1$ and $p=2$, Lieb \cite{L3} established the existence of a ground state of \eqref{Choquard}; see also \cite{L4,L5,MPT1,TM1} for other existence methods. Ma and Zhao \cite{MZ1} showed, under some assumptions on $N$, $\mu$ and $p$, that every positive solution of \eqref{Choquard} is radially symmetric and monotone decreasing about some point. Under the assumptions of \cite{MZ1}, Cingolani, Clapp and Secchi \cite{CCS1} established the exponential decay of positive solutions to \eqref {Choquard}. Moroz and Van Schaftingen \cite{MS1} proved the regularity, positivity and radial symmetry of ground states of the Choquard equation for the optimal range of parameters. 

The nondegeneracy of ground states is essential to the reduction argument. For a long time, this property was known only in a few parameter regimes; it has recently been established in the whole range \eqref{H}, see Lemma \ref{Uniqueness and Nondegeneracy1} below. Let $w_0$ denote a positive radial ground state of \eqref{Choquard}, normalized by
\begin{equation}
	\begin{cases}
		-\Delta w+w
		=\left(\displaystyle\int_{\mathbb{R}^N}
		\frac{w^p(y)}{|x-y|^\mu}\,dy\right)w^{p-1},
		& w>0 \quad \mathrm{in}\ \mathbb{R}^N,\\[2mm]
		w(0)=\displaystyle\max_{y\in\mathbb{R}^N}w(y),
		& w\in H^1(\mathbb{R}^N).
	\end{cases}
\end{equation}
Uniqueness implies that $w_a(x):=w_0(x-a)$, $a\in\mathbb R^N$, is the unique family of positive solutions to \eqref{Choquard}.
The solution $w_a$ is said to be nondegenerate if the equation $L\xi=0$, where $L$ is the linearized operator of  \eqref{Choquard} at  $w_a$ defined by
\begin{equation}\label{Ldef}
	L\xi :=-\Delta \xi +\xi -(p-1)(|\cdot|^{-\mu}*w_a^p)w_a^{p-2}\xi-p(|\cdot|^{-\mu}*(w_a^{p-1}\xi))w_a^{p-1},
\end{equation}
only admits solutions in $H^1(\mathbb{R}^N)$ of the form $$\xi =\sum _{i=1}^{N}b_i\partial_i w_{a},$$ where $b_i\in \mathbb{R}$. If $N=3$, $\mu=1$ and $p=2$, Lieb \cite{L3} obtained the uniqueness of the ground state, and Wei and Winter \cite{WW1} proved its nondegeneracy.
In \cite{C1}, Chen established the nondegeneracy of ground states when $N\in \{3,4,5\}$, $\mu=N-2$ and $p=2$. For $N=3$, $\mu=1$ and $p>2$ sufficiently close to $2$, Xiang \cite{X1} obtained the uniqueness and nondegeneracy of ground states. Seok \cite{S1} considered the cases where $\mu$ is close to $N$ or to $0$: for each fixed $(N,p)$, ground states are unique and nondegenerate if either $N=3$, $2\leq p<3$ and $\mu$ is sufficiently close to $3$, or $N\geq3$, $2<p<\frac{2N}{N-2}$ and $\mu$ is sufficiently close to $0$. Li \cite{L2} proved the uniqueness and nondegeneracy of all positive solutions of \eqref{Choquard} when $N\in \{3,4,5\}$, $\mu$ is close to $N-2$ and $2\leq p\leq 2+\delta$ for some small $\delta>0$.
Very recently, Fan, Li and Zhang \cite{FLZ} proved that, for $N\geq3$, $0<\mu<N$ and $2\leq p<\frac{2N-\mu}{N-2}$, the positive solution of \eqref{Choquard} is unique up to translations and nondegenerate; see also Xia, Zhang and Zhang \cite{XZZ} for an independent proof in the range $0<\mu\leq N-2$, $p\geq2$.

Over the last decade, the semiclassical problem for the Choquard equation has attracted considerable attention:
\begin{equation}\label{nonlocal2}-\varepsilon^2\Delta u+V(x)u=\varepsilon^{\mu-N}\left(\int_{\mathbb{R}^N}\frac{F(u(y))}{|x-y|^\mu}dy\right)f(u),\quad u\in H^1(\mathbb{R}^N).\end{equation}
When $N=3$, $\mu=1$, $f(u)=u$ and $\inf V>0$, Wei and Winter \cite{WW1} used a Lyapunov--Schmidt reduction to construct families of solutions  concentrating near local minimum points of the potential $V(x)$. Using penalization arguments, Cingolani et al. \cite{CSS1} obtained families of solutions with multiple concentration regions located around the minimum points of $V$. Yang et al. \cite{YZZ1} extended the result of \cite{CSS1} to nonlinearities of Berestycki--Lions type and obtained multi-peak solutions. For $N\geq 3$ and $F(u)=|u|^p$ with $2_{\mu\ast}\leq p<2_{\mu}^{\ast}$, Moroz and Van Schaftingen \cite{MS2} developed a nonlocal penalization technique and showed that equation
 \begin{equation}\label{SCP1}
 	-\vr^2\Delta u +V(x)u =\vr^{\mu-N}\Big(\int_{\R^N} \frac{|u(y)|^p}{|x-y|^\mu}dy\Big)|u|^{p-2}u,  \qquad \mbox{in $\R^N$}
 \end{equation}
 has a family of solutions concentrating around the local minimum points of $V$ provided that $V$ satisfies some additional assumptions at infinity.  In \cite{CT},  Cingolani and Tanaka studied the multiplicity of positive single-peak solutions and showed the existence of at least $\operatorname{cupl}(K)+1$ solutions concentrating around the local minimum set, where $\operatorname{cupl}(K)$ denotes the cup-length defined with Alexander--Spanier cohomology. By developing a new deformation argument, Cingolani and Tanaka \cite{CT2} also obtained solutions concentrating around local maxima and saddle points of $V$, without any nondegeneracy condition.

In contrast, much less is known about the singularly perturbed Choquard equation with Dirichlet boundary conditions. Zhang and Yang recently proved in \cite{ZY1} that the mountain pass solution $ v_\varepsilon$ of equation \eqref{origin} is a ``spike-layer'' solution and showed that these solutions concentrate near the most-centered part of $\Omega$ as $\varepsilon$ tends to $0$. Therefore, this naturally raises the question of whether  it is possible to construct a solution concentrating at any strict local maximum point of $\operatorname{dist}(\cdot,\partial\Omega)$. We also construct solutions concentrating near saddle points of $\operatorname{dist}(\cdot,\partial\Omega)$.

For any $P\in\Omega_\varepsilon$, set $w_P(y):=w_0(y-P)$ for $y\in\mathbb R^N$.  Let $\mathcal{P}_\varepsilon w_P$ be the unique solution of
\begin{equation}
	\label{eqpw}\begin{cases}-\Delta\mathcal{P}_\varepsilon w_P+\mathcal{P}_\varepsilon w_P=\left(\int_{\mathbb{R}^N}\frac{w^p_P(y)}{|x-y|^\mu}dy\right)w^{p-1}_P\quad &\mathrm{in~}
\Omega_\varepsilon,\\\mathcal{P}_\varepsilon w_P=0 &   \mathrm{on~} {\partial\Omega_\varepsilon}. \end{cases}\end{equation}
Note that $\mathcal{P}_\varepsilon w_P$ is the projection of $w_P$ from $H^1(\Omega_\varepsilon)$ onto $H_0^1(\Omega_\varepsilon)$, and $0<\mathcal{P}_\varepsilon w_P<w_P$ in $\Omega_\varepsilon$ by the maximum principle. Set 
\begin{equation}
	\label{eq1}
	\varphi_{P}(x)=w_P(x)-\mathcal{P}_\varepsilon w_P(x) \quad\mathrm{in~}\Omega_\varepsilon, 
\end{equation}
\begin{equation}
\psi_{P}(z)=-\varepsilon\ln\varphi_{P}(z/\varepsilon) \quad\mathrm{in~}\Omega.
\end{equation}     
Then $\varphi_P$ and $\psi_P$ satisfy
\begin{equation}\begin{cases}-\Delta\varphi_{P}+\varphi_{P}=0\quad &\mathrm{in~}
\Omega_\varepsilon,\\\varphi_{P}=w_P&   \mathrm{on~} {\partial\Omega_\varepsilon}; \end{cases}\end{equation}
and
\begin{equation}\begin{cases}\varepsilon\Delta\psi_{P}-|\nabla\psi_{P}|^2+1=0\quad &\mathrm{in~}
\Omega,\\\psi_{P}(z)=-\varepsilon\ln w_{P}(z/\varepsilon)  &\mathrm{on~} {\partial\Omega}.  \end{cases}\end{equation}

The asymptotic behavior of $\psi_P$ as $\varepsilon\to0$ is described as in \cite{LN1}; see Propositions \ref{prop1} and \ref{prop2}. 

The purpose of this paper is to establish a converse to the result in \cite{ZY1}. More precisely, we prove that if $Q_0$ is either a strict local maximum point or a saddle point of the distance function $\operatorname{dist}(\cdot,\partial\Omega)$, then there exists a family of solutions $v_{\varepsilon}$ concentrating near $Q_0$. We first state the result for strict local maximum points.
\begin{thm} \label{main1}
	Suppose that $Q_0 \in \Omega$ is a strict local maximum point  of the distance function $\operatorname{dist}(\cdot,\partial\Omega)$. 
	Then there exists $\varepsilon_{0}>0$ such that for any $\varepsilon\in(0,\varepsilon_0)$, problem \eqref{origin} has a positive solution  $ v_{\varepsilon}$ of the form
	\begin{equation*}
		 v_{\varepsilon}(z)=\mathcal{P}_{\varepsilon}w_{P_\varepsilon}\left(\frac{z}{\varepsilon} \right)+ \nu_{\varepsilon}\left(\frac{z}{\varepsilon} \right),
	\end{equation*}
	with $|\varepsilon P_\varepsilon-Q_0|\to0$ as $\varepsilon\to 0$. 
\end{thm}

\begin{Rem}\label{rem-p}
In the expansion of the energy $I(\mathcal{P}_{\varepsilon}w_{P})$ (see Lemma \ref{enes1}), the main term is
\begin{equation*}
	\int_{\Omega_{\varepsilon}}\int_{\Omega_{\varepsilon}}\frac{  w_{P}^{p}(x) w_{P}^{p-1}(y) \varphi_P(y)    }{\left|x-y\right|^{\mu}}dxdy,
\end{equation*}
which is of order $e^{-\frac{2d}{\varepsilon}}$. The error term $e^{-\frac{pd}{\varepsilon}}$ comes from the integral $\int_{\mathbb{R}^N\setminus\Omega_\varepsilon}\frac{w_P^p(y)}{|x-y|^\mu}dy$ in \eqref{eqpw}, since the nonlocal term of $I$ only involves $y\in\Omega_\varepsilon$. Since $|y-P|\geq d/\varepsilon$ for $y\notin\Omega_\varepsilon$, the HLS inequality and \eqref{tailwp} below bound this integral by $C\|w_P^p\|_{L^{\frac{2N}{2N-\mu}}(\mathbb{R}^N\setminus\Omega_\varepsilon)}\leq Ce^{-\frac{pd}{\varepsilon}}$. Since this error term must be smaller than the main term, $p>2$ is needed. The restriction $p>2$ also appears in the linearized operator $L_\varepsilon$, which contains the factor $(\mathcal{P}_\varepsilon w_P)^{p-2}$.
\end{Rem}
We now turn to saddle points, which are defined as follows.
\begin{Def}\label{saddle}
A point $Q_0\in\Omega$ is called a saddle point if there exist $N$ mutually orthogonal unit vectors $e_1,\ldots,e_N$ in $\mathbb{R}^N$, an integer $1\leq k<N$, positive numbers $\alpha_j,\beta_j$ for $1\leq j\leq k$, and positive numbers $\zeta_j$ for $k+1\leq j\leq N$ such that conditions $(a)$--$(d)$ below hold. Let $Q_0^1$ and $Q_0^2$ denote the projections of $Q_0$ onto $\operatorname{span}\{e_1,\ldots,e_k\}$ and $\operatorname{span}\{e_{k+1},\ldots,e_N\}$, respectively. Define
\begin{equation*}
	D_1:=\bigg\{ Q^1  \bigg|   Q^1=Q_0^1 + \sum_{j=1}^{k}z_j e_j, z_j \in [-\alpha _j,\beta_j], 1\leq j \leq k \bigg\},
\end{equation*}
\begin{equation*}
	D_2:=\bigg\{ Q^2  \bigg|   Q^2=Q_0^2 + \sum_{j=k+1}^{N}z_j e_j, z_j \in [-\zeta _j,\zeta _j], k+1\leq j \leq N \bigg\},
\end{equation*}
\begin{equation*}
	D:=D_1 \times D_2=\bigg\{ Q  \bigg|   Q=Q_0 + \sum_{j=1}^{N}z_j e_j, z_j \in [-\alpha _j,\beta_j] \mathrm{~for~} 1\leq j \leq k, z_j \in [-\zeta _j,\zeta _j]  \mathrm{~for~} k+1\leq j \leq N \bigg\},
\end{equation*}
\begin{equation*}
	h(z_1,\cdots,z_N)= \operatorname{dist}\Big(Q_0+\sum_{j=1}^{N}z_j e_j, \partial\Omega\Big), \quad z_j \in [-\alpha _j,\beta_j] \mathrm{~for~} 1\leq j \leq k, z_j \in [-\zeta _j,\zeta _j]  \mathrm{~for~} k+1\leq j \leq N ,
\end{equation*}
The conditions are:\\
$(a)$ For each $j=1,\cdots,k$,  and fixed $z_i, i=1,\cdots,N, i \neq j$, $h(z_1,\cdots,z_N)$ is non-decreasing in $z_j \in [0,\beta_j]$ and non-increasing in  $z_j \in [-\alpha _j,0]$;
\\ $(b)$ For each $j=k+1,\cdots,N$,  and fixed $z_i, i=1,\cdots,N, i \neq j$,  $h(z_1,\cdots,z_N)$ is strictly decreasing in $z_j \in [0,\zeta _j]$ and strictly increasing in  $z_j \in [-\zeta _j,0]$;
\\ $(c)$ For $Q^1 \in \partial D_1 $ and $Q^2 \in  D_2 $, $\operatorname{dist} \left( Q^1 + Q^2,   \partial\Omega   \right) > \operatorname{dist} \left( Q_0,   \partial\Omega   \right) $; 
\\ $(d)$ There exist a neighborhood $U\subset\Omega$ of $D_1\times\partial D_2$ and a constant $c_0>0$ such that $\operatorname{dist}(\cdot,\partial\Omega)\in C^1(U)$, and for each $j=k+1,\cdots,N$,
\begin{equation*}
	\mp\frac{\partial h}{\partial z_j}(z_1,\cdots,z_N)\geq c_0 \quad \text{whenever } z_j=\pm\zeta_j .
\end{equation*}
\end{Def}

\begin{Rem*}
Condition $(d)$ is needed in the proof of Proposition \ref{flow}, since $(a)$--$(c)$ only concern the monotonicity of $\operatorname{dist}(\cdot,\partial\Omega)$ and give no control on its derivatives. This condition only concerns the faces $D_1\times\partial D_2$, so $\operatorname{dist}(\cdot,\partial\Omega)$ need not be differentiable at $Q_0$. This is essential, since saddle points of $\operatorname{dist}(\cdot,\partial\Omega)$ typically lie on the ridge (the set of points having more than one nearest point on $\partial\Omega$), where $\operatorname{dist}(\cdot,\partial\Omega)$ is not differentiable.
\end{Rem*}

\begin{thm} \label{main2}
	Suppose that $Q_0 \in \Omega$ is a saddle point in the sense of Definition \ref{saddle}. 
	Then there exists $\varepsilon_{0}>0$ such that for any $\varepsilon\in(0,\varepsilon_0)$, problem \eqref{origin} has a positive solution  $ v_{\varepsilon}$ of the form
	\begin{equation*}
		 v_{\varepsilon}(z)=\mathcal{P}_{\varepsilon}w_{P_\varepsilon}\left(\frac{z}{\varepsilon} \right)+ \nu_{\varepsilon}\left(\frac{z}{\varepsilon} \right),
	\end{equation*}
	with  $\varepsilon P_\varepsilon \in D$, where $D$ is given in Definition \ref{saddle}. 
\end{thm}

\begin{figure}[H]
\centering
\includegraphics[width=0.85\textwidth]{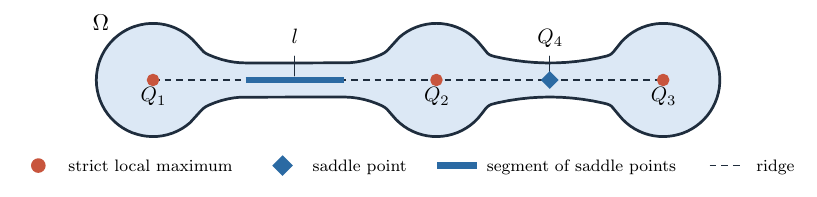}
\caption{An example domain $\Omega$.}
\label{fig:chain}
\end{figure}

\begin{figure}[H]
\centering
\includegraphics[width=0.75\textwidth]{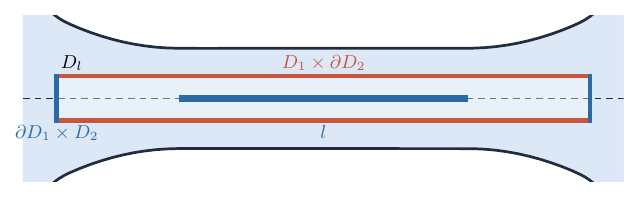}
\caption{The box $D_l=D_1\times D_2$ around the segment $l$ of Figure \ref{fig:chain}; it is the same for every saddle point $Q_0\in l$. Condition $(c)$ holds because $\operatorname{dist}(\cdot,\partial\Omega)$ is larger on the faces $\partial D_1\times D_2$ than on $l$, and condition $(d)$ concerns the faces $D_1\times\partial D_2$.}
\label{fig:box}
\end{figure}

A typical example is the domain $\Omega\subset\mathbb{R}^N$ obtained by rotating the planar domain in Figure \ref{fig:chain} about its axis. The centres $Q_1$, $Q_2$, $Q_3$ of the balls are strict local maximum points of $\operatorname{dist}(\cdot,\partial\Omega)$, and every point of the segment $l$, as well as $Q_4$, is a saddle point in the sense of Definition \ref{saddle} with $e_1$ along the axis (see Figure \ref{fig:box} for the box $D_l$). Hence Theorems \ref{main1} and \ref{main2} give at least five distinct solutions: three concentrating near $Q_1$, $Q_2$, $Q_3$, and two with $\varepsilon P_\varepsilon$ in the disjoint boxes $D_l$ and $D_{Q_4}$.

We prove our main results by a Lyapunov--Schmidt reduction. The energy functional associated with \eqref{1.2} is
  \begin{equation} \label{energy}
	I\left(u\right):=\frac{1}{2}\int_{\Omega_\varepsilon}\left(  \left|\nabla u\right|^{2}+u^{2} \right)
	dx-\frac{1}{2p}\int_{\Omega_\varepsilon}\int_{\Omega_\varepsilon}\frac{u_+^{p}(x)\,u_+^{p}(y)}{\left|x-y\right|^{\mu}}dxdy.
  \end{equation}
Here we have used the abbreviation $f_+^q:=(f^+)^q$, where $f^+:=\max\{f,0\}$.
Since $p>2$, $I\in C^2(H_0^1(\Omega_\varepsilon))$, and its critical points are weak solutions of
\begin{equation}\label{eqplus}
	-\Delta u+u=\Big(\int_{\Omega_\varepsilon}\frac{u_+^p(y)}{|x-y|^\mu}dy\Big)u_+^{p-1}\quad\text{in }\Omega_\varepsilon,\qquad u\in H_0^1(\Omega_\varepsilon).
\end{equation}
  We look for a critical point of $I$ of the form
  \begin{equation}
	u_{\varepsilon}=\mathcal{P}_{\varepsilon}w_{P_\varepsilon}+ \nu_{\varepsilon},
  \end{equation}
where $\varepsilon P_\varepsilon$ is close to the given local maximum point or saddle point, and $\|\nu_{\varepsilon}\|$ is small. In Section 2, we use the contraction mapping theorem to reduce the problem to finding critical points of the finite-dimensional functional $\mathcal{K}(P):=I(\mathcal{P}_{\varepsilon}w_{P}+\nu_{\varepsilon}(P))$. Each critical point of $\mathcal{K}$ gives a critical point $\mathcal{P}_{\varepsilon}w_{P}+\nu_{\varepsilon}(P)$ of $I$, which is positive by Proposition \ref{positivity} and hence solves \eqref{1.2}. Theorems \ref{main1} and \ref{main2} are proved in Sections 3 and 4, respectively. Some technical computations are collected in Appendix \ref{section a}.

Problem \eqref{origin} is a nonlocal counterpart of the following singularly perturbed   Dirichlet  problem  
	\begin{equation}\label{local version}
		\begin{cases}-\varepsilon^2\Delta v+ v= v^p, v>0&\quad\mathrm{in~}\Omega,\\ v=0&\quad\mathrm{on~}\partial\Omega.\end{cases}
	\end{equation}
	Over the last three decades, problem \eqref{local version} has been widely studied. Ni and Wei \cite{NW1} constructed solutions of \eqref{local version} for small $\varepsilon$ via the mountain pass lemma and proved that these solutions concentrate near points in $\Omega$ that maximize the distance to $\partial\Omega$ as $\varepsilon\to0$. For any given strict local maximum point $Q$ of the distance function $\operatorname{dist}(\cdot,\partial\Omega)$, Wei \cite{W1} constructed a single-peak solution of \eqref{local version} concentrating near $Q$ as $\varepsilon\to0$. A similar result can be found in \cite{LN1} when the domain $\Omega$ has nontrivial topology. Cao, Dancer, Noussair, and Yan \cite{CD1} constructed solutions concentrating near two strict local maximum points $Q_1$ and $Q_2$ of the distance function, provided that $\operatorname{dist}(Q_1,\partial\Omega)=\operatorname{dist}(Q_2,\partial\Omega)$ and $|Q_1-Q_2|$ is sufficiently large compared with $2\operatorname{dist}(Q_1,\partial\Omega)$. Cao and Noussair \cite{CN2} extended the results in \cite{CD1} to $k$-peak solutions concentrating near local maximum points or saddle points of the distance function. Dancer and Yan \cite{DY1} constructed $k$-peak solutions concentrating near local maximum points without imposing the condition $\operatorname{dist}(Q_i,\partial\Omega)=\operatorname{dist}(Q_j,\partial\Omega)$ for $i\neq j$. Grossi and Pistoia \cite{GP1} developed a unified approach to finding interior single-peak solutions for both Dirichlet and Neumann problems.
	For the more general singularly perturbed   Dirichlet  problem 
\begin{equation}\label{local version2}
		\begin{cases}-\varepsilon^2\Delta  v+ v=f\left( v\right), v>0&\quad\mathrm{~in~}\Omega,\\ v=0&\quad\mathrm{~on~}\partial\Omega,\end{cases}
	\end{equation}
where $f$ satisfies certain conditions, del Pino and Felmer \cite{DF1} established an analogous concentration result using a simpler approach, without imposing a nondegeneracy condition.  Byeon \cite{B1,B2} constructed such single-peak solutions for general nonlinearities by a new variational method. Byeon, Zhang and Zou \cite{BZZ1} extended the results of \cite{B2} to the critical case. 
 He and Zhang \cite{HZ1}  constructed similar concentrating solutions when $f$ is of critical growth and $\Omega$ is not necessarily bounded. 

\section{The reduction of the problem}	
 Before setting up the reduction framework, we collect several preliminary results concerning the nonlocal term and the ground states of \eqref{Choquard}. We begin with the Hardy--Littlewood--Sobolev (HLS) inequality.
	\begin{Prop}\label{pro1.1} (HLS inequality  \cite{LL1})
		Let $t,\,r>1$ and $0<\mu <N$ be such that $\frac{1}{t}+\frac{\mu}{N}+\frac{1}{r}=2$.
		Then there is a constant $C(N,\mu,t)$ such that, for $f\in L^{t}(\R^N)$
		and $h\in L^{r}(\R^N)$,  
		$$
		\left|\int_{\R^{N}}\int_{\R^{N}}\frac{f(x)h(y)}{|x-y|^{\mu}}dxdy\right|
		\leq C(N,\mu,t) \left\|f\right\|    _{L^t(\R^N)} \left\|h\right\|  _{L^r(\R^N)}.
		$$
	\end{Prop}

	We next recall the decay estimates for ground states that will be used in the reduction argument.
	\begin{lem}\label{Decay}
		(Decay) Let $N\geq3$, $\mu\in(0,N)$ and $2<p<\frac{2N-\mu}{N-2}$. If $w\in W^{1,2}(\mathbb{R}^N)$ is a nonnegative ground state of the Choquard equation \eqref{Choquard}, then
		\begin{equation*}
			\lim_{\left|x\right|\to\infty} w(x)\left|x\right|^{\frac{N-1}{2}}e^{\left|x\right|}\in(0,\infty)
		\end{equation*}
		and
		\begin{equation*}
			\lim_{\left|x\right|\to\infty}\left|\nabla w(x)\right|\left|x\right|^{\frac{N-1}{2}}e^{\left|x\right|}\in(0,\infty).
		\end{equation*}
	\end{lem}
	\begin{Rem}
		The decay estimate for $w$ under the optimal condition on $p$, as well as the positivity of $w$ and its radial symmetry up to a translation, follows from \cite{MS1}; after a translation we write $w=w(r)$. The gradient estimate follows from the decay of $w$ by an elementary ODE argument. Set $u(r):=r^{\frac{N-1}{2}}w(r)$ and $V(r):=\big(|\cdot|^{-\mu}*w^p\big)(r)\,w^{p-2}(r)$. Then
		\begin{equation*}
			u''=\big(1+\theta(r)\big)u,\qquad \theta(r):=\frac{(N-1)(N-3)}{4r^2}-V(r),
		\end{equation*}
		and $\theta(r)\to0$ as $r\to\infty$, since $|\cdot|^{-\mu}*w^p$ is bounded, $w(r)\to0$ and $p>2$. Hence $u''>0$ for large $r$, and since $u>0$ and $u(r)\to0$, we have $u'<0$ and $u'(r)\to0$.
		The function $E:=(u')^2-u^2$ satisfies $E'=2\theta\,uu'$ and $E(r)\to0$, so
		\begin{equation*}
			|E(r)|=\left|\int_r^\infty 2\theta\,uu'\,ds\right|\leq \sup_{s\geq r}|\theta(s)|\int_r^\infty(-2uu')\,ds=\sup_{s\geq r}|\theta(s)|\,u(r)^2 .
		\end{equation*}
		Thus $(u'/u)^2\to1$, and since $u'<0$, $u'/u\to-1$. Therefore
		\begin{equation*}
			\frac{w'(r)}{w(r)}=\frac{u'(r)}{u(r)}-\frac{N-1}{2r}\to-1 .
		\end{equation*}
		Combined with the asymptotics of $w$, this gives the asymptotics of $|\nabla w|=|w'|$ in Lemma \ref{Decay}.
	\end{Rem}

	We conclude these preliminaries by recalling the following uniqueness and nondegeneracy result discussed in the Introduction.
	\begin{lem}\label{Uniqueness and Nondegeneracy1}
		(Nondegeneracy)
		Assume that $N$, $\mu$ and $p$ satisfy \eqref{H}. Then $w_0$ is nondegenerate, that is, every solution $\xi\in H^1(\mathbb{R}^N)$ of $L\xi=0$ is of the form $\xi=\sum_{i=1}^{N}b_i\partial_i w_0$ with $b_i\in\mathbb{R}$.
	\end{lem}
	
	\begin{Rem*}
		Lemma \ref{Uniqueness and Nondegeneracy1} follows from \cite[Theorem 1.2]{FLZ}; see the discussion following \eqref{Ldef}. Among published results, Lemma \ref{Uniqueness and Nondegeneracy1} is known for ground states in the following regimes:
		\begin{enumerate}
			\item $N=3$, $2<p<3$ and $\mu$ is sufficiently close to $3$ \cite{S1};
			\item $N\geq3$, $2<p<\frac{2N}{N-2}$ and $\mu$ is sufficiently close to $0$ \cite{S1};
			\item $N=3$, $\mu=1$ and $p\in(2,2+\varsigma)$ for some constant $\varsigma\in(0,\frac{1}{3})$ \cite{X1}.
		\end{enumerate}
		Since each of these regimes lies in \eqref{H}, our results hold in these regimes independently of \cite{FLZ,XZZ}.
	\end{Rem*}
	
With these preliminary results in hand, we now set up the variational framework for the Lyapunov--Schmidt reduction.
The Sobolev space $H_0^1(\Omega_\varepsilon)$ is equipped with the inner product
\begin{equation}
	\langle u,v\rangle
	=\int_{\Omega_\varepsilon}
	\left(\nabla u\cdot\nabla v+uv\right)\,dx,
	\qquad u,v\in H_0^1(\Omega_\varepsilon),
\end{equation}
and the associated norm
\begin{equation}
	\|u\|_{H_0^1(\Omega_\varepsilon)}
	=\langle u,u\rangle^{\frac12}.
\end{equation}
Throughout the remainder of the paper, unless otherwise stated, we write $\|u\|$ for $\|u\|_{H_0^1(\Omega_\varepsilon)}$. 

As explained in Section 1, we look for a solution of the form $$u_\varepsilon=\mathcal{P}_\varepsilon w_P+\nu_{\varepsilon} . $$ Then $\nu_{\varepsilon}=u_\varepsilon-\mathcal{P}_\varepsilon w_P$ satisfies
\begin{equation}\begin{cases}L_\varepsilon \nu_{\varepsilon}=l_\varepsilon+R_\varepsilon(\nu_{\varepsilon}),&\mathrm{~in~}\Omega_\varepsilon,\\\nu_{\varepsilon}\in H_0^1(\Omega_\varepsilon),&\end{cases}\end{equation}
where the linear operator $L_\varepsilon$ is defined by
\begin{equation}
	\begin{split}
		L_{\varepsilon}\nu:=-\Delta \nu+\nu&-p\left(\int_{\Omega_\varepsilon}\frac{(\mathcal{P}_\varepsilon w_P(x))^{p-1}\nu(x)}{|x-y|^{\mu}}dx\right)(\mathcal{P}_\varepsilon w_P(y))^{p-1}\\
		&-(p-1)\left(\int_{\Omega_\varepsilon}\frac{(\mathcal{P}_\varepsilon w_P(x))^{p}}{|x-y|^{\mu}}dx\right)(\mathcal{P}_\varepsilon w_P(y))^{p-2}\nu(y), \end{split}
\end{equation}
while  $l_{\varepsilon}\in H_{0}^{1}(\Omega_{\varepsilon})$ is given by 
\begin{equation}
l_{\varepsilon}:=\left(\int_{\Omega_\varepsilon}\frac{(\mathcal{P}_\varepsilon w_P(x))^{p}}{|x-y|^{\mu}}dx\right)(\mathcal{P}_\varepsilon w_P)^{p-1}-\left(\int_{\mathbb{R}^N}\frac{( w_P(x))^{p}}{|x-y|^{\mu}}dx\right)( w_P)^{p-1},
\end{equation}
and $R_\varepsilon(\nu)$  is given by
\begin{equation}
	\begin{split}
		R_\varepsilon(\nu):=&
		\left(\int_{\Omega_\varepsilon}\frac{(\mathcal{P}_\varepsilon w_P(x)+\nu(x))_+^{p}}{|x-y|^{\mu}}dx\right)(\mathcal{P}_\varepsilon w_P+\nu)_+^{p-1}\\&
		-\left(\int_{\Omega_\varepsilon}\frac{(\mathcal{P}_\varepsilon w_P(x))^{p}}{|x-y|^{\mu}}dx\right)(\mathcal{P}_\varepsilon w_P)^{p-1}
		\\ &-p\left(\int_{\Omega_\varepsilon}\frac{(\mathcal{P}_\varepsilon w_P(x))^{p-1}\nu(x)}{|x-y|^{\mu}}dx\right)(\mathcal{P}_\varepsilon w_P)^{p-1}
		\\& -(p-1)\left(\int_{\Omega_\varepsilon}\frac{(\mathcal{P}_\varepsilon w_P(x))^{p}}{|x-y|^{\mu}}dx\right)(\mathcal{P}_\varepsilon w_P)^{p-2}\nu. 
	\end{split}
\end{equation}

Let 
\begin{equation*}
	H_P=\begin{aligned}\left\{\nu\in H_0^1(\Omega_\varepsilon)\mathrel{\Big|}\left\langle \nu,\frac{\partial \mathcal{P}_\varepsilon w_P}{\partial P_i}\right\rangle=0,\quad i=1,\ldots,N\right\}.\end{aligned}
\end{equation*}
and let $\Pi : H_0^1(\Omega_\varepsilon) \to H_P$ be the orthogonal projection 
\begin{equation}
	\Pi u:=u- \sum_{i=1}^{N}b_{\varepsilon,i}\frac{\partial \mathcal{P}_\varepsilon w_P}{\partial P_i},
\end{equation}
where the coefficients $b_{\varepsilon,i}$ are determined by the condition $\langle \Pi u,\frac{\partial \mathcal{P}_\varepsilon w_P}{\partial P_i}\rangle=0$, $i=1,\cdots,N$, that is,
\begin{equation} \label{ot2}
	\sum_{i=1}^{N}b_{\varepsilon,i}  \langle  \frac{\partial \mathcal{P}_\varepsilon w_P}{\partial P_i},\frac{\partial \mathcal{P}_\varepsilon w_P}{\partial P_j} \rangle =\langle u, \frac{\partial \mathcal{P}_\varepsilon w_P}{\partial P_j} \rangle ,  \quad j=1,\cdots,N . 
\end{equation}
By Lemma \ref{ot}, \eqref{ot2} is solvable, and it follows that
\begin{equation}
	b_{\varepsilon,i} = \sum_{j=1}^{N} a_{\varepsilon,i,j} \langle u, \frac{\partial \mathcal{P}_\varepsilon w_P}{\partial P_j} \rangle,  
\end{equation}
for some constants $a_{\varepsilon,i,j}$.  

The following lemma, which plays an essential role in the reduction argument, shows that $\Pi L_\varepsilon$ is invertible on $H_P$.

\begin{lem}
	\label{L1}
	Given $\delta _0>0$, there exist $\varepsilon_0 >0$ and $\mathfrak{C} >0$ such that for any $\varepsilon\in(0,\varepsilon_0]$ and any $Q=\varepsilon P \in\Om$ with $d=\operatorname{dist}(Q,\partial\Omega)\geq\delta_0$, the operator $\Pi L_\varepsilon $ is bijective on $ H_P$ and
	\begin{equation}\|\Pi L_\varepsilon  \nu\| \geq \mathfrak{C}\|  \nu \| . \end{equation}
\end{lem}
\begin{proof}
	We argue by contradiction. Suppose that there exist $\varepsilon_{n}\to0$, $Q_n=\varepsilon_{n} P_n \in\Om $, with $d_n=\operatorname{dist}(Q_n,\partial\Omega)\geq\delta_0$
and $\nu_{n} \in H_{P_n}$ such that 
\begin{equation}
	\label{linear2}
	\|\Pi L_{\varepsilon_{n}}  \nu_{n}\| \leq \frac{1}{n} \|  \nu_{n} \| .
\end{equation}
Without loss of generality, $\| \nu_{n} \|=1$. By \eqref{linear2}, for any $ \phi \in H_{P_n}$, we have 
\begin{equation}
	\label{linear3}
	\begin{split}
		\left\langle \nu_{n},\phi\right\rangle &-\int_{\Omega_{\varepsilon_{n}}}\int_{\Omega_{\varepsilon_{n}}}\frac{ (p-1)\mathcal{P}_{\varepsilon_{n}} w^{p-2}_{P_n}(x)\nu_{n}(x)\phi(x)\mathcal{P}_{\varepsilon_{n}} w^{p}_{P_n}(y)       }{\left|x-y\right|^{\mu}}dxdy
	\\ & -\int_{\Omega_{\varepsilon_{n}}}\int_{\Omega_{\varepsilon_{n}}}\frac{ p\mathcal{P}_{\varepsilon_{n}} w^{p-1}_{P_n}(x) \nu_{n}(x) \mathcal{P}_{\varepsilon_{n}} w^{p-1}_{P_n}(y) \phi(y)       }{\left|x-y\right|^{\mu}}dxdy
	 \\ &=\langle \Pi L_{\varepsilon_{n}}  \nu_{n},\phi\rangle \leq \frac{1}{n}\|  \nu_{n} \|\|  \phi \| =\frac{1}{n}\|  \phi \|.
	\end{split}
\end{equation}
Taking $\phi =\nu_{n}$ in \eqref{linear3},  we obtain 
\begin{equation}
	\label{linear5}
	\begin{split}
			\left\langle \nu_{n}, \nu_{n}\right\rangle &-\int_{\Omega_{\varepsilon_{n}}}\int_{\Omega_{\varepsilon_{n}}}\frac{ (p-1)\mathcal{P}_{\varepsilon_{n}} w^{p-2}_{P_n}(x)\nu^2_n(x)\mathcal{P}_{\varepsilon_{n}} w^{p}_{P_n}(y)       }{\left|x-y\right|^{\mu}}dxdy
	\\& -\int_{\Omega_{\varepsilon_{n}}}\int_{\Omega_{\varepsilon_{n}}}\frac{ p \mathcal{P}_{\varepsilon_{n}} w^{p-1}_{P_n}(x) \nu_{n}(x) \mathcal{P}_{\varepsilon_{n}} w^{p-1}_{P_n}(y) \nu_{n}(y)       }{\left|x-y\right|^{\mu}}dxdy \leq \frac{1}{n}.
	\end{split}
\end{equation}
Let $\overline{\nu}_n(x):=\nu_{n}(x+P_n)$. Then  $$\int_{\mathbb{R}^N} \left( \left| \nabla \overline{\nu}_n  \right|^2+ \overline{\nu}_n^2\right)dx \leq C. $$ Up to a subsequence, 
$$  \overline{\nu}_n\rightharpoonup \nu^* \quad \text{weakly  in} \quad H^1(\mathbb{R}^N) ,          $$
and
$$  \overline{\nu}_n\to \nu^* \quad \text{strongly  in} \quad L^q_{loc}(\mathbb{R}^N)  \quad \text{for all } 1\leq q <2^*   .   $$

We first prove that $\nu^* \in  H^1(\mathbb{R}^N)$ satisfies
\begin{equation}
	\label{linear4}
	-\Delta \nu+\nu -(p-1)\int_{\mathbb{R}^N}\frac{w_0^p(y)}{\left|x-y\right|^{\mu}}dyw_0^{p-2}\nu
	-p\int_{\mathbb{R}^N}\frac{w_0^{p-1}(y)\nu(y)}{\left|x-y\right|^{\mu}}dyw_0^{p-1}=0. 
\end{equation}
For any $\phi \in H_0^1(\Omega_{\varepsilon_{n}}) $, we write 
\begin{equation}
\phi =\Pi \phi + \sum_{i=1}^{N}b_{{\varepsilon_{n}},i}\frac{\partial \mathcal{P}_{\varepsilon_{n}} w_{P_n}}{\partial P_i}, \end{equation} with 
\begin{equation*}
	b_{{\varepsilon_{n}},i} = \sum_{j=1}^{N} a_{{\varepsilon_{n}},i,j} \langle \phi, \frac{\partial \mathcal{P}_{\varepsilon_{n}} w_{P_n}}{\partial P_j} \rangle,  
\end{equation*}
Then
\begin{equation}\label{esl2}
	\begin{split}
		\left\langle \nu_{n},\phi\right\rangle -\int_{\Omega_{\varepsilon_{n}}}\int_{\Omega_{\varepsilon_{n}}} \frac{ (p-1)\mathcal{P}_{\varepsilon_{n}} w^{p-2}_{P_n}(x)\nu_{n}(x)\phi(x)\mathcal{P}_{\varepsilon_{n}} w^{p}_{P_n}(y)       }{\left|x-y\right|^{\mu}}&dxdy   \\
	 -\int_{\Omega_{\varepsilon_{n}}}\int_{\Omega_{\varepsilon_{n}}} & \frac{ p\mathcal{P}_{\varepsilon_{n}} w^{p-1}_{P_n}(x) \nu_{n}(x) \mathcal{P}_{\varepsilon_{n}} w^{p-1}_{P_n}(y) \phi(y)       }{\left|x-y\right|^{\mu}}dxdy
	 \\ =\langle  L_{\varepsilon_{n}}  \nu_{n},\phi\rangle =\langle  L_{\varepsilon_{n}}  \nu_{n},\Pi \phi\rangle +\sum_{i=1}^{N}b_{{\varepsilon_{n}},i}  \langle  L_{\varepsilon_{n}}  \nu_{n}, \frac{\partial \mathcal{P}_{\varepsilon_{n}} w_{P_n}}{\partial P_i}\rangle  
	 &=\langle  L_{\varepsilon_{n}}  \nu_{n},\Pi \phi\rangle +\sum_{i=1}^{N}\gamma_{{\varepsilon_{n}},i}  \langle  \phi, \frac{\partial \mathcal{P}_{\varepsilon_{n}} w_{P_n}}{\partial P_i}\rangle  
	 \\ =\langle \Pi L_{\varepsilon_{n}}  \nu_{n},\phi\rangle +\sum_{i=1}^{N}\gamma_{{\varepsilon_{n}},i}  \langle  \phi, \frac{\partial \mathcal{P}_{\varepsilon_{n}} w_{P_n}}{\partial P_i}\rangle  
	 =O\left(\frac{1}{n}\right) \left\|\phi\right\| &+\sum_{i=1}^{N}\gamma_{{\varepsilon_{n}},i}  \langle  \phi, \frac{\partial \mathcal{P}_{\varepsilon_{n}} w_{P_n}}{\partial P_i}\rangle , 
	\end{split}
\end{equation}
for some constants $\gamma_{{\varepsilon_{n}},i}$. 

In order to estimate  $\gamma_{{\varepsilon_{n}},i} $, we take $\phi=\frac{\partial \mathcal{P}_{\varepsilon_{n}} w_{P_n}}{\partial P_j}$ in \eqref{esl2} to obtain
\begin{equation}\label{esl3}
	\begin{split}
		\sum_{i=1}^{N}\gamma_{{\varepsilon_{n}},i}  \langle \frac{\partial \mathcal{P}_{\varepsilon_{n}} w_{P_n}}{\partial P_j}, \frac{\partial \mathcal{P}_{\varepsilon_{n}} w_{P_n}}{\partial P_i}\rangle &= \left\langle \nu_{n},\frac{\partial \mathcal{P}_{\varepsilon_{n}}w_{P_n}}{\partial P_j}      \right\rangle \\& -\int_{\Omega_{\varepsilon_{n}}}\int_{\Omega_{\varepsilon_{n}}}\frac{ (p-1)\mathcal{P}_{\varepsilon_{n}} w^{p-2}_{P_n}(x)\nu_{n}(x)\frac{\partial \mathcal{P}_{\varepsilon_{n}}w_{P_n}}{\partial P_j}(x)\mathcal{P}_{\varepsilon_{n}} w^{p}_{P_n}(y)       }{\left|x-y\right|^{\mu}}dxdy
	  \\& -\int_{\Omega_{\varepsilon_{n}}}\int_{\Omega_{\varepsilon_{n}}}\frac{ p\mathcal{P}_{\varepsilon_{n}} w^{p-1}_{P_n}(x) \nu_{n}(x) \mathcal{P}_{\varepsilon_{n}} w^{p-1}_{P_n}(y) \frac{\partial \mathcal{P}_{\varepsilon_{n}} w_{P_n}}{\partial P_j}(y)       }{\left|x-y\right|^{\mu}}dxdy
		+O\left(\frac{1}{n}\right)\left\|\frac{\partial \mathcal{P}_{\varepsilon_{n}} w_{P_n}}{\partial P_j} \right\|. 
	\end{split}
\end{equation}
Testing \eqref{eqpwpartial} (with $P=P_n$, $i=j$) against $\nu_n$, we obtain
\begin{equation*}
	\begin{split}
		\left\langle \nu_{n},\frac{\partial \mathcal{P}_{\varepsilon_{n}}w_{P_n}}{\partial P_j}      \right\rangle
		=&\int_{  \mathbb{R}^N   }\int_{\Omega_{\varepsilon_{n}}}\frac{ (p-1) w^{p-2}_{P_n}(x)\nu_{n}(x)\frac{\partial w_{P_n}}{\partial P_j}(x) w^{p}_{P_n}(y)       }{\left|x-y\right|^{\mu}}dxdy
	  \\& + \int_{\mathbb{R}^N}\int_{\Omega_{\varepsilon_{n}}}\frac{ p w^{p-1}_{P_n}(x) \nu_{n}(x) w^{p-1}_{P_n}(y) \frac{\partial  w_{P_n}}{\partial P_j}(y)     }  {\left|x-y\right|^{\mu}}dxdy.
	\end{split}
\end{equation*}
Hence the right-hand side of \eqref{esl3} equals $F_1+\cdots+F_8+O(\frac1n)$, where
\begin{align*}
	F_1&=p\int_{\mathbb{R}^N\setminus\Omega_{\varepsilon_n}}\int_{\Omega_{\varepsilon_n}}\frac{w^{p-1}_{P_n}(x)\nu_n(x)w^{p-1}_{P_n}(y)\frac{\partial w_{P_n}}{\partial P_j}(y)}{|x-y|^{\mu}}dxdy,\\
	F_2&=p\int_{\Omega_{\varepsilon_n}}\int_{\Omega_{\varepsilon_n}}\frac{\left(w^{p-1}_{P_n}-\mathcal{P}_{\varepsilon_n}w^{p-1}_{P_n}\right)(x)\nu_n(x)w^{p-1}_{P_n}(y)\frac{\partial w_{P_n}}{\partial P_j}(y)}{|x-y|^{\mu}}dxdy,\\
	F_3&=p\int_{\Omega_{\varepsilon_n}}\int_{\Omega_{\varepsilon_n}}\frac{\mathcal{P}_{\varepsilon_n}w^{p-1}_{P_n}(x)\nu_n(x)\left(w^{p-1}_{P_n}-\mathcal{P}_{\varepsilon_n}w^{p-1}_{P_n}\right)(y)\frac{\partial w_{P_n}}{\partial P_j}(y)}{|x-y|^{\mu}}dxdy,\\
	F_4&=p\int_{\Omega_{\varepsilon_n}}\int_{\Omega_{\varepsilon_n}}\frac{\mathcal{P}_{\varepsilon_n}w^{p-1}_{P_n}(x)\nu_n(x)\mathcal{P}_{\varepsilon_n}w^{p-1}_{P_n}(y)\frac{\partial \varphi_{P_n}}{\partial P_j}(y)}{|x-y|^{\mu}}dxdy,\\
	F_5&=(p-1)\int_{\mathbb{R}^N\setminus\Omega_{\varepsilon_n}}\int_{\Omega_{\varepsilon_n}}\frac{w^{p-2}_{P_n}(x)\nu_n(x)\frac{\partial w_{P_n}}{\partial P_j}(x)w^{p}_{P_n}(y)}{|x-y|^{\mu}}dxdy,\\
	F_6&=(p-1)\int_{\Omega_{\varepsilon_n}}\int_{\Omega_{\varepsilon_n}}\frac{w^{p-2}_{P_n}(x)\nu_n(x)\frac{\partial w_{P_n}}{\partial P_j}(x)\left(w^{p}_{P_n}-\mathcal{P}_{\varepsilon_n}w^{p}_{P_n}\right)(y)}{|x-y|^{\mu}}dxdy,\\
	F_7&=(p-1)\int_{\Omega_{\varepsilon_n}}\int_{\Omega_{\varepsilon_n}}\frac{\left(w^{p-2}_{P_n}-\mathcal{P}_{\varepsilon_n}w^{p-2}_{P_n}\right)(x)\nu_n(x)\frac{\partial w_{P_n}}{\partial P_j}(x)\mathcal{P}_{\varepsilon_n}w^{p}_{P_n}(y)}{|x-y|^{\mu}}dxdy,\\
	F_8&=(p-1)\int_{\Omega_{\varepsilon_n}}\int_{\Omega_{\varepsilon_n}}\frac{\mathcal{P}_{\varepsilon_n}w^{p-2}_{P_n}(x)\nu_n(x)\frac{\partial \varphi_{P_n}}{\partial P_j}(x)\mathcal{P}_{\varepsilon_n}w^{p}_{P_n}(y)}{|x-y|^{\mu}}dxdy.
\end{align*}
By the H{\"o}lder inequality, the HLS inequality and Lemma \ref{Decay}, we obtain
\begin{equation*}
	\begin{split}
		F_1&=O \left(  \left\|  w^{p-1}_{P_n} \nu_{n} \right\|_{L^{\frac{2N}{2N-\mu}}(  \Omega_{\varepsilon_{n}})}    
	\left\| w^{p-1}_{P_n}\frac{\partial  w_{P_n}}{\partial P_j} \right\|_{L^{\frac{2N}{2N-\mu}}(\mathbb{R}^N \backslash \Omega_{\varepsilon_{n}})}    \right) 
		= O \left(  \left\|   \nu_{n} \right\| e^{-\frac{pd_n}{\varepsilon_n}}   \right)
		=o\left(1\right),
	\end{split}
\end{equation*}
where the second norm is $O(e^{-pd_n/\varepsilon_n})$ by \eqref{tailgrad}.
For $F_2$, $F_3$, $F_6$ and $F_7$, we use Lemmas \ref{es4} and \ref{es5} and the fact that $0<\mathcal{P}_{\varepsilon} w_{P}<w_{P}$, which give $0\leq w_{P}^{q}-\mathcal{P}_{\varepsilon}w_{P}^{q}\leq C\left(\mathcal{P}_{\varepsilon}w_{P}^{q-1}\varphi_P+\varphi_P^{q}\right)$ if $q\geq1$ and $0\leq w_{P}^{q}-\mathcal{P}_{\varepsilon}w_{P}^{q}\leq \varphi_P^{q}$ if $0<q<1$. For example,
\begin{equation*}
	F_2
	=O \left(   \left\|  \mathcal{P}_{\varepsilon_{n}} w^{p-2}_{P_n} \varphi_{P_n}+\varphi_{P_n} ^{p-1}  \right\|_{L^{\frac{2N}{N-\mu}}(  \Omega_{\varepsilon_{n}})}   \left\|   \nu_{n} \right\|_{L^{2}(  \Omega_{\varepsilon_{n}})}    \right)
	=o\left(1\right).
\end{equation*}
For $F_4$ and $F_8$, we use, in addition, the bound $\left|\frac{\partial\varphi_P}{\partial P_j}\right|\leq C\varphi_P$ from Proposition \ref{esphi}. For example,
\begin{equation*}
	F_4=O\left(\left\|w^{p-1}_{P_n}\right\|_{L^{\frac{2N}{N-\mu}}(\Omega_{\varepsilon_n})}\left\|\nu_n\right\|_{L^{2}(\Omega_{\varepsilon_n})}\left\|w^{p-1}_{P_n}\varphi_{P_n}\right\|_{L^{\frac{2N}{2N-\mu}}(\Omega_{\varepsilon_n})}\right)=o(1).
\end{equation*}
Finally, $F_5$ is estimated in the same way as $F_1$. Therefore $F_k=o(1)$ for $k=1,\dots,8$.
Consequently,   \eqref{esl3}  becomes
\begin{equation}
	\sum_{i=1}^{N}\gamma_{{\varepsilon_{n}},i}  \langle \frac{\partial \mathcal{P}_{\varepsilon_{n}} w_{P_n}}{\partial P_j}, \frac{\partial \mathcal{P}_{\varepsilon_{n}} w_{P_n}}{\partial P_i}\rangle
		=  o\left(1\right),    \quad j=1,\cdots,N ,
\end{equation}
which, together with Lemma \ref{ot}, gives
\begin{equation} \label{esgamma}
	\gamma_{{\varepsilon_{n}},i} 
		=  o\left(1\right),  \quad i=1,\cdots,N . 
\end{equation} 
Inserting \eqref{esgamma} into \eqref{esl2}, we obtain
\begin{equation} \label{esl6}
	\begin{split}
		\left\langle \nu_{n},\phi\right\rangle -&\int_{\Omega_{\varepsilon_{n}}}\int_{\Omega_{\varepsilon_{n}}} \frac{ (p-1)\mathcal{P}_{\varepsilon_{n}} w^{p-2}_{P_n}(x)\nu_{n}(x)\phi(x)\mathcal{P}_{\varepsilon_{n}} w^{p}_{P_n}(y)       }{\left|x-y\right|^{\mu}}dxdy   \\
	 -&\int_{\Omega_{\varepsilon_{n}}}\int_{\Omega_{\varepsilon_{n}}} \frac{ p\mathcal{P}_{\varepsilon_{n}} w^{p-1}_{P_n}(x) \nu_{n}(x) \mathcal{P}_{\varepsilon_{n}} w^{p-1}_{P_n}(y) \phi(y)       }{\left|x-y\right|^{\mu}}dxdy
	  =o\left(1\right)\left\|\phi\right\|,    \quad \phi \in H_0^1(\Omega_{\varepsilon_{n}}). 
	\end{split}
\end{equation}
Moreover, arguing as for $F_2$ and $F_4$, we may replace $\mathcal{P}_{\varepsilon_n}w_{P_n}$ by $w_{P_n}$ in both double integrals of \eqref{esl6}, with an error $o(1)\left\|\phi\right\|$. Consequently,
\begin{equation}\label{esl7}
	\begin{split}
		\left\langle \nu_{n},\phi\right\rangle -&\int_{\Omega_{\varepsilon_{n}}}\int_{\Omega_{\varepsilon_{n}}} \frac{ (p-1) w^{p-2}_{P_n}(x)\nu_{n}(x)\phi(x) w^{p}_{P_n}(y)       }{\left|x-y\right|^{\mu}}dxdy   \\
	 -&\int_{\Omega_{\varepsilon_{n}}}\int_{\Omega_{\varepsilon_{n}}} \frac{ p w^{p-1}_{P_n}(x) \nu_{n}(x)  w^{p-1}_{P_n}(y) \phi(y)       }{\left|x-y\right|^{\mu}}dxdy
	  =o\left(1\right)\left\|\phi\right\|,    \quad  \forall\phi \in H_0^1(\Omega_{\varepsilon_{n}}). 
	\end{split}
\end{equation}
Let $\overline{\phi}_n(x):=\phi(x+P_n)$. Recalling that $\overline{\nu}_n(x)=\nu_{n}(x+P_n)$, we obtain
\begin{equation}\label{esl10}
	\begin{split}
		\int_{\Omega_{\varepsilon_{n},P_n}} \left(\nabla \overline{\nu}_n(x)\cdot \nabla \overline{\phi}_n(x) +\overline{\nu}_n(x) \overline{\phi}_n(x)\right) dx -\int_{\Omega_{\varepsilon_{n},P_n}} \int_{\Omega_{\varepsilon_{n},P_n}}  \frac{ (p-1) w^{p-2}_{0}(x) \overline{\nu}_n(x)  \overline{\phi}_n(x) w^{p}_{0}(y)       }{\left|x-y\right|^{\mu}}dxdy
		\\ -\int_{\Omega_{\varepsilon_{n},P_n}} \int_{\Omega_{\varepsilon_{n},P_n}}
		\frac{ p w^{p-1}_{0}(x) \overline{\nu}_n(x)  w^{p-1}_{0}(y)  \overline{\phi}_n(y)       }{\left|x-y\right|^{\mu}}dxdy 
		=o\left(1\right)\left\|\overline{\phi}_n\right\|,    \quad \forall \overline{\phi}_n \in H_0^1(\Omega_{\varepsilon_{n},P_n}) ,  
	\end{split}
\end{equation}  
where $\Omega_{\varepsilon_{n},P_n}:=\left\{ x|x+P_n\in \Omega_{\varepsilon_{n}}  \right\}$. Since $d_n/\varepsilon_n\to\infty$, every $\phi\in C_c^\infty(\mathbb{R}^N)$ is an admissible test function in \eqref{esl10} for $n$ large. Since $\overline{\nu}_n\rightharpoonup\nu^*$ in $H^1(\mathbb{R}^N)$ and $w_0$ decays exponentially, by taking the limit as $n\to \infty$ in \eqref{esl10} and arguing by density, we find that   $\nu^* \in  H^1(\mathbb{R}^N)$  satisfies \eqref{linear4}.  By the nondegeneracy of $w_0$ (Lemma \ref{Uniqueness and Nondegeneracy1}), we deduce that
\begin{equation}
	\nu^* =\sum _{i=1}^{N}b_i\partial_i w_{0}, \quad  b_i\in \mathbb{R}.
\end{equation}
On the other hand, since $\nu_{n} \in H_{P_n}$, it is easy to check that
$$ \langle \nu^*,  \partial_i w_{0}\rangle_{ H^1(\mathbb{R}^N) } =0      .   $$
This shows that $\nu^*=0$. 

Using the HLS inequality, we have  
\begin{equation}
	\label{linear6}
	\begin{split}
		\left|\int_{\Omega_{\varepsilon_{n}}}\int_{\Omega_{\varepsilon_{n}}}\frac{ p\mathcal{P}_{\varepsilon_{n}}w_{P_n}^{p-1}(x)\nu_{n}(x)\mathcal{P}_{\varepsilon_{n}}w_{P_n}^{p-1}(y) \nu_{n}(y)       }{\left|x-y\right|^{\mu}}dxdy\right|
		 \leq C_{N,\mu,p} \left(\int_{\Omega_{\varepsilon_{n}}}(\mathcal{P}_{\varepsilon_{n}}w_{P_n}^{p-1}\nu_{n})^{\frac{2N}{2N-\mu}}\right)^{\frac{2N-\mu}{N}}. 
	\end{split}
\end{equation}
For each fixed $R >0$, using the H{\"o}lder inequality, the Sobolev embedding, Lemma \ref{Decay} and the fact that $0<\mathcal{P}_{\varepsilon} w_{P}<w_{P}$, we obtain
\begin{equation}
	\label{linear7}
	\begin{split}
		&\left(\int_{\Omega_{\varepsilon_{n}}}(\mathcal{P}_{\varepsilon_{n}}w_{P_n}^{p-1}\nu_{n})^{\frac{2N}{2N-\mu}}\right)^{\frac{2N-\mu}{N}}  \leq \left(\int_{\Omega_{\varepsilon_{n}} \backslash B_R(P_n)}(\mathcal{P}_{\varepsilon_{n}}w_{P_n}^{p-1}\nu_{n})^{\frac{2N}{2N-\mu}}\right)^{\frac{2N-\mu}{N}}+ 
		\left(\int_{B_R(P_n)}(\mathcal{P}_{\varepsilon_{n}}w_{P_n}^{p-1}\nu_{n})^{\frac{2N}{2N-\mu}}\right)^{\frac{2N-\mu}{N}}\\
		& \leq C \left(  \left(\int_{\Omega_{\varepsilon_{n}} \backslash B_R(P_n)}\mathcal{P}_{\varepsilon_{n}}w_{P_n}^{\frac{2(p-1)N}{N-\mu +2}}\right)^{\frac{N-\mu +2}{N}}\left(\int_{\Omega_{\varepsilon_{n}} \backslash B_R(P_n)}\nu_{n}^{2^*}\right)^{\frac{2}{2^*}}  +\left(\int_{B_R(P_n)}\mathcal{P}_{\varepsilon_{n}}w_{P_n}^{\frac{2(p-1)N}{N-\mu}}\right)^{\frac{N-\mu}{N}} \int_{B_R(P_n)} \nu_{n}^2                   \right) \\
		& \leq C \left(  e^{-R}\|\nu_{n} \|^2_{H^1_{0}(\Omega_{\varepsilon_{n}})}  +  \|\nu_{n} \|^2_{L^2(B_R(P_n))}      \right)  \leq C \left(  e^{-R}  +    o(1)    \right).
	\end{split}
\end{equation}
and 
\begin{equation}
	\label{linear8}
	\begin{split}
		&\left|\int_{\Omega_{\varepsilon_{n}}}\int_{\Omega_{\varepsilon_{n}}}\frac{ \mathcal{P}_{\varepsilon_{n}}w_{P_n}^{p-2}(x)\nu^2_n(x)\mathcal{P}_{\varepsilon_{n}}w_{P_n}^{p}(y)       }{\left|x-y\right|^{\mu}}dxdy  \right| 
		\leq C \left|\int_{\Omega_{\varepsilon_{n}}}\int_{\Omega_{\varepsilon_{n}}}\frac{ \nu^2_n(x)\mathcal{P}_{\varepsilon_{n}}w_{P_n}^{p}(y)       }{\left|x-y\right|^{\mu}}dxdy  \right|
		\\   &    \leq C \left(      \int_{\Omega_{\varepsilon_{n}}}\int_{ B_{2R}(P_n)}\frac{ \nu^2_n(x)\mathcal{P}_{\varepsilon_{n}}w_{P_n}^{p}(y)       }{\left|x-y\right|^{\mu}}dxdy   + \int_{ B_R(P_n)}\int_{\Omega_{\varepsilon_{n}} \backslash B_{2R}(P_n)}\frac{ \nu^2_n(x)\mathcal{P}_{\varepsilon_{n}}w_{P_n}^{p}(y)       }{\left|x-y\right|^{\mu}}dxdy   \right)
		 \\&   +  C   \int_{\Omega_{\varepsilon_{n}} \backslash B_R(P_n)}\int_{\Omega_{\varepsilon_{n}} \backslash B_{2R}(P_n)}\frac{ \nu^2_n(x)\mathcal{P}_{\varepsilon_{n}}w_{P_n}^{p}(y)       }{\left|x-y\right|^{\mu}}dxdy            
		 \\ &\leq C \left[  \left(\int_{\Omega_{\varepsilon_{n}} }\mathcal{P}_{\varepsilon_{n}}w_{P_n}^{\frac{2pN}{2N-\mu }}\right)^{\frac{2N-\mu} {2N}}    \left(\int_{  B_{2R}(P_n)}\nu_{n}^{\frac{4N}{2N-\mu}}\right)^{\frac{2N-\mu}{2N}}       +   \int_{ B_R(P_n)}\int_{\Omega_{\varepsilon_{n}} \backslash B_{2R}(P_n)}\frac{ \nu^2_n(x)\mathcal{P}_{\varepsilon_{n}}w_{P_n}^{p}(y)       }{R^{\mu}}dxdy             \right]   
		 \\ &  + C     \left(\int_{\Omega_{\varepsilon_{n}} \backslash B_R(P_n) }\mathcal{P}_{\varepsilon_{n}}w_{P_n}^{\frac{2pN}{2N-\mu }}\right)^{\frac{2N-\mu} {2N}}    \left(\int_{  \Omega_{\varepsilon_{n}} \backslash B_{2R}(P_n)}\nu_{n}^{\frac{4N}{2N-\mu}}\right)^{\frac{2N-\mu}{2N}}     
	 \leq  C \left(o(1)+\frac{1}{R^\mu}    +e^{-R}           \right). 
	\end{split}
\end{equation}
Taking the estimates \eqref{linear6}--\eqref{linear8} into \eqref{linear5},  we get
\begin{equation}
	\|\nu_{n}\|^2 \leq \frac{1}{n}+C(e^{-R}+\frac{1}{R^\mu}+o(1)). 
\end{equation}
This is a contradiction to $\|  \nu_{n} \|=1$ if $R$ is chosen large enough.
This completes the proof.
\end{proof}

We apply the contraction mapping theorem to carry out the reduction by solving 
 $$\Pi L_\varepsilon \nu_{\varepsilon}=\Pi l_\varepsilon+ \Pi R_\varepsilon(\nu_{\varepsilon}), \quad \nu_{\varepsilon} \in  H_P,
 $$ which is a perturbation of 
the following problem:
\begin{equation*}
	\Pi L_\varepsilon \nu_{\varepsilon}=\Pi l_\varepsilon,\quad \nu_{\varepsilon} \in H_P.
\end{equation*}
So we need to estimate  $\| l_\varepsilon   \|$ 
and  $\| R_\varepsilon(\nu) \|$. 
\begin{lem}\label{esl}
	Given $\delta_0 >0  $  and $\delta >0$, there exists $$\varepsilon_1=\varepsilon_1(\delta,\delta_0,p,\mu,\Omega)>0$$
	such that for all $0<\varepsilon<\varepsilon_1$ and all $d\geq\delta_0$, we have
	$$  \| l_\varepsilon   \| \leq C   e^{-    \frac{{\min\left\{{p-1},2\right\} }d}{\varepsilon}+\frac{\delta }{\varepsilon}}  . $$
\end{lem}

\begin{proof}
	Recall that 
	\begin{equation}\label{lesplit}
	\begin{split}
	\left\langle l_\varepsilon ,\gamma \right\rangle =&
	\int_{\Omega_{\varepsilon}}\int_{\Omega_{\varepsilon}}\frac{\mathcal{P}_{\varepsilon}w_{P}^{p-1}(x) \gamma   (x) \mathcal{P}_{\varepsilon}w_{P}^{p}(y)}{\left|x-y\right|^{\mu}}dxdy
	-\int_{\mathbb{R}^N} \int_{\Omega_{\varepsilon}}\frac{w_{P}^p(y)w_{P}^{p-1}(x) \gamma   (x)}{\left|x-y\right|^{\mu}}dxdy
	\\ =&\int_{\Omega_{\varepsilon}}\int_{\Omega_{\varepsilon}}\frac{\mathcal{P}_{\varepsilon}w_{P}^{p-1}(x) \gamma   (x) \mathcal{P}_{\varepsilon}w_{P}^{p}(y)}{\left|x-y\right|^{\mu}}-
	\frac{w_{P}^{p-1}(x) \gamma   (x) \mathcal{P}_{\varepsilon}w_{P}^{p}(y)}{\left|x-y\right|^{\mu}}dxdy
	\\& +\int_{\Omega_{\varepsilon}}\int_{\Omega_{\varepsilon}}
	\frac{w_{P}^{p-1}(x) \gamma   (x) \mathcal{P}_{\varepsilon}w_{P}^{p}(y)}{\left|x-y\right|^{\mu}}
	-\frac{w_{P}^{p-1}(x) \gamma   (x) w_{P}^{p}(y)}{\left|x-y\right|^{\mu}}dxdy
	\\&-\int_{\mathbb{R}^N \backslash \Omega_{\varepsilon}} \int_{\Omega_{\varepsilon}}\frac{w_{P}^p(y)w_{P}^{p-1}(x) \gamma   (x)}{\left|x-y\right|^{\mu}}dxdy.
\end{split}
\end{equation}
Each of the three terms in \eqref{lesplit} contains either $w_P^p$ on $\mathbb{R}^N\setminus\Omega_\varepsilon$ or a difference $w_P^q-\mathcal{P}_\varepsilon w_P^q$, which is controlled by $\varphi_P$. Since the Riesz potential $|\cdot|^{-\mu}*w_P^p$ decays only polynomially, we never use its pointwise decay; instead, we estimate each term by the HLS inequality, and the exponential smallness comes from the norm of this factor, which is of order $e^{-\frac{pd}{\varepsilon}}$ by \eqref{tailwp}, or $e^{-\frac{\min\{p-1,2\}d}{\varepsilon}+\frac{\delta}{\varepsilon}}$, $e^{-\frac{2d}{\varepsilon}+\frac{\delta}{\varepsilon}}$ by Lemmas \ref{es4} and \ref{es5}.
By the HLS inequality, the H{\"o}lder inequality and the Sobolev embedding theorem, we have 

\begin{equation}
	\begin{split}
	\int_{\mathbb{R}^N \backslash \Omega_{\varepsilon}} \int_{\Omega_{\varepsilon}}\frac{w_{P}^p(y)w_{P}^{p-1}(x) \gamma   (x)}{\left|x-y\right|^{\mu}}dxdy&=
	O\left( \left\|w_{P}^{p-1}     \gamma    \right\|_{L^{\frac{2N}{2N-\mu}}(\Omega_{\varepsilon})} 
	\left\|w_{P}^{p}        \right\|_{L^{\frac{2N}{2N-\mu}}(\mathbb{R}^N \backslash \Omega_{\varepsilon})}   \right)	
	\\ &=    O\left( \left\|w_{P}^{p-1}      \right\|_{L^{\frac{2N}{N-\mu}}(\Omega_{\varepsilon})} 
      \left\|   \gamma     \right\|_{H_0^1(\Omega_{\varepsilon})}
	\left\|w_{P}^{p}        \right\|_{L^{\frac{2N}{2N-\mu}}(\mathbb{R}^N \backslash \Omega_{\varepsilon})}   \right)	
	\\&=O \left( e^{-pd/\varepsilon}   \right)  \left\|   \gamma     \right\|_{H_0^1(\Omega_{\varepsilon})},
	\end{split}
\end{equation}
since, by Lemma \ref{Decay} and $\mathbb{R}^N\setminus\Omega_\varepsilon\subset\{|x-P|\geq d/\varepsilon\}$,
\begin{equation}\label{tailwp}
	\begin{split}
		\left\|w_{P}^{p}        \right\|_{L^{\frac{2N}{2N-\mu}}(\mathbb{R}^N \backslash \Omega_\varepsilon)} &\leq C
		\left(\int_{\mathbb{R}^N \backslash \Omega_\varepsilon}\left(\frac{e^{-|x-P|}}{|x-P|^{(N-1)/2}}\right)   ^{\frac{2Np}{2N-\mu}}   dx \right)  ^{\frac{2N-\mu}{2N}}   \\
		&\leq C
		\left(\int_{\frac{d}{\varepsilon}}^{+\infty }\left(\frac{e^{-r}}{r^{(N-1)/2}}\right)   ^{\frac{2Np}{2N-\mu}} r^{N-1}  dr \right) ^{\frac{2N-\mu}{2N}}
		\leq C e^{-\frac{pd}{\varepsilon}}.
	\end{split}
\end{equation}
On the other hand, by Lemma \ref{es5} and the fact that $0<\mathcal{P}_{\varepsilon} w_{P}<w_{P}$,  we have
\begin{equation*}
	\begin{split}
	&\int_{\Omega_{\varepsilon}} \int_{\Omega_{\varepsilon}}\frac{\mathcal{P}_{\varepsilon}w_{P}^p(y)   \left( w_{P}^{p-1}(x)- \mathcal{P}_{\varepsilon}w_{P}^{p-1}(x)     \right) \gamma   (x)}{\left|x-y\right|^{\mu}}dxdy
	\\ \leq &C \int_{\Omega_{\varepsilon}} \int_{\Omega_{\varepsilon}}\frac{w_{P}^p(y)   \left( \mathcal{P}_{\varepsilon}w_{P}^{p-2}(x)\varphi_P (x)+\varphi_P ^{p-1}     \right) \gamma   (x)}{\left|x-y\right|^{\mu}}dxdy
	\\ \leq& C  \left\|    w_{P}^p  \right\|_{L^{\frac{2N}{2N-\mu}}(\Omega_{\varepsilon})}
	 \left(   \left\|w_{P}^{p-2}     \varphi_P   \right\|_{L^{\frac{2N}{N-\mu}}(\Omega_{\varepsilon})} +
	  \left\|     \varphi_P ^{p-1}  \right\|_{L^{\frac{2N}{N-\mu}}(\Omega_{\varepsilon})} \right) \left\|     \gamma    \right\|_{L^{2}(\Omega_{\varepsilon})} 
	  \\  =&O(e^{-    \frac{{\min\left\{{p-1},2\right\} }d}{\varepsilon}+\frac{\delta }{\varepsilon}})  \left\|   \gamma     \right\|_{H_0^1(\Omega_{\varepsilon})},
	\end{split}
\end{equation*}
and 
\begin{equation*}
	\begin{split}
	&\int_{\Omega_{\varepsilon}} \int_{\Omega_{\varepsilon}}\frac{\left(w_{P}^p(y)-\mathcal{P}_{\varepsilon}w_{P}^p(y)\right)w_{P}^{p-1}(x) \gamma   (x)}{\left|x-y\right|^{\mu}}dxdy
	\\ \leq&C \int_{\Omega_{\varepsilon}} \int_{\Omega_{\varepsilon}}\frac{\left(\mathcal{P}_{\varepsilon}w_{P}^{p-1}(y)\varphi_P (y)+\varphi_P ^{p}(y)\right)w_{P}^{p-1}(x) \gamma   (x)}{\left|x-y\right|^{\mu}}dxdy
	\\ \leq &C  \left(   \left\|w_{P}^{p-1}     \varphi_P   \right\|_{L^{\frac{2N}{2N-\mu}}(\Omega_{\varepsilon})} +
	  \left\|     \varphi_P ^p  \right\|_{L^{\frac{2N}{2N-\mu}}(\Omega_{\varepsilon})} \right) \left\|w_{P}^{p-1}     \gamma    \right\|_{L^{\frac{2N}{2N-\mu}}(\Omega_{\varepsilon})} 
	  \\  =&O(e^{-\frac{2d}{\varepsilon}+\frac{\delta }{\varepsilon}})  \left\|   \gamma     \right\|_{H_0^1(\Omega_{\varepsilon})}. 
	\end{split}
\end{equation*}

Taking the supremum over $\|\gamma\|_{H_0^1(\Omega_\varepsilon)}\leq1$ and using $p>\min\{p-1,2\}$, we conclude that
\begin{equation*}
	\|l_\varepsilon\|\leq C\Big(e^{-\frac{pd}{\varepsilon}}+e^{-\frac{\min\{p-1,2\}d}{\varepsilon}+\frac{\delta}{\varepsilon}}+e^{-\frac{2d}{\varepsilon}+\frac{\delta}{\varepsilon}}\Big)\leq Ce^{-\frac{\min\{p-1,2\}d}{\varepsilon}+\frac{\delta}{\varepsilon}}.
\end{equation*}

\end{proof}

\begin{lem}\label{esr}
	Given $\delta_0 >0  $  and $\delta >0$, there exists $$\varepsilon_1=\varepsilon_1(\delta,\delta_0,p,\mu,\Omega)>0$$
	such that for all $0<\varepsilon<\varepsilon_1$, all $d\geq\delta_0$ and all $\nu_1,\nu_2\in H_0^1(\Omega_\varepsilon)$ with $\|\nu_1\|,\|\nu_2\|\leq1$, we have
	\begin{equation}\label{esr-lip}
		\left\|  R(\nu_1 )-R(\nu_2)     \right\| \leq C  \left(\left\|\nu_1\right\|+\left\|\nu_2 \right\|\right)^{\min\left\{p-2,1\right\}}\left\|\nu_1-\nu_2 \right\| .
	\end{equation}
	In particular, $\left\|  R(\nu )     \right\| \leq C   \left\|   \nu   \right\|^{\min\left\{{p-1},2\right\} }$ for all $\nu\in H_0^1(\Omega_\varepsilon)$ with $\|\nu\|\leq1$.
\end{lem}
\begin{proof}
Recall that
	\begin{equation}
		\begin{split}
			\left\langle R(\nu_1 )-R(\nu_2 ),\gamma \right\rangle =&
			\int_{\Omega_{\varepsilon}}\int_{\Omega_{\varepsilon}}\frac{    \left[\mathcal{P}_{\varepsilon}w_{P}(x)+\nu_1(x)\right]_+^{p-1}   \gamma(x)  \left[\mathcal{P}_{\varepsilon}w_{P}(y)+\nu_1(y)\right]_+^{p}  }{\left|x-y\right|^{\mu}}dxdy
			\\ &-\int_{\Omega_{\varepsilon}}\int_{\Omega_{\varepsilon}}\frac{    \left[\mathcal{P}_{\varepsilon}w_{P}(x)+\nu_2(x)\right]_+^{p-1}   \gamma(x)  \left[\mathcal{P}_{\varepsilon}w_{P}(y)+\nu_2(y)\right]_+^{p}  }{\left|x-y\right|^{\mu}}dxdy
			\\ & -\int_{\Omega_{\varepsilon}}\int_{\Omega_{\varepsilon}}\frac{(p-1) \mathcal{P}_{\varepsilon}w_{P}^{p-2}(x) \left[\nu_1(x)-\nu_2(x)\right]   \gamma(x)    \mathcal{P}_{\varepsilon}w_{P}^{p}(y)            }{\left|x-y\right|^{\mu}}dxdy  \\ &
			-	\int_{\Omega_{\varepsilon}}\int_{\Omega_{\varepsilon}}\frac{p \mathcal{P}_{\varepsilon}w_{P}^{p-1}(x)  \left[\nu_1(x)-\nu_2(x)\right] \mathcal{P}_{\varepsilon}w_{P}^{p-1}(y)    \gamma(y)                }{\left|x-y\right|^{\mu}}dxdy . 
		\end{split}
	\end{equation}

	By the mean value theorem, applied to $t\mapsto t_+^{p}$ and $t\mapsto t_+^{p-1}$, which are $C^1$ since $p>2$,
	\begin{equation*}\small
		\begin{split} 
			\int_{\Omega_{\varepsilon}}\int_{\Omega_{\varepsilon}}&\frac{    \left[\mathcal{P}_{\varepsilon}w_{P}(x)+\nu_1(x)\right]_+^{p-1}   \gamma(x)  \left[\mathcal{P}_{\varepsilon}w_{P}(y)+\nu_1(y)\right]_+^{p}  }{\left|x-y\right|^{\mu}}
			-
			\frac{    \left[\mathcal{P}_{\varepsilon}w_{P}(x)+\nu_1(x)\right]_+^{p-1}   \gamma(x)  \left[\mathcal{P}_{\varepsilon}w_{P}(y)+\nu_2(y)\right]_+^{p}  }{\left|x-y\right|^{\mu}}dxdy
			\\= 	\int_{\Omega_{\varepsilon}}&\int_{\Omega_{\varepsilon}}\frac{ p   \left[\mathcal{P}_{\varepsilon}w_{P}(x)+\nu_1(x)\right]_+^{p-1}   \gamma(x)  \left[\mathcal{P}_{\varepsilon}w_{P}(y)+\theta_1\nu_1(y)+(1-\theta_1)\nu_2(y)\right]_+^{p-1}\left[\nu_1(y)-\nu_2(y)\right]  }{\left|x-y\right|^{\mu}}dxdy,
		\end{split}
	\end{equation*}
	and
	\begin{equation*}\small
		\begin{split} 
			\int_{\Omega_{\varepsilon}}\int_{\Omega_{\varepsilon}}&\frac{    \left[\mathcal{P}_{\varepsilon}w_{P}(x)+\nu_1(x)\right]_+^{p-1}   \gamma(x)  \left[\mathcal{P}_{\varepsilon}w_{P}(y)+\nu_2(y)\right]_+^{p}  }{\left|x-y\right|^{\mu}}
			-\frac{    \left[\mathcal{P}_{\varepsilon}w_{P}(x)+\nu_2(x)\right]_+^{p-1}   \gamma(x)  \left[\mathcal{P}_{\varepsilon}w_{P}(y)+\nu_2(y)\right]_+^{p}  }{\left|x-y\right|^{\mu}}dxdy
			\\= \int_{\Omega_{\varepsilon}}&\int_{\Omega_{\varepsilon}}\frac{ (p-1)   \left[\mathcal{P}_{\varepsilon}w_{P}(x)+\theta_2\nu_1(x)+(1-\theta_2)\nu_2(x)\right]_+^{p-2}\left[\nu_1(x)-\nu_2(x)\right]   \gamma(x)  \left[\mathcal{P}_{\varepsilon}w_{P}(y)+\nu_2(y)\right]_+^{p} }{\left|x-y\right|^{\mu}}dxdy, 
		\end{split}
	\end{equation*}
	where $\theta_1,\theta_2\in(0,1)$. Then we can deduce 
	\begin{equation}  \small	\label{esr1}
		\begin{split}
			&\left\langle R(\nu_1 )-R(\nu_2 ),\gamma \right\rangle \\= &
				\int_{\Omega_{\varepsilon}}\int_{\Omega_{\varepsilon}}\frac{ p   \left[\mathcal{P}_{\varepsilon}w_{P}(x)+\nu_1(x)\right]_+^{p-1}   \gamma(x)  \left[\mathcal{P}_{\varepsilon}w_{P}(y)+\theta_1\nu_1(y)+(1-\theta_1)\nu_2(y)\right]_+^{p-1}\left[\nu_1(y)-\nu_2(y)\right]  }{\left|x-y\right|^{\mu}}dxdy
				\\ &
			-	\int_{\Omega_{\varepsilon}}\int_{\Omega_{\varepsilon}}\frac{p \mathcal{P}_{\varepsilon}w_{P}^{p-1}(x)  \left[\nu_1(x)-\nu_2(x)\right] \mathcal{P}_{\varepsilon}w_{P}^{p-1}(y)    \gamma(y)                }{\left|x-y\right|^{\mu}}dxdy 
			\\& + \int_{\Omega_{\varepsilon}}\int_{\Omega_{\varepsilon}}\frac{ (p-1)   \left[\mathcal{P}_{\varepsilon}w_{P}(x)+\theta_2\nu_1(x)+(1-\theta_2)\nu_2(x)\right]_+^{p-2}\left[\nu_1(x)-\nu_2(x)\right]   \gamma(x)  \left[\mathcal{P}_{\varepsilon}w_{P}(y)+\nu_2(y)\right]_+^{p} }{\left|x-y\right|^{\mu}}dxdy
			\\ &-\int_{\Omega_{\varepsilon}}\int_{\Omega_{\varepsilon}}\frac{(p-1) \mathcal{P}_{\varepsilon}w_{P}^{p-2}(x) \left[\nu_1(x)-\nu_2(x)\right]   \gamma(x)    \mathcal{P}_{\varepsilon}w_{P}^{p}(y)            }{\left|x-y\right|^{\mu}}dxdy
			\\ :=&G_1+G_2. 
		\end{split}
	\end{equation}
	We now estimate $G_1$ and $G_2$. By Lemma \ref{es4}, we have
	\begin{equation}	\label{esr4}  \small
		\begin{split}
			G_1=&\int_{\Omega_{\varepsilon}}\int_{\Omega_{\varepsilon}}\frac{ p   \left[\mathcal{P}_{\varepsilon}w_{P}(x)+\nu_1(x)\right]_+^{p-1}   \gamma(x)  \left[\mathcal{P}_{\varepsilon}w_{P}(y)+\theta_1\nu_1(y)+(1-\theta_1)\nu_2(y)\right]_+^{p-1}\left[\nu_1(y)-\nu_2(y)\right]  }{\left|x-y\right|^{\mu}}dxdy
				\\ &
				-\int_{\Omega_{\varepsilon}}\int_{\Omega_{\varepsilon}}\frac{ p   \left[\mathcal{P}_{\varepsilon}w_{P}(x)+\nu_1(x)\right]_+^{p-1}   \gamma(x)  \left[\mathcal{P}_{\varepsilon}w_{P}(y)\right]^{p-1}\left[\nu_1(y)-\nu_2(y)\right]  }{\left|x-y\right|^{\mu}}dxdy
				\\ &
				+\int_{\Omega_{\varepsilon}}\int_{\Omega_{\varepsilon}}\frac{ p   \left[\mathcal{P}_{\varepsilon}w_{P}(x)+\nu_1(x)\right]_+^{p-1}   \gamma(x)  \left[\mathcal{P}_{\varepsilon}w_{P}(y)\right]^{p-1}\left[\nu_1(y)-\nu_2(y)\right]  }{\left|x-y\right|^{\mu}}dxdy
		\\ &	-	\int_{\Omega_{\varepsilon}}\int_{\Omega_{\varepsilon}}\frac{p \mathcal{P}_{\varepsilon}w_{P}^{p-1}(x)  \gamma(x)   \mathcal{P}_{\varepsilon}w_{P}^{p-1}(y)  \left[\nu_1(y)-\nu_2(y)\right]                }{\left|x-y\right|^{\mu}}dxdy 
		\\ =& O\left( \int_{\Omega_{\varepsilon}}\int_{\Omega_{\varepsilon}}\frac{    \left[\mathcal{P}_{\varepsilon}w_{P}(x)+\nu_1(x)\right]_+^{p-1}   \gamma(x)  \left[\mathcal{P}_{\varepsilon}w_{P}^{p-2}(y)\left( |\nu_1(y)|+|\nu_2(y)| \right) +\left( |\nu_1(y)|+|\nu_2(y)| \right) ^{p-1} \right]\left[\nu_1(y)-\nu_2(y)\right]  }{\left|x-y\right|^{\mu}}dxdy        \right)
		\\ & +O\left(  \int_{\Omega_{\varepsilon}}\int_{\Omega_{\varepsilon}}\frac{   \left[\mathcal{P}_{\varepsilon}w^{p-2}_{P}(x)\nu_1(x)+|\nu_1(x)|^{p-1}\right]  \gamma(x)  \left[\mathcal{P}_{\varepsilon}w_{P}(y)\right]^{p-1}\left[\nu_1(y)-\nu_2(y)\right]  }{\left|x-y\right|^{\mu}}dxdy\right)
		\end{split}
	\end{equation}

To estimate the right-hand side of \eqref{esr4}, set $s:=\frac{2Np}{2N-\mu}$, so that $\frac{p}{s}=\frac{2N-\mu}{2N}$. Since $p>2>\frac{2N-\mu}{N}$ and $p<\frac{2N-\mu}{N-2}$, we have $2<s<2^*$. Hence the Sobolev embedding gives $\|u\|_{L^s(\Omega_\varepsilon)}\leq C\|u\|$ with $C$ independent of $\varepsilon$, and $\|w_P\|_{L^s(\mathbb{R}^N)}\leq C$ by Lemma \ref{Decay}.
Applying the HLS inequality, and then H{\"o}lder's inequality and the Sobolev embedding, and using $0<\mathcal{P}_{\varepsilon}w_{P}<w_{P}$ and $\|\nu_1\|,\|\nu_2\|\leq 1$, we obtain, for any $\gamma \in H_0^1(\Omega_{\varepsilon})$,
\begin{equation*} \small
	\begin{split}
		 &\int_{\Omega_{\varepsilon}}\int_{\Omega_{\varepsilon}}\frac{    \left[\mathcal{P}_{\varepsilon}w_{P}(x)+\nu_1(x)\right]_+^{p-1}   \gamma(x)  \left[\mathcal{P}_{\varepsilon}w_{P}^{p-2}(y)\left( |\nu_1(y)|+|\nu_2(y)| \right) +\left( |\nu_1(y)|+|\nu_2(y)| \right) ^{p-1} \right]\left[\nu_1(y)-\nu_2(y)\right]  }{\left|x-y\right|^{\mu}}dxdy
		 \\ &\leq C\left\|    \left(w_{P}+|\nu_1|  \right) ^{p-1}\gamma \right\|_{L^{\frac{2N}{2N-\mu}}(\Omega_{\varepsilon})}
		 \left\|   \left(w_{P}^{p-2}\left( |\nu_1|+|\nu_2| \right) +\left( |\nu_1|+|\nu_2| \right) ^{p-1}\right)\left(\nu_1-\nu_2\right) \right\|_{L^{\frac{2N}{2N-\mu}}(\Omega_{\varepsilon})}
		 \\ &\leq C\left\|  w_{P}+|\nu_1|  \right\|^{p-1}_{L^{s}(\Omega_{\varepsilon})}
		 \left\|  \gamma  \right\|_{L^{s}(\Omega_{\varepsilon})}
		 \left(\left\|w_{P}\right\|^{p-2}_{L^{s}(\Omega_{\varepsilon})}\left\| |\nu_1|+|\nu_2| \right\|_{L^{s}(\Omega_{\varepsilon})} +\left\| |\nu_1|+|\nu_2| \right\|^{p-1}_{L^{s}(\Omega_{\varepsilon})}\right)
		 \left\|  \nu_1-\nu_2  \right\|_{L^{s}(\Omega_{\varepsilon})}
		 \\ &\leq C  \left(
			\left\|   |\nu_1|+|\nu_2| \right\|_{H_0^1(\Omega_{\varepsilon})}+\left\|   |\nu_1|+|\nu_2| \right\|^{p-1}_{H_0^1(\Omega_{\varepsilon})}
		 \right)\left\|  \nu_1-\nu_2  \right\|_{H_0^1(\Omega_{\varepsilon})}\left\|  \gamma  \right\|_{H_0^1(\Omega_{\varepsilon})},
	\end{split}
\end{equation*}
and
\begin{equation*}
	\begin{split}
		&\int_{\Omega_{\varepsilon}}\int_{\Omega_{\varepsilon}}\frac{   \left[\mathcal{P}_{\varepsilon}w^{p-2}_{P}(x)\nu_1(x)+|\nu_1(x)|^{p-1}\right]  \gamma(x)  \left[\mathcal{P}_{\varepsilon}w_{P}(y)\right]^{p-1}\left[\nu_1(y)-\nu_2(y)\right]  }{\left|x-y\right|^{\mu}}dxdy
		\\  &\leq C\left(\left\|    w_{P}\right\|^{p-2}_{L^{s}(\Omega_{\varepsilon})}\left\|\nu_1\right\|_{L^{s}(\Omega_{\varepsilon})} +\left\|\nu_1\right\|^{p-1}_{L^{s}(\Omega_{\varepsilon})}\right)
		 \left\|  \gamma  \right\|_{L^{s}(\Omega_{\varepsilon})}
		 \left\|   w_{P} \right\|^{p-1}_{L^{s}(\Omega_{\varepsilon})}
		 \left\|  \nu_1-\nu_2  \right\|_{L^{s}(\Omega_{\varepsilon})}
		 \\ & \leq C \left(
			\left\|   \nu_1 \right\|_{H_0^1(\Omega_{\varepsilon})}+\left\|   \nu_1 \right\|^{p-1}_{H_0^1(\Omega_{\varepsilon})}
		 \right)\left\|  \nu_1-\nu_2  \right\|_{H_0^1(\Omega_{\varepsilon})}\left\|  \gamma  \right\|_{H_0^1(\Omega_{\varepsilon})}.
	\end{split}
\end{equation*}

Then  we obtain 
\begin{equation}
	G_1=O\left(  \left(   
			\left\|   |\nu_1|+|\nu_2| \right\|_{H_0^1(\Omega_{\varepsilon})}+\left\|   |\nu_1|+|\nu_2| \right\|^{p-1}_{H_0^1(\Omega_{\varepsilon})}
		 \right)\left\|  \nu_1-\nu_2  \right\|_{H_0^1(\Omega_{\varepsilon})}\left\|  \gamma  \right\|_{H_0^1(\Omega_{\varepsilon})}   \right). 
\end{equation}

We now estimate $G_2$. If $2<p\leq3$, then 
\begin{equation}	\label{esr5}  \small
		\begin{split}
			G_2=&\int_{\Omega_{\varepsilon}}\int_{\Omega_{\varepsilon}}\frac{ (p-1)   \left[\mathcal{P}_{\varepsilon}w_{P}(x)+\theta_2\nu_1(x)+(1-\theta_2)\nu_2(x)\right]_+^{p-2}\left[\nu_1(x)-\nu_2(x)\right]   \gamma(x)  \left[\mathcal{P}_{\varepsilon}w_{P}(y)+\nu_2(y)\right]_+^{p} }{\left|x-y\right|^{\mu}}dxdy
			\\ & - \int_{\Omega_{\varepsilon}}\int_{\Omega_{\varepsilon}}\frac{ (p-1)  \mathcal{P}_{\varepsilon}w^{p-2}_{P}(x)   \left[\nu_1(x)-\nu_2(x)\right]   \gamma(x)  \left[\mathcal{P}_{\varepsilon}w_{P}(y)+\nu_2(y)\right]_+^{p} }{\left|x-y\right|^{\mu}}dxdy
			\\ & + \int_{\Omega_{\varepsilon}}\int_{\Omega_{\varepsilon}}\frac{ (p-1)  \mathcal{P}_{\varepsilon}w^{p-2}_{P}(x)   \left[\nu_1(x)-\nu_2(x)\right]   \gamma(x)  \left[\mathcal{P}_{\varepsilon}w_{P}(y)+\nu_2(y)\right]_+^{p} }{\left|x-y\right|^{\mu}}dxdy
			\\ &-\int_{\Omega_{\varepsilon}}\int_{\Omega_{\varepsilon}}\frac{(p-1) \mathcal{P}_{\varepsilon}w_{P}^{p-2}(x) \left[\nu_1(x)-\nu_2(x)\right]   \gamma(x)    \mathcal{P}_{\varepsilon}w_{P}^{p}(y)            }{\left|x-y\right|^{\mu}}dxdy
			\\ = & O\left( \int_{\Omega_{\varepsilon}}\int_{\Omega_{\varepsilon}}\frac{   \left|\theta_2\nu_1(x)+(1-\theta_2)\nu_2(x)\right|^{p-2}\left[\nu_1(x)-\nu_2(x)\right]   \gamma(x)  \left[\mathcal{P}_{\varepsilon}w_{P}(y)+\nu_2(y)\right]_+^{p} }{\left|x-y\right|^{\mu}}dxdy   \right) 
			\\ &+O\left(  \int_{\Omega_{\varepsilon}}\int_{\Omega_{\varepsilon}}\frac{  \mathcal{P}_{\varepsilon}w^{p-2}_{P}(x)   \left[\nu_1(x)-\nu_2(x)\right]   \gamma(x)  \left[\mathcal{P}_{\varepsilon}w^{p-1}_{P}(y)\nu_2(y)+|\nu_2(y)|^{p}\right] }{\left|x-y\right|^{\mu}}dxdy  \right) . 
		\end{split}
	\end{equation}

In the same way, by the HLS and H{\"o}lder inequalities, the Sobolev embedding and $\|\nu_1\|,\|\nu_2\|\leq1$, we obtain
\begin{equation*}    \small
	\begin{split}
		 &\int_{\Omega_{\varepsilon}}\int_{\Omega_{\varepsilon}}\frac{   \left|\theta_2\nu_1(x)+(1-\theta_2)\nu_2(x)\right|^{p-2}\left[\nu_1(x)-\nu_2(x)\right]   \gamma(x)  \left[\mathcal{P}_{\varepsilon}w_{P}(y)+\nu_2(y)\right]_+^{p} }{\left|x-y\right|^{\mu}}dxdy
		 \\ \leq &   C \left\|   \left(|\nu_1|+|\nu_2|\right)^{p-2} \left(\nu_1-\nu_2\right)\gamma\right\|_{L^{\frac{2N}{2N-\mu}}(\Omega_\varepsilon)}
		 \left\|  \left(   w_{P}+|\nu_2|        \right)^{p} \right\|_{L^{\frac{2N}{2N-\mu}}(\Omega_\varepsilon)}
		 \\ \leq &   C \left\|   |\nu_1|+|\nu_2| \right\|^{p-2}_{L^{s}(\Omega_\varepsilon)}
		 \left\|   \nu_1-\nu_2 \right\|_{L^{s}(\Omega_\varepsilon)}
		  \left\|    \gamma\right\|_{L^{s}(\Omega_\varepsilon)}  \left\|     w_{P}+|\nu_2|        \right\|^{p}_{L^{s}(\Omega_\varepsilon)}
		  \\ \leq &   C \left\||\nu_1|+|\nu_2| \right\|^{p-2}_{H_0^{1}(\Omega_{\varepsilon})}
		  \left\|\nu_1-\nu_2 \right\|_{H_0^{1}(\Omega_{\varepsilon})} \left\|\gamma \right\|_{H_0^{1}(\Omega_{\varepsilon})},
	\end{split}
\end{equation*}
and
\begin{equation*}
	\begin{split}
		&\int_{\Omega_{\varepsilon}}\int_{\Omega_{\varepsilon}}\frac{  \mathcal{P}_{\varepsilon}w^{p-2}_{P}(x)   \left[\nu_1(x)-\nu_2(x)\right]   \gamma(x)  \left[\mathcal{P}_{\varepsilon}w^{p-1}_{P}(y)\nu_2(y)+|\nu_2(y)|^{p}\right] }{\left|x-y\right|^{\mu}}dxdy
		\\ \leq &   C  \left\|w_{P} \right\|^{p-2}_{L^{s}(\Omega_{\varepsilon})}
	\left\|\nu_1-\nu_2 \right\|_{L^{s}(\Omega_{\varepsilon})}
		\left\|\gamma \right\|_{L^{s}(\Omega_{\varepsilon})}
		\left(	\left\|w_{P} \right\|^{p-1}_{L^{s}(\Omega_{\varepsilon})}
		\left\|\nu_2 \right\|_{L^{s}(\Omega_{\varepsilon})}+   	\left\|\nu_2 \right\|^p_{L^{s}(\Omega_{\varepsilon})}          \right)
		\\ \leq &   C \left\|\nu_1-\nu_2 \right\|_{H_0^{1}(\Omega_{\varepsilon})}
		  \left\|\gamma \right\|_{H_0^{1}(\Omega_{\varepsilon})}
		  \left(
		  \left\|\nu_2 \right\|_{H_0^{1}(\Omega_{\varepsilon})}+   	\left\|\nu_2 \right\|^p_{H_0^{1}(\Omega_{\varepsilon})   }      \right).
	\end{split}
\end{equation*}

If $p>3$, Lemma \ref{es4} gives 
\begin{equation}
	\begin{split}
       G_2=&O\left(  \int_{\Omega_{\varepsilon}}\int_{\Omega_{\varepsilon}}\frac{  \left[\mathcal{P}_{\varepsilon}w^{p-3}_{P}(x)\left(\theta_2\nu_1(x)+(1-\theta_2)\nu_2(x)\right)\right] \left[\nu_1(x)-\nu_2(x)\right]   \gamma(x)  \left[\mathcal{P}_{\varepsilon}w_{P}(y)+\nu_2(y)\right]_+^{p} }{\left|x-y\right|^{\mu}}dxdy    \right) \\
	   =& O\left( \left\|w_{P} \right\|^{p-3}_{L^{s}(\Omega_{\varepsilon})}
	   \left\|     |\nu_1|+|\nu_2| \right\|_{L^{s}(\Omega_{\varepsilon})}
	    \left\|     \nu_1-\nu_2 \right\|_{L^{s}(\Omega_{\varepsilon})}
		 \left\|      \gamma \right\|_{L^{s}(\Omega_{\varepsilon})}
		 \left\|     w_P+|\nu_2|        \right\|^p_{L^{s}(\Omega_{\varepsilon})}     \right)
		 \\=&O\left( 
	   \left\|     |\nu_1|+|\nu_2| \right\|_{H_0^{1}(\Omega_{\varepsilon})}  
	    \left\|     \nu_1-\nu_2 \right\|_{H_0^{1}(\Omega_{\varepsilon})} 
		 \left\|      \gamma \right\|_{H_0^{1}(\Omega_{\varepsilon})} 
		     \right). 
	\end{split}
\end{equation}
Thus  we obtain  
\begin{equation}
	G_2=O\left(  \left\||\nu_1|+|\nu_2| \right\|^{\min\left\{p-2,1\right\}}_{H_0^{1}(\Omega_{\varepsilon})}
		  \left\|\nu_1-\nu_2 \right\|_{H_0^{1}(\Omega_{\varepsilon})} \left\|\gamma \right\|_{H_0^{1}(\Omega_{\varepsilon})} \right). 
\end{equation}

In all cases, since $\||\nu_1|+|\nu_2|\|\leq\|\nu_1\|+\|\nu_2\|\leq2$ and $\min\{p-2,1\}\leq1$, we obtain
\begin{equation*}
	\left\langle R(\nu_1 )-R(\nu_2 ),\gamma \right\rangle =O\left(  \left(\left\|\nu_1\right\|+\left\|\nu_2 \right\|\right)^{\min\left\{p-2,1\right\}}
		  \left\|\nu_1-\nu_2 \right\| \left\|\gamma \right\| \right).
\end{equation*}
Taking the supremum over $\|\gamma\|\leq1$ gives \eqref{esr-lip}. Finally, $R(0)=0$, so \eqref{esr-lip} with $\nu_1=\nu$ and $\nu_2=0$ gives $\|R(\nu)\|\leq C\|\nu\|^{\min\{p-1,2\}}$.
\end{proof}

We are now ready to carry out the reduction argument by solving $\Pi L_\varepsilon \nu=\Pi l_\varepsilon+ \Pi R_\varepsilon(\nu)$. 
\begin{thm} \label{reduction1}
	Let $\delta_0>0$ and $0<\delta<\frac{(p-1)\delta_0}{3}$. Then there exists a constant $$\varepsilon_1=\varepsilon_1(\delta,\delta_0,p,\mu,\Omega)>0$$ such that for all $0<\varepsilon<\varepsilon_1$ and all $P$ with $d=\operatorname{dist}(\varepsilon P,\partial\Omega)\geq\delta_0$, the equation $\Pi L_\varepsilon \nu=\Pi l_\varepsilon+ \Pi R_\varepsilon(\nu)$ has a solution $\nu_{\varepsilon} \in H_P$, which is unique in a small neighborhood of $0$ in $H_P$, and
	$  \| \nu_{\varepsilon}    \| \leq C   e^{-\frac{\min\left\{p-1,2\right\}d}{\varepsilon}+\frac{\delta }{\varepsilon}}  $. Moreover, the map $P\mapsto\nu_{\varepsilon}(P)$ is of class $C^1$.
\end{thm}
\begin{proof}
	By the  invertibility of $\Pi  L_\varepsilon$, we can rewrite 
	$\Pi L_\varepsilon \nu=\Pi l_\varepsilon+ \Pi R_\varepsilon(\nu)$ as 
	$$\nu=T\nu:= \left(\Pi L_\varepsilon\right)^{-1}l_\varepsilon+  \left(\Pi L_\varepsilon\right)^{-1}R(\nu)  .     $$

According to Lemma \ref{esl}, we have
$$  \| l_\varepsilon   \| \leq C   e^{-    \frac{{\min\left\{{p-1},2\right\} }d}{\varepsilon}+\frac{\delta }{\varepsilon}} .  $$
	We define
	$$B:=\left\{\nu:\nu\in  H_P ,\|\nu\| \leq  e^{-    \frac{{\left(\min\left\{{p-1},2\right\}  -\kappa   \right) }d}{\varepsilon}+\frac{\delta }{\varepsilon}}     \right\},  $$
	where   $\kappa$  is a fixed small constant satisfying $0<\kappa<\min\left\{ \frac{p-2}{2} , \frac{7-p}{6}           \right\}$.  We show that $T$ maps $B$ into itself and is a contraction on $B$.
	
	From Lemma \ref{esl} and Lemma \ref{esr},  together with the fact that $(\min\left\{{p-1},2\right\}-\kappa)d>\delta$, we know
	\begin{equation}
		\begin{split}
			 \| T\nu \| & \leq C  \| l_\varepsilon   \|+C \| R(\nu)   \| \\
			& \leq  C  \| l_\varepsilon   \|+C \| \nu    \| ^{\min\left\{{p-1},2\right\}}\\
			& \leq C   e^{-\frac{(\min\left\{{p-1},2\right\})d}{\varepsilon}+\frac{\delta }{\varepsilon}} +Ce^{-\frac{(\min\left\{{p-1},2\right\}-\kappa)d}{\varepsilon}+\frac{\delta }{\varepsilon}}  \left(e^{-\frac{(\min\left\{{p-1},2\right\}-\kappa)d}{\varepsilon}+\frac{\delta }{\varepsilon}} \right)^{\min\left\{p-2,1\right\}} \\
			& \leq 	e^{-\frac{(\min\left\{{p-1},2\right\}-\kappa)d}{\varepsilon}+\frac{\delta }{\varepsilon}} ,  		 
		\end{split}
	\end{equation}
	for $\varepsilon>0$ small enough. 

	By Lemmas \ref{L1} and \ref{esr}, for all $\nu_1,\nu_2\in B$ and $\varepsilon$ small,
	\begin{equation*}
		\begin{split}
		\left\| T \nu_1-T \nu_2  \right\| &=\left\|\left(\Pi L_\varepsilon\right)^{-1}\big(R(\nu_1)-R(\nu_2)\big)\right\| \leq \mathfrak{C}^{-1}
	\left\| R(\nu_1 )-R(\nu_2 )  \right\|
	\\&\leq C  \left(\left\|\nu_1\right\|+\left\|\nu_2 \right\|\right)^{\min\left\{p-2,1\right\}}
		  \left\|\nu_1-\nu_2 \right\|
		  \leq \frac{1}{2}
	\left\|  \nu_1-\nu_2\right\|.
		\end{split}
	\end{equation*}
	By the contraction mapping theorem, for any $\varepsilon\in(0,\varepsilon_1]$ there is a unique $\nu_{\varepsilon} \in B$ satisfying 
	$\Pi L_\varepsilon \nu_{\varepsilon} =\Pi l_\varepsilon+ \Pi R_\varepsilon(\nu_{\varepsilon} )$  and 
		$\nu_{\varepsilon}=T\nu_{\varepsilon}$. 

	Since  $0<\kappa<\min\left\{ \frac{p-2}{2} , \frac{7-p}{6}       \right\}$ and $0<\delta<\frac{(p-1)\delta_0}{3}  \leq \frac{(p-1)d}{3} $,  a direct calculation gives
	$$-(p-1)^2+\kappa(p-1)+\frac{\delta(p-1)}{d}<-(p-1)+\frac{\delta}{d},         $$
	and 
	$$ -2(2-\kappa) +\frac{2\delta}{d} < -2+ \frac{\delta}{d}   .   $$
	These inequalities imply that
	$$   \left\| \nu_{\varepsilon} \right\| ^{\min\left\{{p-1},2\right\}} \leq C   e^{-    \frac{{\min\left\{{p-1},2\right\} }d}{\varepsilon}+\frac{\delta }{\varepsilon}}  .           $$
	Therefore
	\begin{equation}
		 \left\| \nu_{\varepsilon} \right\|= \left\|  T\nu_{\varepsilon} \right\|\leq C
		  \| l_\varepsilon   \|+C\left\|  R( \nu_{\varepsilon} )     \right\|
		  \leq C   e^{-    \frac{{\min\left\{{p-1},2\right\} }d}{\varepsilon}+\frac{\delta }{\varepsilon}} .  
	\end{equation}

	We use the implicit function argument of \cite[Lemma~2.11]{AM} to obtain the $C^1$ dependence of $\nu_\varepsilon$ on $P$. Let $\nabla I$ be the gradient of $I$ in $H_0^1(\Omega_\varepsilon)$. By \eqref{eqpw}, $\mathcal{P}_\varepsilon w_P=(-\Delta+1)^{-1}_{\Omega_\varepsilon}[g(\cdot-P)]$ with $g:=(|\cdot|^{-\mu}*w_0^p)w_0^{p-1}\in H^2(\mathbb{R}^N)$ (by Lemma \ref{Decay} and $p>2$), so $P\mapsto\mathcal{P}_\varepsilon w_P$ is of class $C^2$ and
	\begin{equation}\label{ZZ}
		\Big\|\frac{\partial^2\mathcal{P}_\varepsilon w_P}{\partial P_i\partial P_j}\Big\|\leq\|\partial_{ij}g\|_{L^2(\mathbb{R}^N)}\leq C.
	\end{equation}
	The pair $(\nu_\varepsilon(P),\beta_\varepsilon(P))$, with $\beta_\varepsilon(P)$ the Lagrange multiplier, solves $F(P,\nu,\beta)=0$, where
	\begin{equation*}
		F(P,\nu,\beta):=\Big(\nabla I(\mathcal{P}_\varepsilon w_P+\nu)-\sum_{i=1}^N\beta_i\frac{\partial\mathcal{P}_\varepsilon w_P}{\partial P_i},\ \Big(\Big\langle\nu,\frac{\partial\mathcal{P}_\varepsilon w_P}{\partial P_j}\Big\rangle\Big)_{j=1}^N\Big)
	\end{equation*}
	is of class $C^1$. The partial derivative of $F$ with respect to $(\nu,\beta)$ at $(P,\nu_\varepsilon(P),\beta_\varepsilon(P))$ is the map on $H_0^1(\Omega_\varepsilon)\times\mathbb{R}^N$ given by
	\begin{equation*}
		(\phi,b)\mapsto\Big(\big(L_\varepsilon-R'_\varepsilon(\nu_\varepsilon)\big)\phi-\sum_{i=1}^Nb_i\frac{\partial\mathcal{P}_\varepsilon w_P}{\partial P_i},\ \Big(\Big\langle\phi,\frac{\partial\mathcal{P}_\varepsilon w_P}{\partial P_j}\Big\rangle\Big)_{j=1}^N\Big),
	\end{equation*}
	and $\|R'_\varepsilon(\nu_\varepsilon)\|=o(1)$ by \eqref{esr-lip}. Decomposing $\phi=(1-\Pi)\phi+\Pi\phi$, Lemmas \ref{ot} and \ref{L1} show that this derivative is an isomorphism. The implicit function theorem and the uniqueness of the fixed point in $B$ then show that $\nu_\varepsilon$, and hence $\mathcal{K}$, is of class $C^1$.

	This completes the proof.   	

\end{proof}

\begin{Prop}\label{KtoI}
	Under the assumptions of Theorem \ref{reduction1}, let $0<\varepsilon<\varepsilon_1$. If $P$ is a critical point of $\mathcal{K}$, then $u=\mathcal{P}_\varepsilon w_P+\nu_\varepsilon$ is a critical point of $I$.
\end{Prop}
\begin{proof}
	The argument is that of \cite[Theorem~2.12]{AM}. Since $\Pi\nabla I(u)=0$, the definition of $\Pi$ gives constants $\sigma_{\varepsilon,i}=\sigma_{\varepsilon,i}(P)$, $i=1,\cdots,N$, such that
	\begin{equation} \label{ess1}
		\left\langle I'(\mathcal{P}_{\varepsilon}w_{P}+\nu_{\varepsilon}), \phi   \right\rangle =\sum_{i=1}^{N}
		\sigma_{\varepsilon,i}\left\langle \frac{\partial \mathcal{P}_\varepsilon w_P}{\partial P_i}, \phi   \right\rangle ,\qquad \forall\phi\in H_0^1(\Omega_\varepsilon).
	\end{equation}
	By Theorem \ref{reduction1}, $\mathcal{K}$ is of class $C^1$, and by the chain rule and \eqref{ess1},
	\begin{equation*}
		\frac{\partial\mathcal{K}}{\partial P_j}(P)=\Big\langle\nabla I(u),\frac{\partial\mathcal{P}_\varepsilon w_P}{\partial P_j}+\frac{\partial\nu_\varepsilon}{\partial P_j}\Big\rangle=\sum_{i=1}^N\sigma_{\varepsilon,i}M_{ij},\quad\text{where}\quad M_{ij}:=\Big\langle\frac{\partial\mathcal{P}_\varepsilon w_P}{\partial P_i},\frac{\partial\mathcal{P}_\varepsilon w_P}{\partial P_j}+\frac{\partial\nu_\varepsilon}{\partial P_j}\Big\rangle.
	\end{equation*}
	By Lemma \ref{ot}, $\langle\frac{\partial\mathcal{P}_\varepsilon w_P}{\partial P_i},\frac{\partial\mathcal{P}_\varepsilon w_P}{\partial P_j}\rangle=C_*\delta_{ij}+O(e^{-\frac{2d}{\varepsilon}+\frac{\delta}{\varepsilon}})$, where $C_*>0$. Differentiating $\langle\nu_\varepsilon,\frac{\partial\mathcal{P}_\varepsilon w_P}{\partial P_i}\rangle=0$ and using \eqref{ZZ}, we get
	\begin{equation}\label{dnu}
		\Big\langle\frac{\partial\mathcal{P}_\varepsilon w_P}{\partial P_i},\frac{\partial\nu_\varepsilon}{\partial P_j}\Big\rangle=-\Big\langle\nu_\varepsilon,\frac{\partial^2\mathcal{P}_\varepsilon w_P}{\partial P_i\partial P_j}\Big\rangle=O(\|\nu_\varepsilon\|).
	\end{equation}
	Since $\|\nu_\varepsilon\|\to0$, $M$ is invertible for $\varepsilon$ small. If $\nabla\mathcal{K}(P)=0$, then $\sigma_\varepsilon M=0$, so $\sigma_{\varepsilon,i}=0$ for all $i$, and $I'(u)=0$ by \eqref{ess1}.
\end{proof}

\begin{Prop}\label{positivity}
	Let $\varepsilon$ be small and let $u=\mathcal{P}_\varepsilon w_P+\nu_\varepsilon$ be a critical point of $I$. Then $u>0$ in $\Omega_\varepsilon$, and $u$ is a solution of \eqref{1.2}.
\end{Prop}
\begin{proof}
	Let $u^-:=\max\{-u,0\}\in H_0^1(\Omega_\varepsilon)$. Testing \eqref{eqplus} with $u^-$ and using $u_+^{p-1}u^-=0$, we obtain
	\begin{equation*}
		-\|u^-\|^2=\int_{\Omega_\varepsilon}\left(\nabla u\cdot\nabla u^-+uu^-\right)dx=\int_{\Omega_\varepsilon}\int_{\Omega_\varepsilon}\frac{u_+^p(y)\,u_+^{p-1}(x)u^-(x)}{|x-y|^\mu}dxdy=0.
	\end{equation*}
	Hence $u\geq0$. Moreover, $u\not\equiv0$, since $\|u-\mathcal{P}_\varepsilon w_P\|=\|\nu_\varepsilon\|\to0$ while $\|\mathcal{P}_\varepsilon w_P\|\to\|w_0\|_{H^1(\mathbb{R}^N)}>0$. Thus $u$ is a nonnegative, nontrivial weak supersolution of $-\Delta u+u\geq0$ in the connected open set $\Omega_\varepsilon$. By the weak Harnack inequality and the strong maximum principle for weak supersolutions \cite[Theorems 8.18 and 8.19]{GT}, we get $u>0$ in $\Omega_\varepsilon$. Then $u^+=u$, and \eqref{eqplus} becomes \eqref{1.2}.
\end{proof}

	\section{Proof of Theorem \ref{main1}}	
	In this section, we prove Theorem \ref{main1}. Recall that 
	 \begin{equation*}
		\mathcal{K}(P):=I(\mathcal{P}_{\varepsilon}w_{P}+\nu_{\varepsilon}),
	 \end{equation*}
	 where $\nu_{\varepsilon}$ is given by Theorem \ref{reduction1}. 
	 By Theorem \ref{reduction1}, $\mathcal{K}$ is of class $C^1$. By Propositions \ref{KtoI} and \ref{positivity}, every critical point $P$ of $\mathcal{K}$ gives a positive solution $u_\varepsilon=\mathcal{P}_{\varepsilon}w_{P}+\nu_{\varepsilon}$ of \eqref{1.2}. Hence it suffices to find critical points of $\mathcal{K}$. We first expand $\mathcal{K}$.
	\begin{Prop}\label{prop3}
		Given $\delta_0 >0  $ with $d=\operatorname{dist}(Q,\partial\Omega)\geq\delta_0$ and  $0<\delta <\min\left\{\frac{(p-2)\delta_0}{3},\frac{2\delta_0}{3}\right\}$,  
	there exists $$\varepsilon_1=\varepsilon_1(\delta_0,\delta,p,\mu,N,\Omega)>0$$
	such that for all $0<\varepsilon<\varepsilon_1$, we have   \\ $(\romannumeral1)$
	\begin{equation}
		\mathcal{K}(P)=\left(\frac{1}{2}-\frac{1}{2p}\right)A_{N,p,\mu}+\frac{1}{2}\int_{\Omega_{\varepsilon}}\int_{\Omega_{\varepsilon}}\frac{  w_{P}^{p}(x) w_{P}^{p-1}(y) \varphi_P(y)    }{\left|x-y\right|^{\mu}}dxdy
	+O\left(e^{-\frac{\min \left\{4,2p-2\right\}d}{\varepsilon}+\frac{2\delta}{\varepsilon}}+e^{-\frac{pd}{\varepsilon}+\frac{\delta}{\varepsilon}}\right),
	\end{equation}
	where $A_{N,p,\mu}= \int_{\mathbb{R}^N} \int_{\mathbb{R}^N}\frac{  w^{p}_0(x) w_0^{p}(y)     }{\left|x-y\right|^{\mu}}dxdy$. 
	\\ $(\romannumeral2)$
\begin{equation}\label{th1}
	\frac{3}{8}\int_{\Omega_{\varepsilon}}\int_{\Omega_{\varepsilon}}\frac{  w_{P}^{p}(x) w_{P}^{p-1}(y) \varphi_P(y)    }{\left|x-y\right|^{\mu}}dxdy\leq \mathcal{K}(P)-\left(\frac{1}{2}-\frac{1}{2p}\right)A_{N,p,\mu} \leq \frac{5}{8}\int_{\Omega_{\varepsilon}}\int_{\Omega_{\varepsilon}}\frac{  w_{P}^{p}(x) w_{P}^{p-1}(y) \varphi_P(y)    }{\left|x-y\right|^{\mu}}dxdy. 
\end{equation}
	\end{Prop}
\begin{proof}
	
Expanding $I(\mathcal{P}_{\varepsilon}w_{P}+\nu_\varepsilon)$ at $\mathcal{P}_{\varepsilon}w_{P}$ and using Lemma \ref{esl} and Theorem \ref{reduction1}, we obtain
\begin{equation}\label{es6}
	\mathcal{K}(P)=I(\mathcal{P}_{\varepsilon}w_{P}) +O\left( \| l_\varepsilon   \| \| \nu_{\varepsilon}   \|  +  \| \nu_{\varepsilon}   \|  ^2      \right)=I(\mathcal{P}_{\varepsilon}w_{P})
	+O\left(e^{-    \frac{{\min\left\{{2p-2},4\right\} }d}{\varepsilon}+\frac{2\delta }{\varepsilon}} \right). 
\end{equation}
Then $(\romannumeral1)$ follows from \eqref{es6} and Lemma \ref{enes1}.

Note that
\begin{equation}
	\begin{cases}
		-(2p-2)d+2\delta <-2d-\delta,\\
		-4d+2\delta< -2d-\delta,\\
		-pd+\delta< -2d-\delta,
	\end{cases}
\end{equation}
hold for $d\geq\delta_0$ and $0<\delta <\min\left\{\frac{(p-2)\delta_0}{3},\frac{2\delta_0}{3}\right\}$. Hence $(\romannumeral2)$ follows from $(\romannumeral1)$ and Lemma \ref{es3}.
\end{proof}

We are now in a position to prove Theorem \ref{main1}. 

\begin{proof}[Proof of Theorem \ref{main1}] 
	Recall that $Q_0 \in \Omega$  is  a strict local maximum point  of the distance function $\operatorname{dist}(\cdot,\partial\Omega)$. 
	Then there exist constants $r_0,\delta_0>0$ such that 
	\begin{equation*}
		\operatorname{dist}(Q,\partial\Omega)<\operatorname{dist}(Q_0,\partial\Omega), \quad \forall Q \in \overline{B_{r_0}(Q_0)} \setminus\{Q_0\},
	\end{equation*}
	and 
	\begin{equation*}
		\operatorname{dist}(Q,\partial\Omega)>\delta_0, \quad \forall Q \in \overline{B_{r_0}(Q_0)} .
	\end{equation*}
Define 
\begin{equation*}
	d_0:=\operatorname{dist}(Q_0,\partial\Omega)=\max_{Q\in\overline{B_{r_0}(Q_0)}}\operatorname{dist}(Q,\partial\Omega),
\end{equation*}
Then
	\begin{equation}\label{th2}
		\delta_1:=d_0-\max_{Q\in  \partial B_{r_0}(Q_0)}\operatorname{dist}(Q,\partial\Omega)>0.
	\end{equation}

For $P$ with $d=\operatorname{dist}(\varepsilon P,\partial\Omega)\geq\delta_0$, set
\begin{equation*}
	\Phi(P):=\int_{\Omega_{\varepsilon}}\int_{\Omega_{\varepsilon}}\frac{  w_{P}^{p}(x) w_{P}^{p-1}(y) \varphi_P(y)    }{\left|x-y\right|^{\mu}}dxdy.
\end{equation*}
By Lemma \ref{es3}, and by the HLS inequality together with Lemma \ref{es5} (applied with $q_1=\frac{2N(p-1)}{2N-\mu}\geq q_2=\frac{2N}{2N-\mu}$), for every $\delta>0$ there exist constants $C_1,C_2>0$, depending on $\delta,\delta_0,p,\mu,\Omega$ but not on $\varepsilon$ and $P$, and $\varepsilon_2(\delta)>0$ such that
\begin{equation}\label{th3}
	C_1e^{-\frac{2d}{\varepsilon}-\frac{\delta}{\varepsilon}}\leq\Phi(P)\leq C_2e^{-\frac{2d}{\varepsilon}+\frac{\delta}{\varepsilon}},\qquad 0<\varepsilon<\varepsilon_2(\delta).
\end{equation}
In particular, decreasing $\varepsilon_2(\delta)$ if necessary so that $C_1e^{\frac{\delta}{\varepsilon}}>\frac83$ and $C_2e^{-\frac{\delta}{\varepsilon}}<\frac85$, we have
\begin{equation}\label{th3b}
	\frac{8}{3}e^{-\frac{2d}{\varepsilon}-\frac{2\delta}{\varepsilon}}<\Phi(P)<\frac{8}{5}e^{-\frac{2d}{\varepsilon}+\frac{2\delta}{\varepsilon}}.
\end{equation}

Fix $0<\delta<\min\left\{\frac{\delta_1}{2},\frac{(p-2)\delta_0}{3},\frac{2\delta_0}{3}\right\}$. For $P$ with $Q=\varepsilon P\in\partial B_{r_0}(Q_0)$, we have $d\leq d_0-\delta_1$. Hence, by \eqref{th1} and \eqref{th3b},
\begin{equation}\label{es41}
	\begin{split}
	\mathcal{K}(P)-\left(\frac{1}{2}-\frac{1}{2p}\right)A_{N,p,\mu} &\geq\frac38\Phi(P)>e^{-\frac{2d}{\varepsilon}-\frac{2\delta}{\varepsilon}}\geq e^{-\frac{2d_0}{\varepsilon}+\frac{2\delta_1-2\delta}{\varepsilon}}
	\\&>e^{-\frac{2d_0}{\varepsilon}+\frac{2\delta}{\varepsilon}}>\frac58\Phi(P_0)\geq\mathcal{K}(P_0)-\left(\frac{1}{2}-\frac{1}{2p}\right)A_{N,p,\mu},
	\end{split}
\end{equation}
where $P_0=Q_0/\varepsilon$, and the third inequality holds since $\delta<\frac{\delta_1}{2}$.

Thus $\min_{\varepsilon P\in\overline{B_{r_0}(Q_0)}}\mathcal{K}(P)$ is attained at some interior point $P_\varepsilon$ with $Q_\varepsilon=\varepsilon P_\varepsilon\in B_{r_0}(Q_0)$. Since $\mathcal{K}$ is $C^1$, $P_\varepsilon$ is a critical point of $\mathcal{K}$. By Propositions \ref{KtoI} and \ref{positivity}, $u_{\varepsilon}=\mathcal{P}_{\varepsilon}w_{P_\varepsilon}+ \nu_{\varepsilon}$ is a positive solution of \eqref{1.2}, and $ v_{\varepsilon}(z):=u_{\varepsilon}(z/\varepsilon)$ solves \eqref{origin}.

It remains to show that $\varepsilon P_\varepsilon\to Q_0$. Since $Q_0$ is a strict local maximum point, the above argument applies with $r_0$ replaced by any $r\in(0,r_0]$ and gives $\varepsilon_0(r)>0$ such that, for $0<\varepsilon<\varepsilon_0(r)$, there is a solution of the above form with $\varepsilon P_\varepsilon\in B_r(Q_0)$. Choosing $r_k\downarrow0$ with $\varepsilon_0(r_k)$ strictly decreasing to $0$, and taking, for $\varepsilon\in[\varepsilon_0(r_{k+1}),\varepsilon_0(r_k))$, the solution constructed with $r=r_k$, we obtain a family $v_\varepsilon$ with $\varepsilon P_\varepsilon\to Q_0$ as $\varepsilon\to0$.

\end{proof}

	\section{Proof of Theorem \ref{main2}}	
	
The expansion of $\nabla\mathcal{K}$ requires an estimate of the coefficients $\sigma_{\varepsilon,i}$ in \eqref{ess1}, which were introduced in the proof of Proposition \ref{KtoI}.
\begin{lem} \label{essigma}
	Let $\delta_0>0$, let $\delta>0$ be sufficiently small, and let $\nu_\varepsilon$ be given by Theorem \ref{reduction1}. There exists a constant $$\varepsilon_1=\varepsilon_1(\delta,\delta_0,p,\mu,\Omega)>0$$ such that for all $0<\varepsilon<\varepsilon_1$ and all $P$ with $d=\operatorname{dist}(\varepsilon P,\partial\Omega)\geq\delta_0$, the constants $\sigma_{\varepsilon,i}$ in \eqref{ess1} satisfy $\sigma_{\varepsilon,i}=O\left( e^{-    \frac{{\min\left\{p,3\right\} }d}{2\varepsilon}-\frac{2\delta }{\varepsilon}} \right)$. 
\end{lem} 
\begin{proof}

In order to estimate  $\sigma_{\varepsilon,i}$, we take $\phi =\frac{\partial \mathcal{P}_\varepsilon w_P}{\partial P_j}$ to obtain
\begin{equation}\label{es11}
	\begin{split}
			\left\langle I'(\mathcal{P}_{\varepsilon}w_{P}+\nu_{\varepsilon}),\frac{\partial \mathcal{P}_\varepsilon w_P}{\partial P_j} \right\rangle=\left\langle \mathcal{P}_{\varepsilon}w_{P}+\nu_{\varepsilon},\frac{\partial \mathcal{P}_\varepsilon w_P}{\partial P_j} \right\rangle 
			 -\int_{\Omega_{\varepsilon}}\int_{\Omega_{\varepsilon}}\frac{    (u_\varepsilon)_+^{p}(x)\,(u_\varepsilon)_+^{p-1}(y) \frac{\partial \mathcal{P}_\varepsilon w_P}{\partial P_j}(y)    }{\left|x-y\right|^{\mu}}dxdy, 
	\end{split}
\end{equation}
where $u_\varepsilon=\mathcal{P}_{\varepsilon}w_{P}+\nu_{\varepsilon}$. By Lemma \ref{es4}, a direct calculation shows that
\begin{equation}\label{es12}
	\begin{split}
			\int_{\Omega_{\varepsilon}}\int_{\Omega_{\varepsilon}}\frac{    (u_\varepsilon)_+^{p}(x)\,(u_\varepsilon)_+^{p-1}(y) \frac{\partial \mathcal{P}_\varepsilon w_P}{\partial P_j}(y)    }{\left|x-y\right|^{\mu}}dxdy&=\int_{\Omega_{\varepsilon}}\int_{\Omega_{\varepsilon}}\frac{    \left[\mathcal{P}_{\varepsilon}w_{P}(x)+\nu_{\varepsilon}(x)\right]_+^{p}  \left[\mathcal{P}_{\varepsilon}w_{P}(y)+\nu_{\varepsilon}(y)\right]_+^{p-1} \frac{\partial \mathcal{P}_\varepsilon w_P}{\partial P_j}(y)    }{\left|x-y\right|^{\mu}}dxdy
			\\&=\left\{\begin{aligned}
				&H_1+H_2+H_3+H_4 +H_7    &\mbox{if}~ 2<p \leq 3      , \\
			&H_1+H_2+H_3+H_4  +H_5  +H_6     &\mbox{if}~  3<p   .
			\end{aligned}
			\right.
	\end{split}
\end{equation}
where 
\begin{equation*}
	H_1=\int_{  \Omega_{\varepsilon}}\int_{\Omega_{\varepsilon}}
	\frac{ \mathcal{P}_{\varepsilon} w^{p}_{P}(x)  \mathcal{P}_{\varepsilon} w^{p-1}_{P}(y)  \frac{\partial \mathcal{P}_\varepsilon w_P}{\partial P_j}(y)       }{\left|x-y\right|^{\mu}}
	dxdy,
\end{equation*}
\begin{equation*}
	\begin{split}
	H_2=&p\int_{  \Omega_{\varepsilon}}\int_{\Omega_{\varepsilon}}
	\frac{ \mathcal{P}_{\varepsilon} w^{p-1}_{P}(x) \nu_{\varepsilon} (x)  \mathcal{P}_{\varepsilon} w^{p-1}_{P}(y)  \frac{\partial \mathcal{P}_\varepsilon w_P}{\partial P_j}(y)       }{\left|x-y\right|^{\mu}}
	dxdy \\
	&+(p-1)\int_{  \Omega_{\varepsilon}}\int_{\Omega_{\varepsilon}}
	\frac{ \mathcal{P}_{\varepsilon} w^{p}_{P}(x) \mathcal{P}_{\varepsilon} w^{p-2}_{P}(y) \nu_{\varepsilon} (y)   \frac{\partial \mathcal{P}_\varepsilon w_P}{\partial P_j}(y)       }{\left|x-y\right|^{\mu}}
	dxdy,	
	\end{split}
\end{equation*}
\begin{equation*}
	H_3=O\left(\int_{  \Omega_{\varepsilon}}\int_{\Omega_{\varepsilon}}
	\frac{ \mathcal{P}_{\varepsilon} w^{p-1}_{P}(x)  \nu_{\varepsilon} (x) \mathcal{P}_{\varepsilon} w^{p-2}_{P}(y) \nu_{\varepsilon} (y)   \frac{\partial \mathcal{P}_\varepsilon w_P}{\partial P_j}(y)       }{\left|x-y\right|^{\mu}}
	dxdy\right),
\end{equation*}
\begin{equation*}
	H_4=O\left(\int_{  \Omega_{\varepsilon}}\int_{\Omega_{\varepsilon}}
	\frac{  \left[   \mathcal{P}_{\varepsilon} w^{p-2}_{P}(x)  \nu^2_\varepsilon (x)   +|\nu_\varepsilon(x)|^{p}     \right]    (u_\varepsilon)_+^{p-1}(y) \frac{\partial \mathcal{P}_\varepsilon w_P}{\partial P_j}(y)       }{\left|x-y\right|^{\mu}}
	dxdy\right),
\end{equation*}
\begin{equation*}
	H_5=O\left(\int_{  \Omega_{\varepsilon}}\int_{\Omega_{\varepsilon}}
	\frac{ (u_\varepsilon)_+^{p}(x) |\nu_\varepsilon(y)|^{p-1}
	 \frac{\partial \mathcal{P}_\varepsilon w_P}{\partial P_j}(y)       }{\left|x-y\right|^{\mu}}
	dxdy\right),
\end{equation*}
\begin{equation*}
	H_6=O\left(\int_{  \Omega_{\varepsilon}}\int_{\Omega_{\varepsilon}}
	\frac{ (u_\varepsilon)_+^{p}(x)      \mathcal{P}_{\varepsilon} w^{p-3}_{P}(y)      \nu^{2}_\varepsilon (y)
	 \frac{\partial \mathcal{P}_\varepsilon w_P}{\partial P_j}(y)       }{\left|x-y\right|^{\mu}}
	dxdy\right),
\end{equation*}
and 
\begin{equation*}
	H_7=O\left(\int_{  \Omega_{\varepsilon}}\int_{\Omega_{\varepsilon}}
	\frac{  \min \left\{ \mathcal{P}_{\varepsilon} w^{p-3}_{P}(y)      \nu^{2}_\varepsilon (y),   |\nu_\varepsilon(y)|^{p-1}  \right\}   \cdot  (u_\varepsilon)_+^{p}(x)  
	 \frac{\partial \mathcal{P}_\varepsilon w_P}{\partial P_j}(y)       }{\left|x-y\right|^{\mu}}
	dxdy\right).
\end{equation*}
First, from $\left\langle \nu_{\varepsilon} ,\frac{\partial \mathcal{P}_{\varepsilon}w_{P}}{\partial P_j}      \right\rangle =0  $  and equation \eqref{eqpw},  it follows that
\begin{equation}
	\begin{split}
		&\left\langle \mathcal{P}_{\varepsilon}w_{P}+\nu_{\varepsilon},\frac{\partial \mathcal{P}_\varepsilon w_P}{\partial P_j} \right\rangle -H_1
		\\ = 
		&\int_{\mathbb{R}^N} \int_{\Omega_{\varepsilon}}\frac{w_{P}^p(y)w_{P}^{p-1}(x) \frac{\partial \mathcal{P}_\varepsilon w_P}{\partial P_j}(x)}{\left|x-y\right|^{\mu}}dxdy
	-\int_{\Omega_{\varepsilon}}\int_{\Omega_{\varepsilon}}\frac{\mathcal{P}_{\varepsilon}w_{P}^{p-1}(x) \frac{\partial \mathcal{P}_\varepsilon w_P}{\partial P_j}(x) \mathcal{P}_{\varepsilon}w_{P}^{p}(y)}{\left|x-y\right|^{\mu}}dxdy
	\\ =&
	\int_{\mathbb{R}^N \backslash \Omega_{\varepsilon}} \int_{\Omega_{\varepsilon}}\frac{w_{P}^p(y)w_{P}^{p-1}(x) \frac{\partial \mathcal{P}_\varepsilon w_P}{\partial P_j}(x)}{\left|x-y\right|^{\mu}}dxdy
	\\& +\int_{\Omega_{\varepsilon}}\int_{\Omega_{\varepsilon}}
	\frac{w_{P}^{p-1}(x) \frac{\partial \mathcal{P}_\varepsilon w_P}{\partial P_j}(x) w_{P}^{p}(y)}{\left|x-y\right|^{\mu}}
	-\frac{w_{P}^{p-1}(x) \frac{\partial \mathcal{P}_\varepsilon w_P}{\partial P_j}(x) \mathcal{P}_{\varepsilon}w_{P}^{p}(y)}{\left|x-y\right|^{\mu}}dxdy
	\\& +\int_{\Omega_{\varepsilon}}\int_{\Omega_{\varepsilon}}\frac{w_{P}^{p-1}(x) \frac{\partial \mathcal{P}_\varepsilon w_P}{\partial P_j}(x) \mathcal{P}_{\varepsilon}w_{P}^{p}(y)}{\left|x-y\right|^{\mu}}-\frac{\mathcal{P}_{\varepsilon}w_{P}^{p-1}(x) \frac{\partial \mathcal{P}_\varepsilon w_P}{\partial P_j}(x) \mathcal{P}_{\varepsilon}w_{P}^{p}(y)}{\left|x-y\right|^{\mu}}
	dxdy
	\\ =&O\left(\int_{\Omega_{\varepsilon}}\int_{\Omega_{\varepsilon}}
	\frac{w_{P}^{p-1}(x) \frac{\partial \mathcal{P}_\varepsilon w_P}{\partial P_j}(x) 
	\left(  \mathcal{P}_{\varepsilon}w^{p-1}_{P}(y)\varphi_{P}(y) +\varphi^{p}_{P}(y) \right) 
	}{\left|x-y\right|^{\mu}}
	dxdy   \right)
	\\& +O\left(\int_{\Omega_{\varepsilon}}\int_{\Omega_{\varepsilon}}
	\frac{\left( \mathcal{P}_{\varepsilon}w^{p-2}_{P}(x)\varphi_{P}(x) +\varphi^{p-1}_{P}(x)      \right)
		\frac{\partial \mathcal{P}_\varepsilon w_P}{\partial P_j}(x) \mathcal{P}_{\varepsilon}w_{P}^{p}(y)
	}{\left|x-y\right|^{\mu}}
	dxdy   \right)
	\\& +O\left(e^{-\frac{pd}{\varepsilon}}          \right)
	\\ =&O\left(e^{-\frac{\min(p-1,2)d}{\varepsilon}+\frac{\delta}{\varepsilon}}          \right).
	\end{split}
\end{equation}

Now we estimate $H_2$. Using $\left\langle \nu_{\varepsilon} ,\frac{\partial \mathcal{P}_{\varepsilon}w_{P}}{\partial P_j} \right\rangle =0 $ and \eqref{eqpwpartial}, we obtain
\begin{equation*}\small
	\begin{split}
		-H_2={}&(p-1)\int_{\mathbb{R}^N}\int_{\Omega_{\varepsilon}}\frac{  w^{p-2}_{P}(x)\nu_{\varepsilon}(x)\frac{\partial w_{P}}{\partial P_j}(x) w^{p}_{P}(y) }{\left|x-y\right|^{\mu}}dxdy
		+ p\int_{\mathbb{R}^N}\int_{\Omega_{\varepsilon}}\frac{  w^{p-1}_{P}(x) \nu_{\varepsilon}(x) w^{p-1}_{P}(y) \frac{\partial  w_{P}}{\partial P_j}(y) }{\left|x-y\right|^{\mu}}dxdy
		\\& -(p-1)\int_{\Omega_{\varepsilon}}\int_{\Omega_{\varepsilon}}\frac{ \mathcal{P}_{\varepsilon} w^{p-2}_{P}(x)\nu_{\varepsilon}(x)\frac{\partial \mathcal{P}_{\varepsilon}w_{P}}{\partial P_j}(x)\mathcal{P}_{\varepsilon} w^{p}_{P}(y) }{\left|x-y\right|^{\mu}}dxdy
		- p\int_{\Omega_{\varepsilon}}\int_{\Omega_{\varepsilon}}\frac{\mathcal{P}_{\varepsilon} w^{p-1}_{P}(x) \nu_{\varepsilon}(x) \mathcal{P}_{\varepsilon} w^{p-1}_{P}(y) \frac{\partial \mathcal{P}_{\varepsilon} w_{P}}{\partial P_j}(y) }{\left|x-y\right|^{\mu}}dxdy
		\\={}& p\left(H_{2,1}+\cdots+H_{2,4}\right)+(p-1)\left(H_{2,5}+\cdots+H_{2,8}\right),
	\end{split}
\end{equation*}
where
\begin{equation*}
	H_{2,1}=\int_{\mathbb{R}^N\setminus\Omega_{\varepsilon}}\int_{\Omega_{\varepsilon}}\frac{w^{p-1}_{P}(x)\nu_{\varepsilon}(x)w^{p-1}_{P}(y)\frac{\partial w_{P}}{\partial P_j}(y)}{|x-y|^{\mu}}dxdy,
\end{equation*}
\begin{equation*}
	H_{2,2}=\int_{\Omega_{\varepsilon}}\int_{\Omega_{\varepsilon}}\frac{\left(w^{p-1}_{P}-\mathcal{P}_{\varepsilon}w^{p-1}_{P}\right)(x)\nu_{\varepsilon}(x)w^{p-1}_{P}(y)\frac{\partial w_{P}}{\partial P_j}(y)}{|x-y|^{\mu}}dxdy,
\end{equation*}
\begin{equation*}
	H_{2,3}=\int_{\Omega_{\varepsilon}}\int_{\Omega_{\varepsilon}}\frac{\mathcal{P}_{\varepsilon}w^{p-1}_{P}(x)\nu_{\varepsilon}(x)\left(w^{p-1}_{P}-\mathcal{P}_{\varepsilon}w^{p-1}_{P}\right)(y)\frac{\partial w_{P}}{\partial P_j}(y)}{|x-y|^{\mu}}dxdy,
\end{equation*}
\begin{equation*}
	H_{2,4}=\int_{\Omega_{\varepsilon}}\int_{\Omega_{\varepsilon}}\frac{\mathcal{P}_{\varepsilon}w^{p-1}_{P}(x)\nu_{\varepsilon}(x)\mathcal{P}_{\varepsilon}w^{p-1}_{P}(y)\frac{\partial \varphi_{P}}{\partial P_j}(y)}{|x-y|^{\mu}}dxdy,
\end{equation*}
\begin{equation*}
	H_{2,5}=\int_{\mathbb{R}^N\setminus\Omega_{\varepsilon}}\int_{\Omega_{\varepsilon}}\frac{w^{p-2}_{P}(x)\nu_{\varepsilon}(x)\frac{\partial w_{P}}{\partial P_j}(x)w^{p}_{P}(y)}{|x-y|^{\mu}}dxdy,
\end{equation*}
\begin{equation*}
	H_{2,6}=\int_{\Omega_{\varepsilon}}\int_{\Omega_{\varepsilon}}\frac{w^{p-2}_{P}(x)\nu_{\varepsilon}(x)\frac{\partial w_{P}}{\partial P_j}(x)\left(w^{p}_{P}-\mathcal{P}_{\varepsilon}w^{p}_{P}\right)(y)}{|x-y|^{\mu}}dxdy,
\end{equation*}
\begin{equation*}
	H_{2,7}=\int_{\Omega_{\varepsilon}}\int_{\Omega_{\varepsilon}}\frac{\left(w^{p-2}_{P}-\mathcal{P}_{\varepsilon}w^{p-2}_{P}\right)(x)\nu_{\varepsilon}(x)\frac{\partial w_{P}}{\partial P_j}(x)\mathcal{P}_{\varepsilon}w^{p}_{P}(y)}{|x-y|^{\mu}}dxdy,
\end{equation*}
\begin{equation*}
	H_{2,8}=\int_{\Omega_{\varepsilon}}\int_{\Omega_{\varepsilon}}\frac{\mathcal{P}_{\varepsilon}w^{p-2}_{P}(x)\nu_{\varepsilon}(x)\frac{\partial \varphi_{P}}{\partial P_j}(x)\mathcal{P}_{\varepsilon}w^{p}_{P}(y)}{|x-y|^{\mu}}dxdy.
\end{equation*}
By Lemma \ref{es5}, arguing as for $F_1$, $F_2$ and $F_4$ in the proof of Lemma \ref{L1}, we obtain
\begin{equation*}
	H_{2,1},H_{2,5}=O\left(e^{-\frac{pd}{\varepsilon}}\left\|\nu_{\varepsilon}\right\|\right),\quad
	H_{2,2},H_{2,3},H_{2,8}=O\left(e^{-\frac{\min\left\{p-1,2\right\}d}{\varepsilon}+\frac{\delta}{\varepsilon}}\left\|\nu_{\varepsilon}\right\|\right),\quad
	H_{2,4},H_{2,6}=O\left(e^{-\frac{2d}{\varepsilon}+\frac{\delta}{\varepsilon}}\left\|\nu_{\varepsilon}\right\|\right).
\end{equation*}
For $H_{2,7}$, we distinguish two cases; the second one is more delicate.

(i) If  $p>3$, we have 
\begin{equation*}
	\begin{split}
		H_{2,7}=&\int_{\Omega_{\varepsilon}}\int_{\Omega_{\varepsilon}}
\frac{ \nu_{\varepsilon}(x)\frac{\partial w_{P}}{\partial P_j}(x) \mathcal{P}_{\varepsilon}w^{p}_{P}(y) \left( w^{p-2}_{P}(x) - \mathcal{P}_{\varepsilon}w^{p-2}_{P}(x) \right) }{|x-y|^{\mu}}
dxdy
\\ =&O\Big( \int_{\Omega_{\varepsilon}}\int_{\Omega_{\varepsilon}}
\frac{ \nu_{\varepsilon}(x)\frac{\partial w_{P}}{\partial P_j}(x) \mathcal{P}_{\varepsilon}w^{p}_{P}(y) \left( \mathcal{P}_{\varepsilon}w^{p-3}_{P}(x)  \varphi_{P}(x)+ \varphi^{p-2}_{P}(x) \right) }{|x-y|^{\mu}}dxdy\Big) 
\\=&\left\{\begin{aligned}
				&O\left(e^{-\frac{2d}{\varepsilon}+\frac{\delta}{\varepsilon}}   \left\|\nu_{\varepsilon}\right\|        \right)    \quad &\mbox{if}~ p\geq 4       , \\
			&  O\left(e^{-\frac{(p-2)d}{\varepsilon}+\frac{\delta}{\varepsilon}}   \left\|\nu_{\varepsilon}\right\|        \right)     \quad    &\mbox{if}~  3<p <4  .
			\end{aligned}
			\right.
	\end{split}
\end{equation*}

(ii) If  $2<p\leq3$, we decompose the integration region $\Omega_{\varepsilon} \times \Omega_{\varepsilon} $  into $\Omega_{\varepsilon} \times \left(\Omega_{\varepsilon} \cap  \left\{|x-P|\geq(1-\delta)d/\varepsilon \right\}  \right)  $  and $\Omega_{\varepsilon} \times   \left\{|x-P|   <(1-\delta)d/\varepsilon\right\}    $.  For a fixed sufficiently small $\delta>0$, we obtain 
 \begin{equation*}
	\begin{split}
	&	\int_{\Omega_{\varepsilon}}\int_{\Omega_{\varepsilon}   \backslash B_{\frac{(1-\delta)d}{\varepsilon}}(P)}
\frac{ \nu_{\varepsilon}(x)\frac{\partial w_{P}}{\partial P_j}(x) \mathcal{P}_{\varepsilon}w^{p}_{P}(y) \left( w^{p-2}_{P}(x) - \mathcal{P}_{\varepsilon}w^{p-2}_{P}(x) \right) }{|x-y|^{\mu}}
dxdy
\\=	&O\Big(\int_{\Omega_{\varepsilon}}\int_{\Omega_{\varepsilon}   \backslash B_{\frac{(1-\delta)d}{\varepsilon}}(P)}
\frac{ \nu_{\varepsilon}(x)\frac{\partial w_{P}}{\partial P_j}(x) w^{p}_{P}(y)  w^{p-2}_{P}(x)  }{|x-y|^{\mu}}
dxdy\Big)
\\
=&O\Big(\left\|  w^{p-2}_{P}  \frac{\partial w_{P}}{\partial P_j} \right\|_{L^{\frac{2N}{N-\mu}}(\Omega_{\varepsilon}   \backslash B_{\frac{(1-\delta)d}{\varepsilon}}(P) )} 
\left\| \nu_{\varepsilon}  \right\|_{L^{2}(\Omega_{\varepsilon}   \backslash B_{\frac{(1-\delta)d}{\varepsilon}}(P) )} 
 \left\|  w^{p}_{P}  \right\|_{L^{\frac{2N}{2N-\mu}}(\Omega_{\varepsilon}   )}   \Big)  
 \\
=&O\left(
	\left(\int_{\frac{(1-\delta)d}{\varepsilon}}^{+\infty }\left(\frac{e^{-r}}{r^{(N-1)/2}}\right)   ^{\frac{2N(p-1)}{N-\mu}} r^{N-1}  dr \right) ^{\frac{N-\mu}{2N}} 
\left\| \nu_{\varepsilon}  \right\|
\right)\\
=&O\left(
	e^{-\frac{(p-1)(1-\delta)d}{\varepsilon}} 
\left\| \nu_{\varepsilon}  \right\|
\right). \end{split}
 \end{equation*}
 On the other hand,  from the definition of $\psi_{0,Q}$, we obtain
\begin{equation*}
	\psi_{0,Q}(z)\geq d+\operatorname{dist}(z,\partial\Omega), \quad \forall z\in\Omega.
\end{equation*}
For $\varepsilon>0$ small, it follows from Proposition  \ref{prop1} that 
\begin{equation*}
	  \psi_{P}(\varepsilon x) \geq \psi_{0,Q}(\varepsilon x)   -\delta d \geq  d+ \operatorname{dist}(\varepsilon x,\partial\Omega)  -\delta d \geq \varepsilon|x-P| +\delta d, \quad \forall |x-P| <\frac{(1-\delta)d}{\varepsilon}.
\end{equation*}
Thus
\begin{equation*}
	  \varphi_{P}(x)=e^{-\frac{\psi_{P}(\varepsilon x)}{\varepsilon}}\leq  e^{-|x-P|-\frac{\delta d}{\varepsilon}} \leq C e^{-\frac{\delta d}{2\varepsilon}}w_{P}(x),       \quad \forall |x-P| <\frac{(1-\delta)d}{\varepsilon},
\end{equation*}
and 
\begin{equation} \label{es10}
	 \mathcal{P}_{\varepsilon}w_{P}(x)=w_{P}(x)-\varphi_{P}(x) \geq \frac{1}{2}w_{P}(x) ,       \quad \forall |x-P| <\frac{(1-\delta)d}{\varepsilon}. 
\end{equation}
By Lemma \ref{es4} and \eqref{es10}, we obtain 
\begin{equation*}
	\begin{split}
		&\int_{\Omega_{\varepsilon}}\int_{B_{\frac{(1-\delta)d}{\varepsilon}}(P)}
\frac{ \nu_{\varepsilon}(x)\frac{\partial w_{P}}{\partial P_j}(x) \mathcal{P}_{\varepsilon}w^{p}_{P}(y) \left( w^{p-2}_{P}(x) - \mathcal{P}_{\varepsilon}w^{p-2}_{P}(x) \right) }{|x-y|^{\mu}}
dxdy \\ =&O\left(   \int_{\Omega_{\varepsilon}}\int_{B_{\frac{(1-\delta)d}{\varepsilon}}(P)}
\frac{ \nu_{\varepsilon}(x)\frac{\partial w_{P}}{\partial P_j}(x) \mathcal{P}_{\varepsilon}w^{p}_{P}(y)   \mathcal{P}_{\varepsilon}w^{p-3}_{P}(x)\varphi_{P}(x)
 }{|x-y|^{\mu}}
dxdy      \right)
\\ =&O\left(   \int_{\Omega_{\varepsilon}}\int_{B_{\frac{(1-\delta)d}{\varepsilon}}(P)}
\frac{ \nu_{\varepsilon}(x)\frac{\partial w_{P}}{\partial P_j}(x) \mathcal{P}_{\varepsilon}w^{p}_{P}(y)   w^{p-3}_{P}(x)\varphi_{P}(x)
 }{|x-y|^{\mu}}
dxdy      \right)
\\ =&O\left( \left\|  w^{p-3}_{P}\frac{\partial w_{P}}{\partial P_j} \varphi_{P} \right\|_{L^{\frac{2N}{N-\mu}}( B_{\frac{(1-\delta)d}{\varepsilon}}(P) )}        \left\| \nu_{\varepsilon} \right\|_{L^{2}( B_{\frac{(1-\delta)d}{\varepsilon}}(P) )} 
 \left\|   \mathcal{P}_{\varepsilon}w^{p}_{P}\right\|_{L^{\frac{2N}{2N-\mu}}(\Omega_{\varepsilon}    )}  \right)
 \\ =&O\left(    e^{-\frac{(p-1)d}{\varepsilon}+\frac{\delta}{\varepsilon}}    \left\| \nu_{\varepsilon} \right\| 
 \right). 
	\end{split}
\end{equation*}
Thus 
\begin{equation*}
	H_{2,7}=\left\{\begin{aligned}
				&O\left( e^{-\frac{(p-1)d}{\varepsilon}+\frac{\delta}{\varepsilon}}    \left\|\nu_{\varepsilon}\right\|     +  	e^{-\frac{(p-1)(1-\delta)d}{\varepsilon}}     \left\|\nu_{\varepsilon}\right\|        \right)    \quad &\mbox{if}~ 2<p\leq 3   , \\
			&  O\left(e^{-\frac{\min \left\{2,p-2\right\}d}{\varepsilon}+\frac{\delta}{\varepsilon}}   \left\|\nu_{\varepsilon}\right\|        \right)     \quad    &\mbox{if}~ p>3 .
			\end{aligned}
			\right.
\end{equation*}
Therefore we can choose $0<\delta <\delta^*$, where
\begin{equation}
	\delta^* =\left\{\begin{aligned}
				& \min \left\{\frac{p-2}{p-1},\frac{(p-2)\delta_0}{6},\frac{\delta_0}{6},\frac{(p-2)\delta_0}{3+\delta_0} \right\}   \quad &\mbox{if}~ 2<p\leq 3   , \\
			&   \min \left\{\frac{p-2}{p-1},\frac{(p-2)\delta_0}{6},\frac{\delta_0}{6} ,(p-3)\delta_0 \right\}   \quad    &\mbox{if}~ p>3 ,
			\end{aligned}
			\right.
\end{equation}
so that $$e^{-\frac{pd}{\varepsilon}} ,e^{-\frac{\min \left\{p-1,2\right\}d}{\varepsilon}+\frac{\delta}{\varepsilon}} ,e^{-\frac{2d}{\varepsilon}+\frac{\delta}{\varepsilon}} ,	e^{-\frac{(p-1)(1-\delta)d}{\varepsilon}}   =O\left(e^{-\frac{d}{\varepsilon}} \right).$$  
 Moreover, it is easy to verify that
\begin{equation*}
	\left\| \nu_{\varepsilon} \right\|=O\left( e^{-    \frac{{\min\left\{{p-1},2\right\} }d}{\varepsilon}+\frac{\delta }{\varepsilon}} \right)=O\left( e^{-    \frac{{\min\left\{p,3\right\} }d}{2\varepsilon}-\frac{2\delta }{\varepsilon}} \right)
\end{equation*}
when $0<\delta <\delta^*$ holds. Thus 
\begin{equation}\label{es22}
H_2=O\left(   e^{-\frac{d}{\varepsilon}}      \left\| \nu_{\varepsilon} \right\|   \right)=O\left( e^{-    \frac{{\min\left\{p+2,5\right\} }d}{2\varepsilon}-\frac{2\delta }{\varepsilon}} \right).
\end{equation}
Next, we estimate $H_7$. When $2<p\leq3$,  we find that 
\begin{equation}\label{es24}
	\begin{split}
		H_7=&O\Big(\int_{  \Omega_{\varepsilon}}\int_{\Omega_{\varepsilon}}
	\frac{  \min \left\{ \mathcal{P}_{\varepsilon} w^{p-3}_{P}(y)      \nu^{2}_\varepsilon (y),   |\nu_\varepsilon(y)|^{p-1}  \right\}   \cdot  (u_\varepsilon)_+^{p}(x)  
	 \frac{\partial \mathcal{P}_\varepsilon w_P}{\partial P_j}(y)       }{\left|x-y\right|^{\mu}}
	dxdy  \Big)
	\\=&O\Big(     \int_{ \Omega_{\varepsilon}   \backslash B_{\frac{(1-\delta)d}{\varepsilon}}(P)}\int_{\Omega_{\varepsilon}}
	\frac{ |\nu_\varepsilon(y)|^{p-1}  (u_\varepsilon)_+^{p}(x)  
	 \frac{\partial \mathcal{P}_\varepsilon w_P}{\partial P_j}(y)       }{\left|x-y\right|^{\mu}}
	dxdy
	\\&+ \int_{  B_{\frac{(1-\delta)d}{\varepsilon}}(P)}\int_{\Omega_{\varepsilon}}
	\frac{ \mathcal{P}_{\varepsilon} w^{p-3}_{P}(y)      \nu^{2}_\varepsilon (y)  (u_\varepsilon)_+^{p}(x)  
	 \frac{\partial \mathcal{P}_\varepsilon w_P}{\partial P_j}(y)       }{\left|x-y\right|^{\mu}}
	dxdy
		              \Big)
	\\=&O \Big(  \left\|  \frac{\partial \mathcal{P}_\varepsilon w_P}{\partial P_j}   \right\|_{L^{\frac{2N}{N-\mu}}(\Omega_{\varepsilon}   \backslash B_{\frac{(1-\delta)d}{\varepsilon}}(P) )}    \left\| \nu_{\varepsilon}  \right\| ^{p-1} +  \left\| \nu_{\varepsilon}  \right\| ^{2} \Big)
	\\=&O \Big(   e^{-\frac{(1-\delta)d}{\varepsilon}}  \left\| \nu_{\varepsilon}  \right\| ^{p-1} +  \left\| \nu_{\varepsilon}  \right\| ^{2} \Big)
	\\=&O \Big(   e^{-\frac{2d}{\varepsilon}-\frac{2\delta}{\varepsilon}} \Big). 
	\end{split}
\end{equation}
In the last equality, we used the fact that $0<\delta <\delta^*\leq \frac{(p-2)\delta_0}{3+\delta_0}$.    Similarly,   we have 
\begin{equation}\label{es23}
	H_3=H_4=H_5=H_6=O\left(  \left\|\nu_{\varepsilon}\right\|^{2}         \right)=O\left( e^{-    \frac{{\min\left\{p,3\right\} }d}{\varepsilon}-\frac{2\delta }{\varepsilon}} \right), 
\end{equation}
and
\begin{equation}\label{es21}
	\left\langle \mathcal{P}_{\varepsilon}w_{P}+\nu_{\varepsilon},\frac{\partial \mathcal{P}_\varepsilon w_P}{\partial P_j} \right\rangle -H_1=O\left(e^{-\frac{\min(p-1,2)d}{\varepsilon}+\frac{\delta}{\varepsilon}}          \right)    = O\left( e^{-    \frac{{\min\left\{p,3\right\} }d}{2\varepsilon}-\frac{2\delta }{\varepsilon}} \right).
\end{equation}

Combining \eqref{ess1}--\eqref{es12} with \eqref{es22}--\eqref{es21}, we obtain
\begin{equation} 
		 \sum_{i=1}^{N} 
		\sigma_{\varepsilon,i}\left\langle \frac{\partial \mathcal{P}_\varepsilon w_P}{\partial P_i}, \frac{\partial \mathcal{P}_\varepsilon w_P}{\partial P_j}   \right\rangle = \left\langle I'(\mathcal{P}_{\varepsilon}w_{P}+\nu_{\varepsilon}), \frac{\partial \mathcal{P}_\varepsilon w_P}{\partial P_j}   \right\rangle =O\left( e^{-    \frac{{\min\left\{p,3\right\} }d}{2\varepsilon}-\frac{2\delta }{\varepsilon}} \right).
	\end{equation}
Together with Lemma \ref{ot},  we conclude that
\begin{equation*}
	\sigma_{\varepsilon,i} =O\left( e^{-    \frac{{\min\left\{p,3\right\} }d}{2\varepsilon}-\frac{2\delta }{\varepsilon}} \right).
\end{equation*}
\end{proof}
\begin{Prop} \label{eskappa}
		Given $\delta_0 >0  $ with $d=\operatorname{dist}(Q,\partial\Omega)\geq\delta_0$ and  $0<\delta <\delta^*$,  
	there exists $$\varepsilon_1=\varepsilon_1(\delta_0,\delta,p,\mu,\Omega)>0$$
	such that for all $0<\varepsilon<\varepsilon_1$, we have 
	\begin{equation}
		\begin{split}
			\frac{\partial \mathcal{K} }{\partial P_j}(P) =&- \frac{\partial \psi_P}{\partial z_j}(Q)\int_{\Omega_{\varepsilon}}\int_{\Omega_{\varepsilon}}  \frac{  \varphi_{P}(x)   	 w^{p-1}_P(x) w_{P}^{p}(y)}{\left|x-y\right|^{\mu}}dxdy
	 \\ &- \int_{\Omega_{\varepsilon}}\int_{\Omega_{\varepsilon}}  \frac{  \varphi_{P}(x)  \left[\frac{\partial \psi_P}{\partial z_j}(\varepsilon x) -\frac{\partial \psi_P}{\partial z_j}(\varepsilon P)\right] 	 w^{p-1}_P(x) w_{P}^{p}(y)}{\left|x-y\right|^{\mu}}dxdy   +O (   e^{-\frac{2d}{\varepsilon}-\frac{2\delta}{\varepsilon}} )  ,
		\end{split}
	\end{equation}
	where, as always, $Q=\varepsilon P$. 
\end{Prop}
\begin{proof}
	By the definition of $ \mathcal{K} (P)$  and Lemma \ref{essigma}, we obtain
	\begin{equation}\label{partial2}
		\begin{split}
			\frac{\partial \mathcal{K} }{\partial P_j}(P)=&\left\langle I'(\mathcal{P}_{\varepsilon}w_{P}+\nu_{\varepsilon}),\frac{\partial \mathcal{P}_\varepsilon w_P}{\partial P_j} \right\rangle+\left\langle I'(\mathcal{P}_{\varepsilon}w_{P}+\nu_{\varepsilon}),\frac{\partial \nu_{\varepsilon}}{\partial P_j} \right\rangle
\\ =&\left\langle I'(\mathcal{P}_{\varepsilon}w_{P}+\nu_{\varepsilon}),\frac{\partial \mathcal{P}_\varepsilon w_P}{\partial P_j} \right\rangle +\sum_{i=1}^{N} 
		\sigma_{\varepsilon,i}\left\langle \frac{\partial \mathcal{P}_\varepsilon w_P}{\partial P_i}, \frac{\partial \nu_{\varepsilon}}{\partial P_j}  \right\rangle 
		\\ =&\left\langle I'(\mathcal{P}_{\varepsilon}w_{P}+\nu_{\varepsilon}),\frac{\partial \mathcal{P}_\varepsilon w_P}{\partial P_j} \right\rangle -\sum_{i=1}^{N} 
		\sigma_{\varepsilon,i}\left\langle \frac{\partial^2 \mathcal{P}_\varepsilon w_P}{\partial P_i \partial P_j}, \nu_{\varepsilon}  \right\rangle 
			\\ =&\left\langle I'(\mathcal{P}_{\varepsilon}w_{P}+\nu_{\varepsilon}),\frac{\partial \mathcal{P}_\varepsilon w_P}{\partial P_j} \right\rangle +O\left( e^{-    \frac{{\min\left\{p,3\right\} }d}{\varepsilon}-\frac{2\delta }{\varepsilon}} \right).
		\end{split}
	\end{equation}
For the first term on the right-hand side of \eqref{partial2}, by \eqref{es11} and \eqref{es12}, we have
\begin{equation}
	\begin{split}
			&\left\langle I'(\mathcal{P}_{\varepsilon}w_{P}+\nu_{\varepsilon}),\frac{\partial \mathcal{P}_\varepsilon w_P}{\partial P_j} \right\rangle=\left\langle \mathcal{P}_{\varepsilon}w_{P}+\nu_{\varepsilon},\frac{\partial \mathcal{P}_\varepsilon w_P}{\partial P_j} \right\rangle 
			 -\int_{\Omega_{\varepsilon}}\int_{\Omega_{\varepsilon}}\frac{    (u_\varepsilon)_+^{p}(x)\,(u_\varepsilon)_+^{p-1}(y) \frac{\partial \mathcal{P}_\varepsilon w_P}{\partial P_j}(y)    }{\left|x-y\right|^{\mu}}dxdy
			 \\ =& \int_{\mathbb{R}^N} \int_{\Omega_{\varepsilon}}\frac{w_{P}^p(y)w_{P}^{p-1}(x) \frac{\partial \mathcal{P}_\varepsilon w_P}{\partial P_j}(x)}{\left|x-y\right|^{\mu}}dxdy
	-\int_{\Omega_{\varepsilon}}\int_{\Omega_{\varepsilon}}\frac{\mathcal{P}_{\varepsilon}w_{P}^{p-1}(x) \frac{\partial \mathcal{P}_\varepsilon w_P}{\partial P_j}(x) \mathcal{P}_{\varepsilon}w_{P}^{p}(y)}{\left|x-y\right|^{\mu}}dxdy +O (   e^{-\frac{2d}{\varepsilon}-\frac{2\delta}{\varepsilon}} )
	\\ =&\underbrace{\int_{\Omega_{\varepsilon}}\int_{\Omega_{\varepsilon}}
	\frac{w_{P}^{p-1}(x) \frac{\partial \mathcal{P}_\varepsilon w_P}{\partial P_j}(x) w_{P}^{p}(y)}{\left|x-y\right|^{\mu}}
	-\frac{w_{P}^{p-1}(x) \frac{\partial \mathcal{P}_\varepsilon w_P}{\partial P_j}(x) \mathcal{P}_{\varepsilon}w_{P}^{p}(y)}{\left|x-y\right|^{\mu}}dxdy}_{:=J_1}
	\\& +\underbrace{\int_{\Omega_{\varepsilon}}\int_{\Omega_{\varepsilon}}\frac{w_{P}^{p-1}(x) \frac{\partial \mathcal{P}_\varepsilon w_P}{\partial P_j}(x) \mathcal{P}_{\varepsilon}w_{P}^{p}(y)}{\left|x-y\right|^{\mu}}-\frac{\mathcal{P}_{\varepsilon}w_{P}^{p-1}(x) \frac{\partial \mathcal{P}_\varepsilon w_P}{\partial P_j}(x) \mathcal{P}_{\varepsilon}w_{P}^{p}(y)}{\left|x-y\right|^{\mu}}
	dxdy}_{:=J_2}
	\\& +\underbrace{\int_{\mathbb{R}^N \backslash \Omega_{\varepsilon}} \int_{\Omega_{\varepsilon}}\frac{w_{P}^p(y)w_{P}^{p-1}(x) \frac{\partial \mathcal{P}_\varepsilon w_P}{\partial P_j}(x)}{\left|x-y\right|^{\mu}}dxdy}_{:=J_3} +O (   e^{-\frac{2d}{\varepsilon}-\frac{2\delta}{\varepsilon}} ).
	\end{split}
\end{equation}
By Lemmas \ref{es4},  \ref{es5} and  \ref{esphi}, a direct computation yields that
\begin{equation*}\small
	\begin{split}
		J_1=&p\int_{\Omega_{\varepsilon}}\int_{\Omega_{\varepsilon}}\frac{w_{P}^{p-1}(x) \frac{\partial \mathcal{P}_\varepsilon w_P}{\partial P_j}(x) \mathcal{P}_{\varepsilon}w_{P}^{p-1}(y)\varphi_{P}(y) }{\left|x-y\right|^{\mu}}dxdy
		+O\left(\int_{\Omega_{\varepsilon}}\int_{\Omega_{\varepsilon}}\frac{w_{P}^{p-1}(x)\left|\frac{\partial \mathcal{P}_\varepsilon w_P}{\partial P_j}(x)\right|\left(\mathcal{P}_{\varepsilon}w_{P}^{p-2}\varphi^2_{P}+\varphi^p_{P}\right)(y)}{\left|x-y\right|^{\mu}}dxdy\right)
		\\=&p\int_{\Omega_{\varepsilon}}\int_{\Omega_{\varepsilon}}\frac{w_{P}^{p-1}(x) \frac{\partial  w_P}{\partial P_j}(x) w_{P}^{p-1}(y)\varphi_{P}(y) }{\left|x-y\right|^{\mu}}dxdy
		\\&+O\left(\int_{\Omega_{\varepsilon}}\int_{\Omega_{\varepsilon}}\frac{w_{P}^{p-1}(x)\left|\frac{\partial \mathcal{P}_\varepsilon w_P}{\partial P_j}(x)\right|\left(\mathcal{P}_{\varepsilon}w_{P}^{p-2}\varphi^2_{P}+\varphi^p_{P}\right)(y)+w_{P}^{p-1}(x)\varphi_{P}(x)w_{P}^{p-1}(y)\varphi_{P}(y)}{\left|x-y\right|^{\mu}}dxdy\right)
		\\=&p\int_{\Omega_{\varepsilon}}\int_{\Omega_{\varepsilon}}\frac{w_{P}^{p-1}(x) \frac{\partial  w_P}{\partial P_j}(x) w_{P}^{p-1}(y)\varphi_{P}(y) }{\left|x-y\right|^{\mu}}dxdy +O\left(e^{-\frac{\min\left\{p,4\right\}d}{\varepsilon}+\frac{2\delta}{\varepsilon}}        \right).
	\end{split}
\end{equation*}
In the second equality, we used $\left|\frac{\partial\varphi_P}{\partial P_j}\right|\leq C\varphi_P$.
Similarly,
\begin{equation*}
	\begin{split}
		J_2=&
	(p-1)\int_{\Omega_{\varepsilon}}\int_{\Omega_{\varepsilon}}  \frac{\mathcal{P}_{\varepsilon}w_{P}^{p-2}(x)\varphi_{P}(x) \frac{\partial \mathcal{P}_\varepsilon w_P}{\partial P_j}(x) \mathcal{P}_{\varepsilon}w_{P}^{p}(y)}{\left|x-y\right|^{\mu}}
	dxdy+O\left(e^{-\frac{\min\left\{p,4\right\}d}{\varepsilon}+\frac{\delta}{\varepsilon}}        \right)
	\\ =& 
	(p-1)\int_{\Omega_{\varepsilon}}\int_{\Omega_{\varepsilon}}  \frac{w_{P}^{p-2}(x)\varphi_{P}(x) \frac{\partial w_P}{\partial P_j}(x) w_{P}^{p}(y)}{\left|x-y\right|^{\mu}}
	dxdy+O\left(e^{-\frac{\min\left\{p,4\right\}d}{\varepsilon}+\frac{2\delta}{\varepsilon}}        \right),
	\end{split}
\end{equation*}
\begin{equation*}
	J_3=\int_{\mathbb{R}^N \backslash \Omega_{\varepsilon}} \int_{\Omega_{\varepsilon}}\frac{w_{P}^p(y)w_{P}^{p-1}(x) \frac{\partial \mathcal{P}_\varepsilon w_P}{\partial P_j}(x)}{\left|x-y\right|^{\mu}}dxdy=O\left(e^{-\frac{pd}{\varepsilon}}        \right).
\end{equation*}
Thus  we obtain 
\begin{equation}
	\begin{split}
		\left\langle I'(\mathcal{P}_{\varepsilon}w_{P}+\nu_{\varepsilon}),\frac{\partial \mathcal{P}_\varepsilon w_P}{\partial P_j} \right\rangle=&p\int_{\Omega_{\varepsilon}}\int_{\Omega_{\varepsilon}}\frac{w_{P}^{p-1}(x) \frac{\partial  w_P}{\partial P_j}(x) w_{P}^{p-1}(y)\varphi_{P}(y) }{\left|x-y\right|^{\mu}}dxdy
		\\+(p-1)&\int_{\Omega_{\varepsilon}}\int_{\Omega_{\varepsilon}}  \frac{w_{P}^{p-2}(x)\varphi_{P}(x) \frac{\partial w_P}{\partial P_j}(x) w_{P}^{p}(y)}{\left|x-y\right|^{\mu}}
	dxdy+O (   e^{-\frac{2d}{\varepsilon}-\frac{2\delta}{\varepsilon}} ).
	\end{split}
\end{equation}
Moreover, since $\frac{\partial w_P}{\partial P_j}(x)=-\frac{\partial w_P}{\partial x_j}(x)$, integration by parts gives 
\begin{equation}\label{es25}
	\begin{split}
		\left\langle I'(\mathcal{P}_{\varepsilon}w_{P}+\nu_{\varepsilon}),\frac{\partial \mathcal{P}_\varepsilon w_P}{\partial P_j} \right\rangle=&-\int_{\Omega_{\varepsilon}}\int_{\Omega_{\varepsilon}}\frac{ \frac{\partial  w_P^p}{\partial x_j}(x) w_{P}^{p-1}(y)\varphi_{P}(y) }{\left|x-y\right|^{\mu}}dxdy
		\\&-\int_{\Omega_{\varepsilon}}\int_{\Omega_{\varepsilon}}  \frac{\varphi_{P}(x) \frac{\partial w^{p-1}_P}{\partial x_j}(x) w_{P}^{p}(y)}{\left|x-y\right|^{\mu}}
	dxdy+O (   e^{-\frac{2d}{\varepsilon}-\frac{2\delta}{\varepsilon}} ) 
	\\ =&\int_{\Omega_{\varepsilon}}\int_{\Omega_{\varepsilon}}\frac{ w_P^p(x) w_{P}^{p-1}(y)\varphi_{P}(y)(-\mu)(x_j-y_j) }{\left|x-y\right|^{\mu+2}}dxdy
	\\ &+\int_{\Omega_{\varepsilon}}\int_{\Omega_{\varepsilon}}  \frac{   \frac{\partial \varphi_{P}}{\partial x_j}(x)	 w^{p-1}_P(x) w_{P}^{p}(y)}{\left|x-y\right|^{\mu}}dxdy
	\\ &+\int_{\Omega_{\varepsilon}}\int_{\Omega_{\varepsilon}}  \frac{\varphi_{P}(x)  w^{p-1}_P(x) w_{P}^{p}(y)  (-\mu)(x_j-y_j)  }{\left|x-y\right|^{\mu+2}}
	dxdy+O (   e^{-\frac{2d}{\varepsilon}-\frac{2\delta}{\varepsilon}} ) 
	\\ =& -\int_{\Omega_{\varepsilon}}\int_{\Omega_{\varepsilon}}  \frac{  \varphi_{P}(x)   \frac{\partial \psi_P}{\partial z_j}(\varepsilon x)	 w^{p-1}_P(x) w_{P}^{p}(y)}{\left|x-y\right|^{\mu}}dxdy   +O (   e^{-\frac{2d}{\varepsilon}-\frac{2\delta}{\varepsilon}} ) 
	\\ =&- \frac{\partial \psi_P}{\partial z_j}(Q)\int_{\Omega_{\varepsilon}}\int_{\Omega_{\varepsilon}}  \frac{  \varphi_{P}(x)   	 w^{p-1}_P(x) w_{P}^{p}(y)}{\left|x-y\right|^{\mu}}dxdy
	 \\ &- \int_{\Omega_{\varepsilon}}\int_{\Omega_{\varepsilon}}  \frac{  \varphi_{P}(x)  \left[\frac{\partial \psi_P}{\partial z_j}(\varepsilon x) -\frac{\partial \psi_P}{\partial z_j}(Q)\right] 	 w^{p-1}_P(x) w_{P}^{p}(y)}{\left|x-y\right|^{\mu}}dxdy   +O (   e^{-\frac{2d}{\varepsilon}-\frac{2\delta}{\varepsilon}} ) . 
	\end{split}
\end{equation}
The proposition follows from \eqref{partial2} and \eqref{es25}. 
\end{proof}

We now prove Theorem \ref{main2}. Without loss of generality, we may assume that the unit vectors $e_1,\cdots,e_N$ in Definition \ref{saddle} are the standard basis vectors of $\mathbb{R}^N$, that is, 
\begin{equation*}
	e_j=(0,\cdots,0,\underset{  \underset{\text{the }j\text{-th position}}{\downarrow }  }{1},0,\cdots,0).
\end{equation*}

Define $$d_0:=\operatorname{dist}\left(Q_0,   \partial\Omega   \right)=\operatorname{dist}\left((Q_0^1,Q_0^2),   \partial\Omega   \right),$$ 
and 
\begin{equation}\label{delta1}
\delta_1:=\min_{Q^1\in\partial D_1, Q^2\in D_2}  \operatorname{dist}\left((Q^1,Q^2),   \partial\Omega   \right)    -d_0  >0. 
\end{equation}
Fix $0<\delta_0<\operatorname{dist}(D,\partial\Omega)$, so that $\mathcal{K}$ is of class $C^1$ in a neighborhood of $\frac{D}{\varepsilon}$. Let $$\eta _1= \left(\frac{1}{2}-\frac{1}{2p}\right)A_{N,p,\mu}+e^{-\frac{2d_0}{\varepsilon}-\frac{2\delta}{\varepsilon}}, \quad \eta_2=    \left(\frac{1}{2}-\frac{1}{2p}\right)A_{N,p,\mu}+e^{-\frac{2\delta_0}{\varepsilon}+\frac{2\delta}{\varepsilon}}    ,$$
and
$$\mathcal{K} ^{\eta}=\left\{ P\in \frac{D}{\varepsilon} : \mathcal{K}(P)\leq \eta\right\}.$$
We say that a curve $P(t)$ is a negative gradient flow line of $\mathcal{K}$ in $\frac{D}{\varepsilon}$ if
\begin{equation*}
	\left\{\begin{aligned}
				& \frac{d    P(t)}{dt}=-\nabla \mathcal{K} (P(t)) ,  \quad t>0,\\
			&  P(0)\in \frac{D}{\varepsilon} .
			\end{aligned}
			\right.
\end{equation*}
We have the following result.
\begin{Prop}\label{flow}
	Given $\delta_0 >0  $ such that $d=\operatorname{dist}(Q,\partial\Omega)\geq\delta_0$, and fixing $\delta$ sufficiently small, 
	there exists a constant $$\varepsilon_1=\varepsilon_1(\delta,\delta_0,p,\mu,\Omega)>0$$
	such that for all $0<\varepsilon<\varepsilon_1$, writing $\varepsilon P=Q_0+\sum_{i=1}^Nz_ie_i$, the following hold:
	\\ $(a)$ if $P\in\frac{D}{\varepsilon}$ and $z_j=\zeta_j$ (resp. $z_j=-\zeta_j$) for some $j\in\{k+1,\cdots,N\}$, then $\frac{\partial\mathcal{K}}{\partial P_j}(P)>0$ (resp. $<0$);
	\\ $(b)$ $\mathcal{K}(P)<\eta_1$ for all $P\in\frac{D}{\varepsilon}$ with $\varepsilon P^1\in\partial D_1$.
	\\ In particular, the flow $P(t)$ does not leave $\frac{D}{\varepsilon}$ before it reaches $\mathcal{K} ^{\eta_1}$.  
\end{Prop}
\begin{proof}
	We retain the notation $Q=\varepsilon P$.
	 If $Q^2 \in \partial D_2$, then there must exist $j \in \left\{  k+1,  k+2, \cdots,N   \right\}$,  such that $z_j=  \pm \zeta_j$. 
	 We may assume  $z_j=   \zeta_j$.
	 By $(d)$, as in the proof of \cite[Theorem 0.2]{LN1}, $\psi_{0,Q}(z)$ is $C^1$ in $(Q,z)$ for $Q$ near the compact set $D_1\times\partial D_2$ and $|z-Q|$ small, and $\partial_z\psi_{0,Q}(z)|_{z=Q}=\nabla\operatorname{dist}(Q,\partial\Omega)$. Therefore,
	 \begin{equation*}
		\frac{\partial \psi_{0,Q} }{\partial z_j}(z)|_{z=Q}=	\frac{\partial }{\partial z_j}\operatorname{dist}(z,\partial\Omega) |_{z=Q}\leq-c_0<0,
	 \end{equation*} 
where $c_0>0$ is the constant in $(d)$. It follows from Proposition \ref{prop2} that for $\varepsilon$ small, uniformly for such $Q$, we have 
\begin{equation} \label{es30}
	\frac{\partial \psi_P }{\partial z_j}(z)|_{z=Q} <-\frac{4}{5}c_0. 
\end{equation}
Moreover, since $\partial_z\psi_P\to\partial_z\psi_{0,Q}$ uniformly for such $(Q,z)$ by Proposition \ref{prop2}, and $\partial_z\psi_{0,Q}$ is uniformly continuous there, there exists  $\tau \in (0,1)$, independent of $\varepsilon$ and $Q$,  such that
\begin{equation} \label{es31}
	\left|  \frac{\partial \psi_P }{\partial z_j}(\varepsilon x)-   \frac{\partial \psi_P }{\partial z_j}(\varepsilon P)             \right| <\frac{1}{5}c_0, \quad \forall \left|  x-P    \right| \leq    \frac{\tau d}{\varepsilon}. 
\end{equation} 
On the other hand, using the gradient bound of $\psi_P$ in Proposition \ref{prop1} with $0<\delta< \min \left\{\tau(p-2)\delta_0/4, \delta ^*\right\}$, we have
\begin{equation} \label{es32}
	\begin{split}
			&\int_{\Omega_{\varepsilon}}\int_{\Omega_{\varepsilon} \backslash B_{\frac{    \tau d}{\varepsilon}}(P)}  \frac{  \varphi_{P}(x)  \left[\frac{\partial \psi_P}{\partial z_j}(\varepsilon x) -\frac{\partial \psi_P}{\partial z_j}(Q)\right] 	 w^{p-1}_P(x) w_{P}^{p}(y)}{\left|x-y\right|^{\mu}}dxdy
			\\ = & O\left(   \int_{\Omega_{\varepsilon}}\int_{\Omega_{\varepsilon} \backslash B_{\frac{    \tau d}{\varepsilon}}(P)}  \frac{  \varphi_{P}(x)   	 w^{\frac{p}{2}}_P(x)  w^{\frac{p}{2}-1}_P(x) w_{P}^{p}(y)}{\left|x-y\right|^{\mu}}dxdy     \right)
			\\ = & O\left(e^{-\frac{2d}{\varepsilon}+\frac{\delta}{\varepsilon}} e^{-\frac{\tau d}{\varepsilon}(\frac{p}{2}-1)}               \right)
			\\ = & o\left(e^{-\frac{2d}{\varepsilon}-\frac{\delta}{\varepsilon}     }      \right).
	\end{split}
\end{equation}
where we used $w_P^{\frac p2-1}(x)\leq Ce^{-(\frac p2-1)\frac{\tau d}{\varepsilon}}$ for $|x-P|\geq\frac{\tau d}{\varepsilon}$ (Lemma \ref{Decay}), and estimated the remaining integral by the HLS inequality and Lemma \ref{es5}. Splitting the second integral in Proposition \ref{eskappa} into the parts over $B_{\frac{\tau d}{\varepsilon}}(P)$ and its complement, we obtain from \eqref{es30}--\eqref{es32} that
\begin{equation}
		\begin{split}
			\frac{\partial \mathcal{K} }{\partial P_j}(P) \geq  \frac{3}{5}c_0\int_{\Omega_{\varepsilon}}\int_{\Omega_{\varepsilon}}  \frac{  \varphi_{P}(x)   	 w^{p-1}_P(x) w_{P}^{p}(y)}{\left|x-y\right|^{\mu}}dxdy  +o\left(e^{-\frac{2d}{\varepsilon}-\frac{\delta}{\varepsilon}     }      \right).
		\end{split}
	\end{equation}
Combining this estimate with Lemma \ref{es3}, we obtain 
$\frac{\partial \mathcal{K} }{\partial P_j}(P) >0$ for $\varepsilon$ sufficiently small. 

Similarly, if $z_j=-\zeta_j$, we obtain 
$\frac{\partial \mathcal{K} }{\partial P_j}(P) <0$  for $\varepsilon$ sufficiently small. This proves $(a)$. Hence the flow does not leave $\frac{D}{\varepsilon}$ through $\frac{D_1\times\partial D_2}{\varepsilon}$. 

Suppose now that $Q^1\in\partial D_1$. Recalling that $\operatorname{dist}(Q,\partial\Omega)\geq d_0+\delta_1$ and using \eqref{th3b} and \eqref{delta1}, we obtain
\begin{equation*}
	\frac{8}{3}e^{\frac{-2d}{\varepsilon}-\frac{2\delta}{\varepsilon}}  <	\int_{\Omega_{\varepsilon}}\int_{\Omega_{\varepsilon}}\frac{  w_{P}^{p}(x) w_{P}^{p-1}(y) \varphi_P(y)    }{\left|x-y\right|^{\mu}}dxdy    <\frac{8}{5}e^{\frac{-2d}{\varepsilon}+\frac{2\delta}{\varepsilon}}, 
\end{equation*}
with $0<\delta< \min \left\{\frac{\delta_1}{2}, \delta ^*\right\}$. Thus, by Proposition \ref{prop3}, for all $P$ with $Q^1 \in \partial D_1$, we have
\begin{equation}\label{es40}
	\begin{split}
		 \mathcal{K}(P)\leq& \left(\frac{1}{2}-\frac{1}{2p}\right)A_{N,p,\mu} +\frac{5}{8}\int_{\Omega_{\varepsilon}}\int_{\Omega_{\varepsilon}}\frac{  w_{P}^{p}(x) w_{P}^{p-1}(y) \varphi_P(y)    }{\left|x-y\right|^{\mu}}dxdy
		 \\ <&\left(\frac{1}{2}-\frac{1}{2p}\right)A_{N,p,\mu}+e^{\frac{-2d}{\varepsilon}+\frac{2\delta}{\varepsilon}} < \eta _1  ,
	\end{split}
\end{equation}
where the last inequality uses $d\geq d_0+\delta_1$ and $\delta<\frac{\delta_1}{2}$. This proves $(b)$.

\end{proof}

\begin{proof}[Proof of Theorem \ref{main2}] 
	We prove that $\mathcal{K}$ has a critical point in $\frac{D}{\varepsilon}$.

	Define
	\begin{equation*}
	\Gamma=\left\{h \in C\big(\tfrac{D}{\varepsilon},\tfrac{D}{\varepsilon}\big) : h(P^1,P^2)=\left(h_1(P^1,P^2),h_2(P^1,P^2)\right),\ h(P^1,P^2)=(P^1,P^2)\mathrm{~if~} P^1 \in \frac{\partial D_1}{\varepsilon} \right\}.
	\end{equation*}
Let 
\begin{equation*}
	c=\inf_{h\in\Gamma}\max_{(P^1,P^2)\in \frac{D}{\varepsilon}} \mathcal{K} \left(h(P^1,P^2)\right).
\end{equation*}
We claim that $c$ is a critical value of $\mathcal{K} $. To prove this, we need to prove
\\ (i) $\eta _1 <c<\eta _2$;
\\ (ii) $\sup_{P^1 \in \frac{\partial D_1}{\varepsilon} }  \mathcal{K} \left(h(P^1,P^2)\right) <   \eta _1, \forall h \in \Gamma$,
\\ and then conclude by a deformation argument.

To  prove (ii), let $h \in \Gamma$.  Then for any $\bar{P^1} \in \frac{\partial D_1}{\varepsilon}$, we have $h(\bar{P^1},P^2)=(\bar{P^1},P^2)$. Thus, by  \eqref{es40},
\begin{equation*}
	 \mathcal{K} \left(h(\bar{P^1},P^2)\right) =\mathcal{K} \left(\bar{P^1},P^2\right)< \eta _1  . 
\end{equation*}

Now we prove (i).  Taking $h=\mathrm{id}\in\Gamma$ and using \eqref{th1}, \eqref{th3} and $d\geq\delta_0$ on $D$, we get
\begin{equation*}
	c\leq\max_{P\in\frac{D}{\varepsilon}}\mathcal{K}(P)\leq\left(\frac{1}{2}-\frac{1}{2p}\right)A_{N,p,\mu}+\frac{5C_2}{8}e^{-\frac{2\delta_0}{\varepsilon}+\frac{\delta}{\varepsilon}}<\eta_2
\end{equation*}
for $\varepsilon$ small.

For any $h=(h_1,h_2)\in\Gamma$, we have $h_1(P^1,P^2)=P^1$ whenever $P^1\in\frac{\partial D_1}{\varepsilon}$. Define
\begin{equation*}
	\tilde{h}_1(P^1):=h_1(P^1,P^2_0), 
\end{equation*}
and
\begin{equation*}
	i_1(P^1):=P^1. 
\end{equation*}
Then $\tilde{h}_1(P^1)=P^1=i_1(P^1)$, if $P^1 \in \frac{\partial D_1}{\varepsilon}$. 
Thus 
\begin{equation*}
	\deg \left(\tilde{h}_1,\frac{ D_1}{\varepsilon},P^1_0 \right)=\deg \left(i_1,\frac{ D_1}{\varepsilon},P^1_0 \right)=1. 
\end{equation*}
So, there is a $\bar{P^1} \in \frac{ D_1}{\varepsilon}$,  such that
\begin{equation*}
	\tilde{h}_1(\bar{P^1})=P^1_0. 
\end{equation*}
Let $\bar{P^2}= h_2(\bar{P^1},P^2_0)$. By condition $(b)$ in Definition \ref{saddle}, we have
$$\operatorname{dist} \left( \left(\varepsilon P^1_0,   \varepsilon  \bar{P^2}  \right) ,   \partial\Omega   \right) \leq  \operatorname{dist} \left( Q_0,   \partial\Omega   \right) =d_0.$$

Hence, by \eqref{th1} and \eqref{th3},
\begin{equation*}
	\begin{split}
		\max_{(P^1,P^2)\in \frac{D}{\varepsilon}} \mathcal{K} \left(h(P^1,P^2)\right) &\geq \mathcal{K} \left(h(\bar{P^1},P^2_0)\right) =\mathcal{K} \left(P^1_0,     \bar{P^2}  \right)
		\\ &\geq\left(\frac{1}{2}-\frac{1}{2p}\right)A_{N,p,\mu}   +  \frac{3C_1}{8}e^{\frac{-2d_0}{\varepsilon}-\frac{\delta}{\varepsilon}} =: \eta_1^{\prime}.
	\end{split}
\end{equation*}
Since $\eta_1'$ is independent of $h$ and $\eta_1'>\eta_1$ for $\varepsilon$ small, we obtain $c\geq\eta_1'>\eta_1$. This proves (i).

It remains to show that $c$ is a critical value of $\mathcal{K}$. Suppose the contrary. By compactness, there exist $\sigma_0>0$ and $0<\sigma<c-\eta_1$ such that $|\nabla\mathcal{K}(P)|\geq\sigma_0$ for every $P\in\frac{D}{\varepsilon}$ with $c-\sigma\leq\mathcal{K}(P)\leq c+\sigma$. Let $\Phi(t,P)$ be the solution of
\begin{equation*}
	\frac{d}{dt}\Phi=-\chi(\mathcal{K}(\Phi))W(\Phi),\qquad\Phi(0,P)=P,
\end{equation*}
where $W$ is a locally Lipschitz continuous vector field sufficiently close to $\nabla\mathcal{K}$ near $\frac{D}{\varepsilon}$, and $\chi\in C^\infty(\mathbb{R})$, $0\leq\chi\leq1$, equals $1$ on $[c-\frac{\sigma}{2},c+\frac{\sigma}{2}]$ and $0$ outside $(c-\sigma,c+\sigma)$. As in the proof of \cite[Lemma 2.3]{Willem}, there is $T>0$ such that $\Phi(T,\mathcal{K}^{c+\frac{\sigma}{2}})\subset\mathcal{K}^{c-\frac{\sigma}{2}}$. In addition, by Proposition \ref{flow} $(a)$, the vector field points into $\frac{D}{\varepsilon}$ on the faces $\{z_j=\pm\zeta_j\}$; by (ii), it vanishes on the faces $\{\varepsilon P^1\in\partial D_1\}$, where $\mathcal{K}<\eta_1<c-\sigma$. Hence $\Phi(T,\frac{D}{\varepsilon})\subset\frac{D}{\varepsilon}$ (see \cite{Brezis}), and $\Phi(T,P)=P$ whenever $P^1\in\frac{\partial D_1}{\varepsilon}$. Consequently, if $h\in\Gamma$ satisfies $\max_{\frac{D}{\varepsilon}}\mathcal{K}\circ h\leq c+\frac{\sigma}{2}$, then $\tilde h:=\Phi(T,h(\cdot))\in\Gamma$ and $\max_{\frac{D}{\varepsilon}}\mathcal{K}\circ\tilde h\leq c-\frac{\sigma}{2}$, contradicting the definition of $c$.

Therefore $\mathcal{K}$ has a critical point $P_\varepsilon$ at level $c$, which is an interior point of $\frac{D}{\varepsilon}$ by Proposition \ref{flow}. By Propositions \ref{KtoI} and \ref{positivity}, $u_\varepsilon=\mathcal{P}_\varepsilon w_{P_\varepsilon}+\nu_\varepsilon$ is a positive solution of \eqref{1.2}, and $v_\varepsilon(z)=u_\varepsilon(z/\varepsilon)$ solves \eqref{origin}, with $\varepsilon P_\varepsilon\in D$.

\end{proof}

\begin{appendix}
\section{Basic estimates}\label{section a}
In this appendix, we collect some estimates used in the previous sections. 
\begin{lem}
	\label{es4}
	For any $a>0$ and $b \in \mathbb{R}$, we have 
	\begin{equation}\label{es1}
		\left|(a+b)_+^q-a^q\right|\leq\
		\left\{\begin{aligned}
			&C(q)\min\{|b|^q,a^{q-1}|b|\} &\mbox{if}~0<q<1, \\
			&C(q)(a^{q-1}|b|+|b|^q)   &\mbox{if}~q\geq1 ,
			\end{aligned}
			\right.
	\end{equation}
	and 
		\begin{equation}
		\left|(a+b)_+^{q}-a^q-q a^{q-1}b\right|\leq\
		\left\{\begin{aligned}
			&C(q)\min\{|b|^q,a^{q-2}|b|^2\} &\mbox{if}~1<q<2, \\
			&C(q)\max\{|b|^q,a^{q-2}|b|^2\} &\mbox{if}~q\geq    2 .
			\end{aligned}
			\right.
	\end{equation}
\end{lem}

\begin{proof}
If $a+b\geq0$, these are the standard inequalities for $|a+b|^q$ and $|a+b|^{q-1}(a+b)$. If $a+b<0$, then $(a+b)_+=0$ and $0<a<|b|$, so the two left-hand sides are $a^q\leq\min\{|b|^q,a^{q-1}|b|\}$ and $|a^q+qa^{q-1}b|\leq(1+q)a^{q-1}|b|\leq(1+q)\min\{|b|^q,a^{q-2}|b|^2\}$, where we used $q>1$ in the last step.
\end{proof}

	\begin{lem} (Lemma 3.2, \cite{LN1})
		\label{es5}
		Given $\delta_0 >0  $, $q_1 \geq 0$, $q_2 \geq 0$ and $\delta >0$, there exists $$\varepsilon_1=\varepsilon_1(\delta,\delta_0,q_1,q_2,p,\mu,\Omega)>0$$
	such that for all $0<\varepsilon<\varepsilon_1$ and all $d\geq\delta_0$,
		\begin{equation}
			\label{es2}
			\int_{\Omega_\varepsilon}w_P^{q_1} \varphi_P^{q_2}\leq\
			\left\{\begin{aligned}
				&Ce^{-\frac{2 q_2 d}{\varepsilon}+\frac{\delta}{\varepsilon}
					} &\mbox{if}~q_1\geq q_2>0, \\
			&Ce^{-\frac{(q_1+q_2)d}{\varepsilon}+\frac{\delta}{\varepsilon}
				}   &\mbox{if}~q_2\geq q_1\geq0 .
			\end{aligned}
			\right.
		\end{equation}
		where $C>0$ depends only on $\delta,\delta_0,q_1,q_2,p,\mu$ and $\Omega$. 
	\end{lem}
\begin{Prop}\cite{LN1}     \label{esphi}
	 Let $d\geq\delta_0>0$. Then 
	   \begin{equation}
		\left|\frac{\partial   \varphi_P}{\partial P_i}\right| \leq C(\delta_0)\left| \varphi_P \right|
	   \end{equation}
	   for all  $i=1,\cdots,N . $
\end{Prop}
\begin{lem} \label{ot}
	Given $\delta >0$, there exists
	$$\varepsilon_1=\varepsilon_1(\delta,p,\mu,\Omega)>0$$
	such that for all $0<\varepsilon<\varepsilon_1$, we have
	\begin{equation}
		\langle  \frac{\partial \mathcal{P}_\varepsilon w_P}{\partial P_i},\frac{\partial \mathcal{P}_\varepsilon w_P}{\partial P_j} \rangle=\delta_{ij}C_*+O(e^{-\frac{2d}{\varepsilon}+\frac{\delta}{\varepsilon}})
	\end{equation}
	where $\delta_{ij}=0$ if $i \neq j$, and $\delta_{ii}=1$, $C_*>0$ is a constant.
\end{lem}

\begin{proof}
	Taking the derivative of equation \eqref{eqpw} with respect to $P_i$, we find that $\frac{\partial \mathcal{P}_\varepsilon w_P}{\partial P_i}$ satisfies
	\begin{equation}
		\label{eqpwpartial}\begin{cases}-\Delta\frac{\partial \mathcal{P}_\varepsilon w_P}{\partial P_i}+\frac{\partial \mathcal{P}_\varepsilon w_P}{\partial P_i}=p\left(\int_{\mathbb{R}^N}\frac{ w^{p-1}_P(y)\frac{\partial w_P}{\partial P_i}(y)}{|x-y|^\mu}dy\right)w^{p-1}_P
			+(p-1)\left(\int_{\mathbb{R}^N}\frac{w^p_P(y)}{|x-y|^\mu}dy\right)w^{p-2}_P\frac{\partial w_P}{\partial P_i}\quad &\mathrm{in~}
\Omega_\varepsilon,\\\ \frac{\partial \mathcal{P}_\varepsilon w_P}{\partial P_i}=0&   \mathrm{on~} {\partial\Omega_\varepsilon}. \end{cases}
	\end{equation}
Then we have 
\begin{equation}
	\begin{split}
		\langle  \frac{\partial \mathcal{P}_\varepsilon w_P}{\partial P_i},\frac{\partial \mathcal{P}_\varepsilon w_P}{\partial P_j} \rangle  
		=& p\int_{\mathbb{R}^N} \int_{\Omega_\varepsilon} \frac{ w^{p-1}_P(y)\frac{\partial w_P}{\partial P_i}(y)w^{p-1}_P(x)\frac{\partial \mathcal{P}_\varepsilon w_P}{\partial P_j} (x)}{|x-y|^\mu}dxdy  \\ &+ 
		(p-1)\int_{\mathbb{R}^N} \int_{\Omega_\varepsilon} \frac{ w^{p}_P(y)w^{p-2}_P(x) \frac{\partial w_P}{\partial P_i}(x)\frac{\partial \mathcal{P}_\varepsilon w_P}{\partial P_j} (x)}{|x-y|^\mu}dxdy
		\\ =& p\int_{\mathbb{R}^N} \int_{\Omega_\varepsilon} \frac{ w^{p-1}_P(y)\frac{\partial w_P}{\partial P_i}(y)w^{p-1}_P(x)\left(\frac{\partial  w_P}{\partial P_j} (x)-\frac{\partial   \varphi_P}{\partial P_j} (x)\right) }{|x-y|^\mu}dxdy   \\&+ 
		(p-1)\int_{\mathbb{R}^N} \int_{\Omega_\varepsilon} \frac{ w^{p}_P(y)w^{p-2}_P(x) \frac{\partial w_P}{\partial P_i}(x)\left(\frac{\partial  w_P}{\partial P_j} (x)-\frac{\partial   \varphi_P}{\partial P_j} (x)\right)}{|x-y|^\mu}dxdy
		\\ =& E_1+E_2+E_3+E_4+E_5+E_6 ,
	\end{split}
\end{equation}
where 
\begin{equation*}
	E_1 =   p\int_{\mathbb{R}^N} \int_{\mathbb{R}^N} \frac{ w^{p-1}_P(y)\frac{\partial w_P}{\partial P_i}(y)w^{p-1}_P(x) \frac{\partial  w_P}{\partial P_j} (x) }{|x-y|^\mu}dxdy ,
\end{equation*}
\begin{equation*}
	E_2 =   (p-1)\int_{\mathbb{R}^N} \int_{\mathbb{R}^N} \frac{ w^{p}_P(y)\frac{\partial w_P}{\partial P_i}(x)w^{p-2}_P(x) \frac{\partial  w_P}{\partial P_j} (x) }{|x-y|^\mu}dxdy ,
\end{equation*}
\begin{equation*}
	E_3 =   O\left(\int_{\mathbb{R}^N} \int_{\mathbb{R}^N \backslash \Omega_\varepsilon} \frac{ w^{p-1}_P(y)\frac{\partial w_P}{\partial P_i}(y)w^{p-1}_P(x) \frac{\partial  w_P}{\partial P_j} (x) }{|x-y|^\mu}dxdy \right),
\end{equation*}
\begin{equation*}
	E_4 =   O\left(\int_{\mathbb{R}^N} \int_{\mathbb{R}^N \backslash \Omega_\varepsilon} \frac{ w^{p}_P(y)\frac{\partial w_P}{\partial P_i}(x)w^{p-2}_P(x) \frac{\partial  w_P}{\partial P_j} (x) }{|x-y|^\mu}dxdy  \right),
\end{equation*}
\begin{equation*}
	E_5 =   O\left(\int_{\mathbb{R}^N} \int_{ \Omega_\varepsilon} \frac{ w^{p-1}_P(y)\frac{\partial w_P}{\partial P_i}(y)w^{p-1}_P(x)\frac{\partial   \varphi_P}{\partial P_j} (x) }{|x-y|^\mu}dxdy   \right),
\end{equation*}
\begin{equation*}
	E_6 =   O\left(\int_{\mathbb{R}^N} \int_{ \Omega_\varepsilon} \frac{ w^{p}_P(y)w^{p-2}_P(x) \frac{\partial w_P}{\partial P_i}(x)\frac{\partial   \varphi_P}{\partial P_j} (x)}{|x-y|^\mu}dxdy  \right).
\end{equation*}
By the symmetry of $w_P$, we can  easily verify that $	E_1 =\delta_{ij}C_1$ and  $	E_2 =\delta_{ij}C_2$, where $C_1, C_2>0$ are two constants.  By Lemma \ref{Decay} and the HLS inequality, we have
\begin{equation}\label{tailgrad}
	\begin{split}
		E_3&=O \left(  \left\|  w^{p-1}_P\frac{\partial w_P}{\partial P_i} \right\|_{L^{\frac{2N}{2N-\mu}}(\mathbb{R}^N )}
	\left\|  w^{p-1}_P\frac{\partial w_P}{\partial P_j} \right\|_{L^{\frac{2N}{2N-\mu}}(\mathbb{R}^N \backslash \Omega_\varepsilon)}    \right) \\
  &= O \left(\int_{\mathbb{R}^N \backslash \Omega_\varepsilon}\left(\frac{e^{-|x-P|}}{|x-P|^{(N-1)/2}}\right)   ^{\frac{2Np}{2N-\mu}}   dx \right)  ^{\frac{2N-\mu}{2N}}   \\
		&= O
		\left(\int_{\frac{d}{\varepsilon}}^{+\infty }\left(\frac{e^{-r}}{r^{(N-1)/2}}\right)   ^{\frac{2Np}{2N-\mu}} r^{N-1}  dr \right) ^{\frac{2N-\mu}{2N}}
		\\ & =O\left(e^{-\frac{pd}{\varepsilon}}\right) ,
	\end{split}
\end{equation}
\begin{equation*}
	\begin{split}
	E_4 =  O \left(  \left\|  w^{p} \right\|_{L^{\frac{2N}{2N-\mu}}(\mathbb{R}^N )}    
	\left\|  \frac{\partial w_P}{\partial P_i}w^{p-2}_P \frac{\partial  w_P}{\partial P_j} \right\|_{L^{\frac{2N}{2N-\mu}}(\mathbb{R}^N \backslash \Omega_\varepsilon)}    \right) =O\left(e^{-\frac{pd}{\varepsilon}}\right) .
	\end{split}
\end{equation*}
Moreover, using the HLS inequality,   Proposition  \ref{esphi} and  Lemma \ref{es5},  we can deduce
\begin{equation*}
	\begin{split}
	E_5 &= O \left(  \left\|   w^{p-1}_P\frac{\partial w_P}{\partial P_i} \right\|_{L^{\frac{2N}{2N-\mu}}(\mathbb{R}^N )}    
	\left\| w^{p-1}_P\frac{\partial   \varphi_P}{\partial P_j}  \right\|_{L^{\frac{2N}{2N-\mu}}(\Omega_\varepsilon)}    \right)
	\\ &=O\left( \left\| w^{p-1}_P
	 \varphi_P \right\|_{L^{\frac{2N}{2N-\mu}}(\Omega_\varepsilon)} \right)
	 =O\left(e^{-\frac{2d}{\varepsilon}+\frac{\delta (2N-\mu)}{2N\varepsilon }}\right)
	 =O\left(e^{-\frac{2d}{\varepsilon}+\frac{\delta }{\varepsilon }}\right),
	\end{split}
\end{equation*}
\begin{equation*}
	\begin{split}
	E_6 &= O \left(  \left\|   w^{p}_P\right\|_{L^{\frac{2N}{2N-\mu}}(\mathbb{R}^N )}    
	\left\| w^{p-2}_P \frac{\partial w_P}{\partial P_i}   \frac{\partial   \varphi_P}{\partial P_j}  \right\|_{L^{\frac{2N}{2N-\mu}}(\Omega_\varepsilon)}    \right)
	\\ &=O\left( \left\| w^{p-2}_P \frac{\partial w_P}{\partial P_i}   \frac{\partial   \varphi_P}{\partial P_j}  \right\|_{L^{\frac{2N}{2N-\mu}}(\Omega_\varepsilon)}  \right)
	 =O\left(e^{-\frac{2d}{\varepsilon}+\frac{\delta }{\varepsilon }}\right).
	\end{split}
\end{equation*}
Hence, the result follows. 
\end{proof}

\begin{Prop}\cite{L1}\cite{LN1}   \label{prop1}
	 Let $d\ge\delta_0>0$. Then the following statements hold.\\ 
	   $(i)$ There is a constant $C$ depending only on $p,\Omega,\delta_0$ such that 
	   $$|\psi_P(z)|+|\partial_z\psi_P(z)|+|\partial_Q\psi_P(z)|\leq C\quad\mathrm{in~}\overline{\Omega},$$
		$(ii)$ $\psi_P\to\psi_{0,Q}$ in $C^0(\overline{\Omega})$ uniformly with respect to $Q$ in the specified region where $d\geq\delta_{0}$, where
		$$\psi_{0,Q}(z):=\inf_{\xi\in\partial\Omega}\left(|\xi-Q|+L(\xi,z)\right)$$ and $L(x,y)$ is the length of the shortest path in $\overline{\Omega}$
		connecting $x$ to $y$.  
\end{Prop}

\begin{Prop} \cite{LN1} \label{prop2}
Let $\delta>0$ and $B_{2\delta}(\tilde{Q}) \cup  B_{2\delta}(\tilde{x}) \subset \Omega   $; assume that $\psi_{0,Q}$ is a $C^1$ function of $(Q,x)\in B_{2\delta}(\tilde{Q})\times  B_{2\delta}(\tilde{x})$; then, as $\varepsilon \to 0$, 
\begin{equation*}
	\frac{\partial \psi_P}{\partial z}(z) \to  \frac{\partial \psi_{0,Q}}{\partial z}(z) \quad \text{in~} C^0(B_{\delta}(\tilde{Q})\times  B_{\delta}(\tilde{x})),
\end{equation*}
and 
\begin{equation*}
	\frac{\partial \psi_P}{\partial Q}(z) \to  \frac{\partial \psi_{0,Q}}{\partial Q}(z) \quad \text{in~}  C^0(B_{\delta}(\tilde{Q})\times  B_{\delta}(\tilde{x})).
\end{equation*}
\end{Prop}
\begin{lem}
	\label{es3}
	Given $\delta_0 >0  $  and $\delta >0$, there exists $$\varepsilon_1=\varepsilon_1(\delta,\delta_0,p,\mu,\Omega)>0$$
	such that for all $0<\varepsilon<\varepsilon_1$ and all $d\geq\delta_0$,
	\begin{equation}
		\int_{\Omega_{\varepsilon}}\int_{\Omega_{\varepsilon}}\frac{  w_{P}^{p}(x) w_{P}^{p-1}(y) \varphi_P(y)    }{\left|x-y\right|^{\mu}}dxdy
		\geq Ce^{-2d/\varepsilon-\delta/\varepsilon}
	 \end{equation}
	 where $C>0$ depends only on $\delta,\delta_0,p,\mu$ and $\Omega$.
\end{lem}
\begin{proof}
	For any $0<\lambda<1$, we have 
	\begin{equation}
		\begin{split}
			\int_{\Omega_{\varepsilon}}\int_{\Omega_{\varepsilon}}\frac{  w_{P}^{p}(x) w_{P}^{p-1}(y) \varphi_P(y)    }{\left|x-y\right|^{\mu}}dxdy
	 	& \geq \int_{\left|y-P\right|<\frac{\lambda d}{\varepsilon}}\int_{\left|x-P\right|<\frac{\lambda d}{\varepsilon}}\frac{  w_{P}^{p}(x) w_{P}^{p-1}(y) \varphi_P(y)    }{\left|\frac{2\lambda d}{\varepsilon}\right|^{\mu}}dxdy
		\\ &= e^{\frac{-\psi_P(Q)}{\varepsilon}} \int_{\left|y-P\right|<\frac{\lambda d}{\varepsilon}}\int_{\left|x-P\right|<\frac{\lambda d}{\varepsilon}}\frac{  w_{P}^{p}(x) w_{P}^{p-1}(y) e^{\frac{\psi_P(\varepsilon P)-\psi_P(\varepsilon y)}{\varepsilon}}  }{\left|\frac{2\lambda d}{\varepsilon}\right|^{\mu}}dxdy .
		\end{split}
	\end{equation}
From  Proposition \ref{prop1} and the uniform modulus of continuity of $\psi _P$  with respect to $\varepsilon$, $\psi _P\longrightarrow\psi_{0,Q}$ on $\overline\Omega$ and $\psi_{0,Q}(Q)=2d$, we can choose 
$0<\lambda =\lambda(\delta,\Omega)<1$ such that $\left|\psi _P(Q)-\psi _P(\xi)\right|\leq\delta/4$ for  all $\xi \in B_{\lambda d}(Q)$, and choose $\varepsilon_1<\lambda\delta_0$
 such that $|\psi_P(Q)-\psi_{0,Q}(Q)|\leq\delta/4$  and $e^{\frac{\delta}{2\varepsilon}} \geq \left|\frac{2\lambda d}{\varepsilon}\right|^{\mu}$ for all  $\varepsilon\leq\varepsilon_1$. Then we have 
\begin{equation}
		\begin{split}
			\int_{\Omega_{\varepsilon}}\int_{\Omega_{\varepsilon}}\frac{  w_{P}^{p}(x) w_{P}^{p-1}(y) \varphi_P(y)    }{\left|x-y\right|^{\mu}}dxdy
	 	& \geq e^{\frac{-\psi_P(Q)}{\varepsilon}} \int_{\left|y-P\right|<\frac{\lambda d}{\varepsilon}}\int_{\left|x-P\right|<\frac{\lambda d}{\varepsilon}}\frac{  w_{P}^{p}(x) w_{P}^{p-1}(y) e^{ -\frac{\delta}{4\varepsilon}  }}{\left|\frac{2\lambda d}{\varepsilon}\right|^{\mu}}dxdy
		\\ & \geq e^{ -\frac{2d+\frac{\delta}{2}}{\varepsilon}   } \int_{\left|y-P\right|<1}\int_{\left|x-P\right|<1}\frac{  w_{P}^{p}(x) w_{P}^{p-1}(y)  }{\left|\frac{2\lambda d}{\varepsilon}\right|^{\mu}}dxdy
		\\ &\geq C e^{ -\frac{2d+\delta}{\varepsilon}   } . 
	\end{split}
	\end{equation}

\end{proof}

Recall the energy functional $I$ defined in \eqref{energy}.
The following lemma gives an expansion of $I(\mathcal P_\varepsilon w_P)$.  
\begin{lem}\label{enes1}
Given $\delta_0 >0  $  and $\delta >0$, there exists $$\varepsilon_1=\varepsilon_1(\delta,\delta_0,p,\mu,\Omega)>0$$
	such that for all $0<\varepsilon<\varepsilon_1$ and all $d\geq\delta_0$, we have  
	\begin{equation}
	I(\mathcal{P}_{\varepsilon}w_{P})=\left(\frac{1}{2}-\frac{1}{2p}\right)A_{N,p,\mu}+\frac{1}{2}\int_{\Omega_{\varepsilon}}\int_{\Omega_{\varepsilon}}\frac{  w_{P}^{p}(x) w_{P}^{p-1}(y) \varphi_P(y)    }{\left|x-y\right|^{\mu}}dxdy
	+O\left(e^{-\frac{4d}{\varepsilon}+\frac{2\delta}{\varepsilon}}+e^{-\frac{pd}{\varepsilon}+\frac{\delta}{\varepsilon}}\right)
\end{equation}
where $A_{N,p,\mu}= \int_{\mathbb{R}^N} \int_{\mathbb{R}^N}\frac{  w^{p}_0(x) w_0^{p}(y)     }{\left|x-y\right|^{\mu}}dxdy$. 
\end{lem}
\begin{proof}
	By \eqref{eqpw} and \eqref{eq1}, we have 
\begin{equation}\label{esen2}
		\begin{split}
			&\frac{1}{2}\int_{\Omega_{\varepsilon}}\left(\left|\nabla \mathcal{P}_{\varepsilon}w_{P}\right|^{2}+\mathcal{P}_{\varepsilon}w_{P}^{2}\right)dx
			=\frac{1}{2}\int_{\mathbb{R}^N}\int_{\Omega_{\varepsilon}}\frac{  w_{P}^{p}(y) w_{P}^{p-1}(x) \mathcal{P}_{\varepsilon}w_{P}(x)    }{\left|x-y\right|^{\mu}}dxdy  
			\\ =&\frac{1}{2}\int_{\mathbb{R}^N}\int_{\Omega_{\varepsilon}}\frac{  w_{P}^{p}(y) w_{P}^{p}(x)    }{\left|x-y\right|^{\mu}}dxdy  -
			\frac{1}{2}\int_{\mathbb{R}^N}\int_{\Omega_{\varepsilon}}\frac{  w_{P}^{p}(y) w_{P}^{p-1}(x) \varphi_P(x)    }{\left|x-y\right|^{\mu}}dxdy  
			\\  =&\frac{1}{2}A_{N,p,\mu} -\frac{1}{2}\int_{\Omega_{\varepsilon}}\int_{\Omega_{\varepsilon}}\frac{  w_{P}^{p}(y) w_{P}^{p-1}(x) \varphi_P(x)    }{\left|x-y\right|^{\mu}}dxdy  
			\\ &+O\left( \int_{\mathbb{R}^N}\int_{\mathbb{R}^N  \backslash\Omega_{\varepsilon}}\frac{  w_{P}^{p}(y) w_{P}^{p}(x)     }{\left|x-y\right|^{\mu}}dxdy    
			+   \int_{\mathbb{R}^N  \backslash \Omega_{\varepsilon}}\int_{\Omega_{\varepsilon}}\frac{  w_{P}^{p}(y) w_{P}^{p-1}(x) \varphi_P(x)    }{\left|x-y\right|^{\mu}}dxdy   \right)
			\\  =&\frac{1}{2}A_{N,p,\mu} -\frac{1}{2}\int_{\Omega_{\varepsilon}}\int_{\Omega_{\varepsilon}}\frac{  w_{P}^{p}(y) w_{P}^{p-1}(x) \varphi_P(x)    }{\left|x-y\right|^{\mu}}dxdy  +O\left(
				e^{-\frac{pd}{\varepsilon}}
			\right),
		\end{split}
	\end{equation}
since 
\begin{equation*}
	\begin{split}
		\int_{\mathbb{R}^N}\int_{\mathbb{R}^N  \backslash\Omega_{\varepsilon}}\frac{  w_{P}^{p}(y) w_{P}^{p}(x)     }{\left|x-y\right|^{\mu}}dxdy    
		&\leq C \left\|w_{P}^{p}        \right\|_{L^{\frac{2N}{2N-\mu}}(\mathbb{R}^N )}\left\|w_{P}^{p}        \right\|_{L^{\frac{2N}{2N-\mu}}(\mathbb{R}^N \backslash \Omega_{\varepsilon})}
		 \leq C e^{-\frac{pd}{\varepsilon}},
	\end{split}
\end{equation*}
by the HLS inequality and \eqref{tailwp},
and 
\begin{equation*}
	\begin{split}
		 \int_{\mathbb{R}^N  \backslash \Omega_{\varepsilon}}\int_{\Omega_{\varepsilon}}\frac{  w_{P}^{p}(y) w_{P}^{p-1}(x) \varphi_P(x)    }{\left|x-y\right|^{\mu}}dxdy
		 \leq C \left\|w_{P}^{p-1}   \varphi_P     \right\|_{L^{\frac{2N}{2N-\mu}}(\Omega_{\varepsilon} )}  
		 \left\|w_{P}^{p}        \right\|_{L^{\frac{2N}{2N-\mu}}(\mathbb{R}^N \backslash \Omega_{\varepsilon})}\leq C e^{-\frac{(p+2)d}{\varepsilon}+\frac{\delta}{\varepsilon}}.
	\end{split}
\end{equation*}

On the other hand, 
\begin{equation}
	\begin{split}
		&\int_{\Omega_{\varepsilon}}\int_{\Omega_{\varepsilon}}\frac{\left|\mathcal{P}_{\varepsilon}w_{P}(x)\right|^{p}\left|\mathcal{P}_{\varepsilon}w_{P}(y)\right|^{p}}{\left|x-y\right|^{\mu}}dxdy
		=\int_{\Omega_{\varepsilon}}\int_{\Omega_{\varepsilon}}\frac{ \left(w_{P}(x)-\varphi_P(x)\right)^p   \left(w_{P}(y)-\varphi_P(y)\right)^p    }{\left|x-y\right|^{\mu}}dxdy
		\\  =&  A_{N,p,\mu} -2p\int_{\Omega_{\varepsilon}}\int_{\Omega_{\varepsilon}}\frac{  w_{P}^{p}(y) w_{P}^{p-1}(x) \varphi_P(x)    }{\left|x-y\right|^{\mu}}dxdy 
		+O\Big(\int_{\mathbb{R}^N}\int_{\mathbb{R}^N  \backslash\Omega_{\varepsilon}}\frac{  w_{P}^{p}(y) w_{P}^{p}(x)     }{\left|x-y\right|^{\mu}}dxdy   
		\\ &+\int_{\Omega_{\varepsilon}}\int_{\Omega_{\varepsilon}}\frac{ w_{P}^{p-1}(y) \varphi_P(y)w_{P}^{p-1}(x) \varphi_P(x)+\left(w_{P}^{p-2}(y) \varphi^2_P(y)+ \varphi^p_P(y)\right)\mathcal{P}_{\varepsilon}w^{p}_{P}(x)
		   }{\left|x-y\right|^{\mu}}dxdy  \Big).
		\end{split}
\end{equation}
By the HLS inequality and Lemma \ref{es5}, we obtain 
\begin{equation*}
	\begin{split}
	&\int_{\Omega_{\varepsilon}}\int_{\Omega_{\varepsilon}}\frac{ w_{P}^{p-1}(y) \varphi_P(y)w_{P}^{p-1}(x) \varphi_P(x)
		   }{\left|x-y\right|^{\mu}}dxdy \\ &=O\left( \left\|w_{P}^{p-1}     \varphi_P   \right\|_{L^{\frac{2N}{2N-\mu}}(\Omega_{\varepsilon})}  \left\|w_{P}^{p-1}     \varphi_P   \right\|_{L^{\frac{2N}{2N-\mu}}(\Omega_{\varepsilon})}   \right) \\ &  = O\left(e^{-\frac{4d}{\varepsilon}+\frac{2\delta}{\varepsilon}}\right),
		   \end{split}
\end{equation*}
and 
\begin{equation*}
	\begin{split}
		& \int_{\Omega_{\varepsilon}}\int_{\Omega_{\varepsilon}}\frac{\left(w_{P}^{p-2}(y) \varphi^2_P(y)+ \varphi^p_P(y)\right)\mathcal{P}_{\varepsilon}w^{p}_{P}(x)
		   }{\left|x-y\right|^{\mu}}dxdy \\ & =O\left( \left\|w_{P}^{p-2} \varphi^2_P+ \varphi^p_P  \right\|_{L^{\frac{2N}{2N-\mu}}(\Omega_{\varepsilon})}  \left\|w_{P}^{p}        \right\|_{L^{\frac{2N}{2N-\mu}}(\Omega_{\varepsilon})}   \right) \\ & = O\left(e^{-\frac{\min\left\{4,p\right\}d}{\varepsilon}+\frac{\delta}{\varepsilon}}\right).
	\end{split}
\end{equation*}
Thus we have 
\begin{equation} \label{esen1}
	\int_{\Omega_{\varepsilon}}\int_{\Omega_{\varepsilon}}\frac{\left|\mathcal{P}_{\varepsilon}w_{P}(x)\right|^{p}\left|\mathcal{P}_{\varepsilon}w_{P}(y)\right|^{p}}{\left|x-y\right|^{\mu}}dxdy =A_{N,p,\mu} -2p\int_{\Omega_{\varepsilon}}\int_{\Omega_{\varepsilon}}\frac{  w_{P}^{p}(y) w_{P}^{p-1}(x) \varphi_P(x)    }{\left|x-y\right|^{\mu}}dxdy +O\left(e^{-\frac{4d}{\varepsilon}+\frac{2\delta}{\varepsilon}}+e^{-\frac{pd}{\varepsilon}+\frac{\delta}{\varepsilon}}\right). 
\end{equation}

Hence the result follows from \eqref{esen2} and \eqref{esen1}. 

\end{proof}

\end{appendix}

\section*{Acknowledgements}
The authors sincerely thank Professor Giusi Vaira (University of Bari Aldo Moro) for helpful comments and suggestions on this work. During the revision of the manuscript, the authors used Claude (Anthropic) to assist with language editing. All mathematical statements, proofs, calculations and conclusions were established by the authors, who take full responsibility for the content.

\section*{Statements and Declarations}

\noindent\textbf{Conflicts of Interest:} The authors declare that they have no financial or non-financial interests.

\noindent\textbf{Data Availability:} All data generated or analysed during this study are included in this article.

	\end{document}